\documentclass[12pt]{amsart}
\usepackage[T1]{fontenc}
\usepackage[nomath]{lmodern}
\usepackage{amsmath,amssymb}
\usepackage{tikz}
\usepackage[colorlinks=true]{hyperref}

\hypersetup{pdftitle={A proof of DAO},pdfauthor={Zhuchao Ji and Junyi Xie}}

\theoremstyle{plain}
\newtheorem{thm}{Theorem}[section]

\newtheorem{lemma}[thm]{Lemma}
\newtheorem{lem}[thm]{Lemma}

\newtheorem{prop}[thm]{Proposition}

\newtheorem{fact}{Fact}
\theoremstyle{definition}

\newtheorem{defi}[thm]{Definition}
\newtheorem{definition}[thm]{Definition}

\newtheorem{prodefi}[thm]{Proposition-Definition}

\numberwithin{equation}{section}
\newcounter{elno}

\newcommand{\Om}{\Omega}
\newcommand{\om}{\omega}
\newcommand{\La}{\Lambda}
\newcommand{\la}{\lambda}

\newcommand{\inj}{\hookrightarrow}

\newcommand{\Supp}{{\rm Supp\;}}

\newcommand{\rank}{{\rm rank}}

\newcommand{\Ker}{\ker}

\newcommand{\Div}{{\rm Div}}

\newcommand{\Spec}{{\rm Spec \,}}
\newcommand{\Nef}{\mathrm{Nef}}
\newcommand{\Int}{\mathrm{Int}}
\newcommand{\intnorm}{\mathrm{int}}

\newcommand{\reg}{{\rm reg}}

\newcommand{\bif}{{\rm bif}}

\newcommand{\loc}{{\rm loc}}
\newcommand{\FS}{{\rm FS}}

\newcommand{\diam}{{\rm diam\,}}
\newcommand{\id}{{\rm id}}

\newcommand{\Rat}{{\rm Rat}}

\newcommand{\dist}{{\rm dist}}

\newcommand{\PGL}{{\rm PGL}\,}
\newcommand{\PSU}{\mathrm{PSU}}

\newcommand{\Aut}{{\rm Aut}}

\newcommand{\ie}{i.e.,\ }

\newcommand{\nin}{\notin}

\newcommand{\norm}[1]{\|#1\|}
\newcommand{\bignorm}[1]{\bigl\|#1\bigr\|}
\newcommand{\boxtensor}{{\Box\kern-9.03pt\raise1.42pt\hbox{$\times$}}}

\newcommand{\Ric}{{\rm Ric}}

\newcommand{\tensor}{\otimes}

\newcommand{\tr}{\operatorname{tr}}

\renewcommand{\iff}{\Longleftrightarrow}
\newcommand{\supp}{\operatorname{supp}}

\newcommand{\propsubset} {\mbox{$\textstyle{ \subseteq_{\kern-5pt\raise-1pt\hbox{\mbox{\tiny{$/$}}}}}$}}

\newcommand{\sC}{{\mathcal C}}

\newcommand{\sF}{{\mathcal F}}

\newcommand{\sH}{{\mathcal H}}

\newcommand{\sM}{{\mathcal M}}

\newcommand{\sO}{{\mathcal O}}
\newcommand{\sP}{{\mathcal P}}
\newcommand{\sQ}{{\mathcal Q}}

\newcommand{\sT}{{\mathcal T}}
\newcommand{\sU}{{\mathcal U}}

\newcommand{\sX}{{\mathcal X}}

\newcommand{\A}{{\mathbb A}}

\newcommand{\C}{{\mathbb C}}
\newcommand{\D}{{\mathbb D}}

\newcommand{\N}{{\mathbb N}}
\renewcommand{\P}{{\mathbb P}}
\newcommand{\Q}{{\mathbb Q}}
\newcommand{\R}{{\mathbb R}}

\newcommand{\ch}{\mathbf{1}}

\newcommand{\ep}{\varepsilon}

\newcommand{\trdeg}{{\mathrm{trdeg}}}

\newcommand{\DSH}{{\mathrm{DSH}}}

\newcommand{\OK}{{\overline{K}}}

\title[A proof of DAO]{A proof of DAO}
\author{Zhuchao Ji}
\address{Institute for Theoretical Sciences, Westlake University,\newline Hangzhou 310030, China}
\email{jizhuchao@westlake.edu.cn}
\author{Junyi Xie}
\address{Beijing International Center for Mathematical Research, Peking University, Beijing 100871, China}
\email{xiejunyi@bicmr.pku.edu.cn}
\date{\today}

\begin{document}
\begin{abstract}
We prove the full dynamical Andr\'e--Oort conjecture (DAO) proposed by Baker and DeMarco. More generally, let $\Phi=(f_1,\dots, f_k):S\times(\P^1)^k\to S\times(\P^1)^k$ be an algebraic family of split maps associated with a marked point, where the generic fiber of each $f_i$ is non-exceptional and has degree $d\geq 2$. We give a criterion for the non-degeneracy of arbitrary intersections of bifurcation currents, and we prove the relative dynamical Manin--Mumford and Bogomolov conjectures proposed by DeMarco and Mavraki in this setting.

To prove the above results, we develop a relative ergodic theory for families of endomorphisms of $\P^k$ associated with a marked point, and we prove a generic transversality theorem with respect to the bifurcation measure.

The other ingredients in the proof include a higher-dimensional renormalization procedure, local rigidity of Green measures, arithmetic equidistribution, a Diophantine approximation result, and a mixed Hodge--Riemann relation for geometric adelic line bundles.
\end{abstract}
\maketitle

\par\smallskip
\vspace{-\medskipamount}
\noindent\hfill
\begin{minipage}{0.52\textwidth}
	\small
	Dao gives birth to one; one gives birth to two; two gives birth to three; three gives birth to all things.
	\par\smallskip
	\hrule height 0.4pt
	\smallskip
	\raggedleft Lao Zi, \textit{Dao De Jing}, 400 BC
\end{minipage}\hspace*{3pc}
\par\bigskip

\setcounter{tocdepth}{1}
\begingroup
\footnotesize
\tableofcontents
\endgroup

\section{Introduction}
\label{sec:introduction}

\subsection{The dynamical Andr\'e--Oort Conjecture}

A rational map on $\P^1$  is called \emph{postcritically finite} (PCF) if every critical point has a finite forward orbit. PCF maps play a fundamental role in complex dynamics and arithmetic dynamics, since the dynamical behavior of critical points usually reflects the general dynamical behavior of a rational map. Thurston's rigidity theorem \cite{Douady1993, ji2023homoclinic} shows that PCF maps are defined over $\overline{\Q}$ in the moduli space of rational maps of fixed degree, except for the well-understood one-parameter family of flexible Latt\`es maps. Moreover, PCF maps are Zariski dense \cite[Theorem~A]{DeMarco2018a} and form a set of bounded Weil height after excluding the flexible Latt\`es family \cite[Theorem 1.1]{benedetto2014attracting}. It was suggested by Silverman \cite{Silverman2012} that PCF points in the moduli space of rational maps play a role analogous to that played by CM points in Shimura varieties.

\medskip

The dynamical Andr\'e--Oort conjecture (DAO) proposed by  Baker and DeMarco \cite[Conjecture~1.10]{baker2013special} concerns the distribution of PCF maps in the moduli mpace of rational maps of fixed degree. To state the DAO conjecture, recall that $\PGL_2(\C)=\Aut(\P^1(\C))$ acts on $\Rat_d(\C)$ by conjugation. The geometric quotient
\[
\sM_d(\C):=\Rat_d(\C)/\PGL_2(\C)
\]
is the coarse moduli space of rational maps of degree $d$. It is an affine variety of dimension $2d-2$ \cite[Theorem~4.36(c)]{Silverman2007}. 
\medskip

In this paper, we completely solve the following DAO conjecture.
\begin{thm}[DAO]\label{thm:intro-dao}
	Let $X\subseteq\sM_d$ be an irreducible complex subvariety of dimension $N$. Then the following are equivalent.
	
	\smallskip
	(1) PCF maps are Zariski dense in $X$.
	
	\smallskip
	(2) There are at most $N$ dynamically independent critical points on $X$.
\end{thm}

Let us explain the meaning of {\em dynamically indepedent critical points}. Let $X\subseteq\sM_d$ be an irreducible subvariety. After passing to a generically finite cover of a dense open subset of $X$, we can build a family of rational maps from $X$ and mark all critical points $c_1,\ldots,c_{2d-2}$, counted with multiplicity. For moduli spaces with weighted portraits, see Doyle and Silverman \cite[Definition~3.2 and Theorem~10.1(a)]{DoyleSilverman2020}.  Let $K=\overline{\C(X)}$ and let $g:\P^1_K\to\P^1_K$ be the rational map on the geometric generic fiber. We say that $c_{i_1},\ldots,c_{i_r}$ are \emph{dynamically independent} if the forward orbit of $(c_{i_1},\ldots,c_{i_r})$ under the self-product map $g\times \cdots\times g$ is Zariski dense in $(\P^1_K)^r$. We say that there are at most $N$ dynamically independent critical points on $X$ if no $N+1$ marked critical points are dynamically independent.

\medskip

For further background on the DAO conjecture, we refer the reader to the ICM reports of DeMarco \cite{demarco2018critical} and the second-named author  \cite{XieICM2026}.

\medskip

To prove the DAO conjecture, we consider the more general relative dynamical Manin--Mumford and Bogomolov conjectures proposed by DeMarco and Mavraki \cite[Conjecture~1.1 and Remark~1.4]{DeMarcoMavrakiRelative}.
These conjectures concern arbitrary algebraic families of subvarieties.  In this paper, we prove both conjectures for split maps on $(\P^1)^k$ whose coordinate maps are non-exceptional (Theorem~\ref{thm:intro-relative-dmm}).

Our proof basically  follows the strategy of our earlier work on DAO for curves \cite{ji2023dao}, where the parameter space has dimension one. We first show that certain non-uniform hyperbolicity conditions hold for almost every parameter with respect to the bifurcation measure. At such parameters, we develop a renormalization procedure which allows us to transfer the equality of two normalized bifurcation measures, obtained by arithmetic equidistribution, from the parameter space to the phase space. We then combine local rigidity of Green measures
with a Diophantine approximation result to obtain a dynamical relation between the two marked critical points.

Extending this strategy to higher-dimensional parameter spaces presents several new difficulties.

First, we need to establish non-uniform hyperbolicity for almost every parameter with respect to a higher-dimensional bifurcation measure (Theorem~\ref{thm:non-uniform hyperbolicity}). To this end, we develop a relative ergodic theory (Theorems~\ref{thm:ergodic} and~\ref{thm:ergodic-singular}), which allows us to study the statistical behavior of several marked orbits simultaneously.

Second, we need to develop a higher-dimensional renormalization procedure (Theorem~\ref{thm:product-renormalization}). A key difficulty is to establish transversality at generic parameters
(Theorem~\ref{thm:ae-transversality}).  Moreover, we need to obtain expansion estimates along the orbits of arbitrary marked points.

Third, the bifurcation measure may vanish. The non-vanishing of the bifurcation measures is essential for
the application of arithmetic equidistribution. For a non-isotrivial algebraic family of rational maps parametrized by a curve, DeMarco \cite{demarco2016bifurcations} proved that the bifurcation measure vanishes if and only if the marked point is  preperiodic. In higher dimensions, however, the bifurcation measure may vanish even when all the bifurcation currents associated with a marked point do not vanish. We establish a complete criterion for the non-vanishing of arbitrary intersections of bifurcation currents (Theorem~\ref{thm:intro-nondegeneracy}). Two key ingredients in the proof of this criterion are a special case of the relative dynamical Manin--Mumford conjecture for split
maps (Theorem~\ref{thm:non-degenerate Bogomolov}~(1)), which we prove independently of the criterion, and a mixed Hodge--Riemann relation for geometric adelic line bundles (Proposition~\ref{prop:HR}).

The following diagram summarizes the logical dependencies among
our main results.
\medskip

\par\nobreak\smallskip
\begingroup
\centering
\begin{tikzpicture}[
	x=1pt, y=0.86pt, >=stealth,
	lower/.style={minimum height=52pt},
	every node/.style={draw, rectangle, align=center, inner xsep=2pt, inner ysep=3pt, minimum height=43pt, font=\fontsize{8}{9.5}\selectfont}
	]
	\node[minimum width=64pt] (A) at (0,0) {Relative\\ergodic theorems\\(\mbox{Theorems}~\ref{thm:ergodic}\\and~\ref{thm:ergodic-singular})};
	\node[lower,minimum width=64pt] (B) at (0,-66) {Generic\\transversality\\theorem\\(Theorem~\ref{thm:ae-transversality})};
	\node (C) at (76,0) {Non-uniform\\hyperbolicity and\\transversality\\(Theorem~\ref{thm:non-uniform hyperbolicity})};
	\node[lower,minimum width=69pt] (D) at (76,-66) {Renormalization\\at generic\\parameters\\(Theorem~\ref{thm:product-renormalization})};
	\node (E) at (152,0) {A non-degenerate\\case of\\Theorem~\ref{thm:intro-relative-dmm}\\(Theorem~\ref{thm:non-degenerate Bogomolov})};
	\node (F) at (225,0) {Non-degeneracy\\criterion\\(Theorem~\ref{thm:intro-nondegeneracy})};
	\node[lower] (G) at (225,-66) {Relative dynamical\\Manin--Mumford\\and Bogomolov\\for $(\P^1)^k$\\(Theorem~\ref{thm:intro-relative-dmm})};
	\node (H) at (295,0) {DAO\\(Theorem~\ref{thm:intro-dao})};
	\node[minimum width=140pt,minimum height=32pt] (I) at (225,54) {A mixed Hodge--Riemann relation\\for geometric adelic line bundles\\(Proposition~\ref{prop:HR})};
	
	\foreach \src/\dst in {A/C,B/C,C/D,C/E,D/E,E/F,E/G,F/G,F/H,G/H,I/F}
	\draw[->,shorten <=0.6pt,shorten >=0.6pt] (\src) -- (\dst);
\end{tikzpicture}
\par
\endgroup

\medskip

\subsection{Families of endomorphisms on projective spaces}
Let $S$ be a connected complex manifold and $k\geq 1$. A {\em holomorphic family of endomorphisms of $\P^k$} is a holomorphic map
\[
    f:S\times\P^k \to S\times \P^k, \qquad f(t,z)=(t,f_t(z)),
\]
such that each $f_t$ is a holomorphic endomorphism on $\P^k$ of degree $d\geq2$. The integer $d$ is called the {\em degree} of $f$. The family is called {\em algebraic} if $S$ is a smooth irreducible complex quasi-projective variety and $f$ is an algebraic morphism.

Let $\pi:S\times \P^k\to S$ and $p:S\times \P^k\to \P^k$ be the two projections. Let $\om_{\FS}$ be the Fubini--Study form on $\P^k$, and let $\om:=p^*\om_{\FS}$. By \cite[Theorem~1.16 and Remark~1.20]{Dinh2010}, the limit
\[
    T_f:=\lim_{n\to+\infty}d^{-n}(f^n)^*\om
\]
exists and defines a positive closed $(1,1)$-current on $S\times \P^k$. We call it the {\em relative Green current} of $f$. By \cite[Lemma 1.19]{Dinh2010}, the current $T_f$ has H\"older continuous local potentials. Its slice on each fiber at $t$ is the {\em Green current} $T_t$ of $f_t$, and $\mu_t=T_t^k$ is the {\em Green measure} of $f_t$.

A {\em marked point} $a$ is a holomorphic map $a:S\to \P^k$. The {\em bifurcation current} $T_{f,a}$ on $S$ of the pair $(f,a)$ is defined by
\[
    T_{f,a}:=\pi_\ast (T_f\wedge [\Gamma_a]),
\]
where $\Gamma_a$ is the graph of $a$. When $\dim S=k$, the {\em bifurcation measure} $\mu_{f,a}$ on $S$ of the pair $(f,a)$ is defined by
\[
    \mu_{f,a}:=T_{f,a}^k.
\]

The theory of bifurcation currents originates with DeMarco \cite{DeMarco2001}, while their higher exterior powers and the associated bifurcation measures were first introduced by Bassanelli and Berteloot \cite{BassanelliBerteloot2007}.  For holomorphic families of endomorphisms of $\P^k$ with marked points, the above definitions of bifurcation currents and measures were first introduced by De Th\'elin, Gauthier, and
Vigny \cite{DeThelinGauthierVigny2020}.

The bifurcation current $T_{f,a}$ detects the stability-bifurcation phenomenon of the marked point $a$. On any open set $U\subseteq S$, the current $T_{f,a}$ vanishes if and only if the maps $t\mapsto f_t^n(a(t))$ form a normal family on $U$. See \cite[Theorem~9.1]{DeMarco2003} and \cite[Lemma~3.2]{DeThelinGauthierVigny2020}. When $\dim S=k$, the bifurcation measure $\mu_{f,a}=T_{f,a}^k$ detects bifurcations of maximal order.

When the family $f$ is algebraic, the marked point $a$ is said to be \emph{algebraic} if the map $a:S\to \P^k$ is algebraic. When $a$ is algebraic, $\mu_{f,a}$ has finite mass. See \cite[Proposition 3.3(1)]{Gauthier2019}. To simplify the notation, for an algebraic family $f$, a marked point $a$ is always assumed to be algebraic throughout the paper.

We denote $a_t:=a(t)\in \P^k$. For $n\geq 1$, we let $\xi_{a,n}$ be the marked point defined by $\xi_{a,n}(t):=f_t^n(a(t))$.

\medskip

\subsection{Relative ergodic theory}\label{subsec:intro-ergodic}
Let $g:\P^k\to\P^k$ be a holomorphic endomorphism of degree $d\geq 2$. Its Green measure $\mu_g$ is an invariant ergodic probability measure. This was proved by Freire--Lopes--Ma\~n\'e \cite{FreireLopesMane1983} and Lyubich \cite{Lyubich1983Entropy} in dimension one, and by Forn{\ae}ss and Sibony \cite{FornaessSibony1994} in higher dimension. We say that a point $z\in\P^k$ is \emph{generic} with respect to $\mu_g$ if its orbit is equidistributed with respect to $\mu_g$, that is, if
\[
    \frac{1}{n}\sum_{j=0}^{n-1}\delta_{g^j(z)}\to \mu_g
\]
in the weak sense. By the Birkhoff ergodic theorem, $\mu_g$-a.e. point of $\P^k$ is generic.

For a family $f$ with a marked point $a$, the bifurcation measure $\mu_{f,a}$ is a natural measure on the parameter space and serves as a natural analogue of the Green measure on the phase space. However, there is no dynamics on the parameter space $S$, so it does not make sense to talk about the invariance or the ergodicity of $\mu_{f,a}$.

In this paper, we develop an ergodic theory for this measure by asking whether the prescribed point $a_t$ is generic in its fiber for $\mu_{f,a}$-a.e. parameter $t$.
\begin{thm}[Relative ergodic theorem]\label{thm:ergodic}
Let $f$ be an algebraic family of endomorphisms of $\P^k$, parametrized by a smooth complex quasi-projective variety $S$ with $\dim S=k$. Let $a:S\to \P^k$ be a marked point. Then for $\mu_{f,a}$-a.e. parameter $t\in S$, $a_t$ is generic with respect to $\mu_t$.
\end{thm}

We actually prove a stronger statement in Theorem~\ref{thm:ergodic-singular}. In Theorem~\ref{thm:ergodic}, we only test continuous functions. Theorem~\ref{thm:ergodic-singular} allows us to test functions $\psi(t,z)$ with logarithmic singularities along a proper analytic subset. See Definition~\ref{def:singular-observables}.

\medskip

Many results in holomorphic dynamics rely on comparing parameter space with phase space by following a marked orbit as the parameter varies. For instance, a classical result of Tan Lei \cite{Tan1990} says that, near a Misiurewicz parameter $c$, the Mandelbrot set and the Julia set of $z\mapsto z^2+c$ are asymptotically similar at $c$. In these comparisons, transversality ensures that variations of the parameter produce independent variations of the marked orbits in phase space.

In the setting of families of rational maps, transversality of critical marked points has been studied for Misiurewicz maps by van Strien \cite{vanStrien2000}, for postcritically finite maps by Buff--Epstein \cite{BuffEpstein2009}, and more generally by Levin--Shen--van Strien \cite{LevinShenvanStrien2019}. For summable critical orbits, see Levin \cite{Levin2014} and Astorg \cite{Astorg2022}. These results reflect rigidity principles in one-dimensional holomorphic dynamics, studied through quasiconformal deformation theory and the action on quadratic differentials, and are closely connected with Teichm\"uller theory.

In Theorem~\ref{thm:ae-transversality}, we establish transversality for a marked point in a holomorphic family of endomorphisms of $\P^k$, at $\mu_{f,a}$-a.e. parameter, using a different approach. Our proof is based on estimates for positive closed currents and pluripotential theory, together with curvature estimates. The transversality condition is defined in Definition \ref{def:transversality}.

\begin{thm}[Generic transversality theorem]\label{thm:ae-transversality}
Let $f$ be a holomorphic family of endomorphisms of $\P^k$, parametrized by a connected complex manifold $S$ with $\dim S=k$. Let $a:S\to \P^k$ be a marked point. Then there is an integer $N\geq 0$ such that, for $b:=\xi_{a,N}$ and for $\mu_{f,a}$-a.e. $s\in S$, $(f,b)$ satisfies the transversality condition at $s$.
\end{thm}

Under their respective hypotheses, the conclusions of Theorems~\ref{thm:ergodic} and~\ref{thm:ae-transversality} also hold for families of split maps $\Phi=(f_1,\ldots,f_k)$ on $(\P^1)^k$ with $\dim S=k$ and $\deg f_i=d\geq 2$, with respect to the bifurcation measure $\mu_{\Phi,a}$ and the product Green measure $\bigotimes_{i=1}^k\mu_{f_{i,t}}$ on each fiber. See Proposition~\ref{prop:split-relative-ergodic} and Proposition~\ref{prop:split-transversality}.

\medskip

\subsection{A criterion for the non-degeneracy of intersections of bifurcation currents}\label{sec:criterion of non-degeneracy}

Unlike the Green measure on the phase space, the bifurcation measure may vanish. To apply the results in Section~\ref{subsec:intro-ergodic}, we therefore need to know when this measure is nonzero. For algebraic families of non-exceptional rational maps, the following theorem gives a complete answer. In fact, it determines which intersections of marked-point bifurcation currents are nonzero, including those of less than top degree. For general families of endomorphisms of $\P^k$ with $k>1$, deciding when the bifurcation measure vanishes remains open.

Let $S$ be a smooth complex quasi-projective variety of dimension $m\geq 1$. For $1\leq i\leq k$, let $f_i$ be an algebraic family of rational maps of degree $d\geq 2$ over $S$, let $a_i:S\to\P^1$ be a marked point, and denote by $T_i$ the bifurcation current of $(f_i,a_i)$. We call $a_i$ \emph{active} if $T_i\neq 0$ and \emph{passive} otherwise. By a theorem of DeMarco \cite[Theorem~1.1]{demarco2016bifurcations}, if $f_i$ is non-isotrivial, then $a_i$ is passive if and only if it is preperiodic.

Let $K=\C(S)$ be the function field. We view the $a_i$ as points of $\P^1(K)$. We say that $a_i$ and $a_j$ are \emph{dynamically related} if the orbit of $(a_i,a_j)$ under $f_i\times f_j$ is not Zariski dense in $(\P^1_{\OK})^2$. In particular, a preperiodic marked point is dynamically related to every other marked point. For a non-empty subset $I\subseteq\left\{1,..., k\right\}$, we say that the points $(a_i)_{i\in I}$ are \emph {pairwise dynamically independent} if no two distinct indices in $I$ give a dynamically related pair.

Let $\Rat_d$ denote the space of degree $d$ rational maps. The group $\PGL_2(\C)$ acts on $\Rat_d(\C)\times\P^1(\C)$ by
\[
    M\cdot(g,z)=(M\circ g\circ M^{-1},M(z)).
\]
The geometric quotient $\sM_{d,1}:=(\Rat_d\times\P^1)/\PGL_2$ is the moduli space of rational maps with one marked point \cite[Theorem~10.1(a)]{DoyleSilverman2020}. An algebraic family $(f,a)$ induces the moduli map $\kappa_{f,a}:S\to\sM_{d,1}$ given by $t\mapsto[(f_t,a_t)]$. For each nonempty $I\subseteq\{1,\ldots,k\}$, we define the following product map
\[
    \kappa_I:S\to \prod_{i\in I}\sM_{d,1}, \qquad t\mapsto\bigl(\kappa_{f_i,a_i}(t)\bigr)_{i\in I}.
\]

A rational map over $\C$ on $\P^1$ is called \emph{exceptional} if it is a Latt\`es map or is semiconjugate to a monomial map. A family of rational maps $f$ is called exceptional if its geometric generic fiber is exceptional.

\begin{thm}[Non-degeneracy criterion]\label{thm:intro-nondegeneracy}
Assume that each $f_i$ is non-exceptional. For every nonempty $I\subseteq\{1,\ldots,k\}$, we have
\[
    \bigwedge_{i\in I}T_i\neq 0
\]
if and only if the following conditions hold.

\smallskip
(1) For every $i\in I$, $a_i$ is active.

\smallskip
(2) The points $(a_i)_{i\in I}$ are pairwise dynamically independent.

\smallskip
(3) For every nonempty $J\subseteq I$, $\dim \overline {\kappa_J(S)}\geq |J|$.
\end{thm}
Here $\overline {\kappa_J(S)}$ is the Zariski closure, and $|J|$ is the cardinality. Let us explain the above three conditions. Condition (1) requires each marked point to contribute a nonzero bifurcation current. For each $T_i$, we have $T_i^2=0$. See \cite[p.~209, (1.1)]{gauthier2018dynamical}.

Condition (2) rules out a further source of vanishing. If $a_i$ and $a_j$ are active and dynamically related, then $T_i$ and $T_j$ are proportional, so $T_i\wedge T_j=0$. In fact, after a finite base change, a common iterate of the pair is contained in a periodic curve in $(\P^1)^2$ whose two projections have positive degrees. It is then not hard to show that $T_i$ and $T_j$ are proportional (see \cite[Theorem~4.1]{DeMarcoMavraki2026}).

Finally, condition (3) says that for every nonempty $J\subseteq I$, the marked pairs $(f_j,a_j)_{j\in J}$, considered up to conjugacy in each coordinate, cannot be parametrized by a space of dimension less than $|J|$.

\medskip

The algebraicity assumption in Theorem~\ref{thm:intro-nondegeneracy} is essential. Let $S=\C^2$ with coordinates $t=(u,v)$, and consider the two algebraic families
\[
    f_{1,t}(z)=z^2+u, \qquad f_{2,t}(z)=z^2+v,
\]
with marked critical points $a_1(t)=a_2(t)\equiv0$. Let $\nu$ denote the bifurcation measure of the one-parameter family $c\mapsto(z^2+c,0)$, and let $\pi_1,\pi_2:S\to\C$ be the two coordinate projections. Then $T_1=\pi_1^*\nu$ and $T_2=\pi_2^*\nu$, so $T_1\wedge T_2=\nu\tensor\nu\neq 0$ on $S$. Let $E=\supp(\nu)$. We have
\[
    \supp(T_1)=E\times\C, \quad \supp(T_2)=\C\times E, \quad \supp(T_1\wedge T_2)=E\times E.
\]
We may choose a connected open set $U$ in $\C^2$ such that $T_1,T_2$ are both nonzero on $U$, but $T_1\wedge T_2$ vanishes on $U$. Then the holomorphic families $(f_1,a_1)$ and $(f_2,a_2)$ over $U$ satisfy the three conditions in Theorem~\ref{thm:intro-nondegeneracy}, but $T_1\wedge T_2=0$ on $U$.

\medskip

Consider the special case of marked critical points. Theorem~\ref{thm:intro-nondegeneracy} gives an affirmative answer to a question of DeMarco, Mavraki, and Ye \cite[Question~1.10]{DeMarcoMavrakiYe2026}. Let $c_1,\ldots,c_{r+1}$ be marked critical points of an algebraic family of rational maps over a base of dimension $r\geq 2$, and let $T_i$ be their bifurcation currents. If $T_1\wedge\cdots\wedge T_r\neq 0$ but $T_1\wedge\cdots\wedge T_{r-1}\wedge T_{r+1}=0$, then $c_{r+1}$ is dynamically related to one of $c_1,\ldots,c_{r-1}$. Theorem~\ref{thm:intro-nondegeneracy} also answers an earlier question of DeMarco \cite[Question~2.4]{DeMarco2018a} for algebraic families whose image in the moduli space $\sM_d$ has dimension at least two: two marked critical points with proportional nonzero bifurcation currents are dynamically related.

\medskip

Non-degeneracy of bifurcation measures has important applications to uniformity problems in arithmetic dynamics. For instance, DeMarco and Mavraki \cite{DeMarcoMavraki2024Pairwise, DeMarcoMavraki2026} proved non-degeneracy of a bifurcation measure for pairs of rational maps and used it to prove uniform dynamical Manin--Mumford type results. Very recently, DeMarco and Mavraki \cite[Theorems~1.13 and~1.14]{DeMarcoMavraki2026} established a non-degeneracy criterion for the bifurcation measure associated with an algebraic family of subvarieties $X\subseteq S\times(\P^1)^k$ with $\dim_S X\geq 1$. Their result determines whether, on a $\dim S$-fold fiber power of $X$ over $S$, at least one top-degree intersection of the bifurcation currents is nonzero.

\medskip

In this paper, Theorem~\ref{thm:intro-nondegeneracy} also plays a central role in the proof of the following relative dynamical Manin--Mumford and Bogomolov conjectures.

\medskip

\subsection{The relative dynamical Manin--Mumford and Bogomolov conjectures for $(\P^1)^k$}\label{subsec:relative dmm}

DeMarco and Mavraki formulated their relative dynamical Manin--Mumford conjecture for algebraic families of endomorphisms of $\P^N$ in arbitrary dimension \cite[Conjecture~1.1]{DeMarcoMavrakiRelative}. They also proposed a Bogomolov version over $\overline{\Q}$ in \cite[Remark~1.4]{DeMarcoMavrakiRelative}.

In this paper, we consider the case of split maps on $(\P^1)^k$ whose coordinate maps are non-exceptional. Let $S$ be a smooth complex quasi-projective variety and let $f_1,\ldots,f_k$ be algebraic families of rational maps of the same degree $d\geq 2$ over $S$. We view
\[
    \Phi=(f_1,\ldots,f_k):S\times(\P^1)^k\to S\times(\P^1)^k
\]
as a family of dynamical systems on $(\P^1)^k$. For each $1\leq i\leq k$, let $T_{f_i}$ be the relative Green current of $f_i$ on $S\times \P^1$. Let $p_i:S\times (\P^1)^k\to S\times \P^1$ be the projection map. We let $T_\Phi$ be the relative Green current of $\Phi$ defined by
\[
    T_\Phi:=\sum_{i=1}^k p_i^*T_{f_i},
\]
which is a positive closed (1,1)-current on $S\times (\P^1)^k$ with H\"older continuous local potentials.

Let $X\subseteq S\times(\P^1)^k$ be an irreducible subvariety which is flat and dominant over $S$. Following DeMarco--Mavraki \cite[Section~2.1]{DeMarcoMavrakiRelative}, we define its \emph{geometric rank} by
\[
    \rank_\Phi(X):=\max\{\ell\geq 0:T_\Phi^\ell\wedge[X]\neq 0\}.
\]

DeMarco--Mavraki's conjecture compares this rank with the least relative dimension of a $\Phi$-special subvariety containing $X$. In our non-exceptional setting, the special subvarieties are precisely the preperiodic ones. Define the \emph{dynamical rank} by
\[
    r_\Phi(X):=\min\{\dim_S Y:X\subseteq Y,\ Y\text{ is }\Phi\text{-preperiodic}\},
\]
where $\dim_S Y:=\dim Y-\dim S$ is the relative dimension of $Y$. DeMarco--Mavraki proved that $\dim_S X\leq\rank_\Phi(X)\leq r_\Phi(X)$ \cite[Proposition~2.2]{DeMarcoMavrakiRelative}. In this notation their conjecture asserts that $X$ contains a Zariski-dense set of preperiodic points if and only if $\rank_\Phi(X)=r_\Phi(X)$ \cite[Conjecture~2.3]{DeMarcoMavrakiRelative}. They proved one direction, namely that equality of the two ranks implies density of preperiodic points \cite[Theorem~1.5]{DeMarcoMavrakiRelative}.

Under the assumption that each coordinate map is non-exceptional, the following theorem solves the DeMarco--Mavraki conjecture for split maps on $(\P^1)^k$. We also solve the earlier conjectures and questions by Mavraki--Schmidt \cite[Conjecture~1.9]{MavrakiSchmidt2025}, Ghioca--Hsia--Tucker \cite[Question~1.3]{ghioca2013preperiodic} and \cite[Conjecture~2.3]{ghioca2015preperiodic}, and DeMarco \cite[Conjecture~6.1]{demarco2016bifurcations} under the assumption that each coordinate map is non-exceptional.

\begin{thm}[Relative dynamical Manin--Mumford and Bogomolov for $(\P^1)^k$]\label{thm:intro-relative-dmm}
Assume that each $f_i$ is non-exceptional. Then the following are equivalent.

\smallskip
(1) $\Phi$-preperiodic points are Zariski dense in $X$.

\smallskip
(2) $\rank_\Phi(X)=r_\Phi(X)$.

\smallskip
If moreover $\Phi$ and $X$ are defined over $\overline{\Q}$, then these conditions are equivalent to

\smallskip
(3) For every $\ep>0$, the set
\[
    \{(t,x)\in X(\overline{\Q}):\widehat{h}_{\Phi_t}(x)<\ep\}
\]
is Zariski dense in $X$.
\end{thm}

Here $\widehat{h}_{\Phi_t}$ is the canonical height associated with the polarization $\sO(1,\ldots,1)$ on $(\P^1)^k$. If $h$ is the absolute logarithmic Weil height on $\P^1(\overline{\Q})$ and $x=(x_1,\ldots,x_k)$, following the Call--Silverman construction \cite[Theorem~1.1 and Proposition~1.2]{CallSilverman1993}, we define the canonical height by
\[
    \widehat{h}_{\Phi_t}(x) =\lim_{n\to\infty}\frac{1}{d^n}\sum_{i=1}^k h\bigl(f_{i,t}^n(x_i)\bigr) =\sum_{i=1}^k\widehat{h}_{f_{i,t}}(x_i).
\]

\medskip

When $\dim S=0$, we have $\rank_\Phi(X)=\dim X$, so $\rank_\Phi(X)=r_\Phi(X)$ means that $X$ itself is preperiodic. Theorem \ref{thm:intro-relative-dmm} then reduces to the dynamical Manin--Mumford and Bogomolov theorems for split maps, due to Ghioca--Nguyen--Ye \cite{DragosGhioca, Ghioca2018c} and Mavraki--Schmidt--Wilms~\cite{MavrakiSchmidtWilms2023}.

\medskip

There is extensive work on the relative dynamical Manin--Mumford and Bogomolov conjectures and on the DAO conjecture. Baker and DeMarco \cite[Theorem~1.2]{baker2013special} proved DAO for one-parameter polynomial maps parametrized by $\A^1$ with polynomial coefficients. Favre and Gauthier \cite{favre2022arithmetic} proved DAO for one-parameter polynomial maps. In \cite{ji2023dao} we proved DAO for one-parameter rational maps. See also \cite{BakerDeMarco2011, ghioca2013preperiodic,ghioca2015preperiodic,de2015bifurcation,DeMarcoWangYe2016,GHT2016,ghioca2016case,ghioca2017dynamical,favre2018classification,ghioca2018dynamical,Ghioca2018c, GHN2018}.

\medskip

Relative results can also yield uniform results. See DeMarco--Mavraki \cite[Proposition~3.6]{DeMarcoMavrakiRelative}, who give this argument for common preperiodic points. For uniform dynamical Manin--Mumford type results, DeMarco--Krieger--Ye \cite{DeMarcoKriegerYe2020} proved a uniform Manin--Mumford theorem for a family of genus two curves by bounding common preperiodic points of pairs of Latt\`es maps. Mavraki and Schmidt \cite{MavrakiSchmidt2025} proved uniform dynamical Manin--Mumford for one-parameter families of split maps on $(\P^1)^2$. DeMarco--Mavraki--Ye \cite{DeMarcoMavrakiYe2026} bounded the number and degrees of the irreducible components of the Zariski closure of the PCF points on subvarieties of bounded degree in $\sM_d$. More recently, the uniform dynamical Manin--Mumford conjecture for split maps was solved by Ji--Yap  \cite{JiYap2026} and independently by DeMarco--Mavraki \cite{DeMarcoMavraki2026}. See also \cite{DeMarcoKriegerYe2022,DeMarcoMavraki2024Pairwise, Poineau2025,DeMarcoMavrakiPCF2025, Fu2026,GongYap2026,GauthierTaflin2026Uniform}.

\medskip

\subsection{Non-uniform hyperbolicity and a renormalization procedure}

As consequences of the results in Section~\ref{subsec:intro-ergodic}, we get non-uniform hyperbolicity and transversality for split maps at a.e. parameter with respect to the bifurcation measure. At such a parameter we can use renormalization maps to build the similarity between parameter space and phase space. This passage from parameter space to phase space is an important step in our proof of the relative dynamical Manin--Mumford and Bogomolov conjectures.

We work in the setting of Section~\ref{subsec:relative dmm} with $\dim S=k$. Here we do not require the $f_i$ to be non-exceptional. Let $\Phi=(f_1,\ldots,f_k)$, let $a=(a_1,\ldots,a_k):S\to(\P^1)^k$ be a marked point, and write $\mu_{i,t}$ for the Green measure of $f_{i,t}$. Let $\pi:S\times(\P^1)^k\to S$ be the projection. The bifurcation measure of $(\Phi,a)$ is defined by
\[
    \mu_{\Phi,a}:=\pi_*(T_\Phi^k\wedge[\Gamma_a]).
\]
For a rational map $g$ and a point $x$ whose orbit avoids the critical set of $g$, write
\[
    \chi(g,x):=\lim_{n\to\infty}\frac{1}{n}\log|(dg^n)_x|
\]
when the limit exists. Denote by $\chi(g)$ the Lyapunov exponent of the Green measure of $g$. For a map of degree $d\geq 2$, we have $\chi(g)\geq\frac{1}{2}\log d$ \cite{Briend2001}.

\begin{thm}[Non-uniform hyperbolicity and transversality]\label{thm:non-uniform hyperbolicity}
There is an integer $N\geq 0$ such that, if we set $b_{i,t}:=f_{i,t}^N(a_{i,t})$ and $b=(b_1,\ldots,b_k)$, the following hold for $\mu_{\Phi,a}$-a.e. $t\in S$ and every $1\leq i\leq k$.
\smallskip

(1) $a_{i,t}$ is generic with respect to $\mu_{i,t}$.

\smallskip

(2) The Lyapunov exponent at $b_{i,t}$ satisfies $\chi(f_{i,t},b_{i,t})=\chi(f_{i,t})$.

\smallskip

(3) $(\Phi,b)$ satisfies the transversality condition in Definition \ref{def:transversality} at $t$.
\end{thm}

\medskip
Let $\dim S=k\leq\ell$. Let $\Phi=(f_1,\ldots,f_\ell)$ be an algebraic family of split maps on $(\P^1)^\ell$ parametrized by $S$, and let $a=(a_1,\ldots,a_\ell):S\to (\P^1)^\ell$ be a marked point. For each subset $I\subseteq\{1,\ldots,\ell\}$ with $|I|=k$, let $\Phi_I=(f_i)_{i\in I}$ be the corresponding family of split maps on $(\P^1)^k$ and let $a_I=(a_i)_{i\in I}:S\to(\P^1)^k$ be the corresponding marked point.

Let $\La_I\subseteq S$ be the set of parameters satisfying the conclusions of Theorem~\ref{thm:non-uniform hyperbolicity} for $(\Phi_I,a_I)$. Define $\La:=\bigcap_{|I|=k}\La_I$. When $\ell=k$, the set $\La$ has full $\mu_{\Phi,a}$-measure by Theorem~\ref{thm:non-uniform hyperbolicity}.

For a multi-index $n=(n_1,\ldots,n_{\ell})$, define the holomorphic map
\[
    \xi_{a,n}(t):=\bigl(f_{1,t}^{n_1}(a_{1,t}),\ldots,f_{\ell,t}^{n_\ell}(a_{\ell,t})\bigr):S\to (\P^1)^{\ell}.
\]
We write $\underline d$ and $\overline d$ for the lower and upper asymptotic densities in $\N$, respectively. For a set $A\subseteq\N$, define
\[
    \begin{aligned}
        \underline d(A)&:=\liminf_{N\to\infty} \frac{\#\bigl(A\cap\{1,\ldots,N\}\bigr)}{N},\\
        \overline d(A)&:=\limsup_{N\to\infty} \frac{\#\bigl(A\cap\{1,\ldots,N\}\bigr)}{N}.
    \end{aligned}
\]

\begin{thm}[Renormalization at generic parameters]\label{thm:product-renormalization}
For every $s\in\La$ and all $\ep>0$ and $L>1$, there exist sets $A_1,\ldots,A_{\ell}\subseteq\N$ with $\underline d(A_i)>1-\ep$ and holomorphic embeddings $\tau_n:\D^k\to S$ indexed by
\[
    A:=\bigl\{n\in A_1\times\cdots\times A_{\ell}:\max_i n_i\leq L\min_i n_i\bigr\}.
\]
We have $\tau_n(0)=s$ and $\diam\tau_n(\D^k)\to0$ as $\min_i n_i\to+\infty$. The maps
\[
    h_n:=\xi_{a,n}\circ\tau_n:\D^k\to(\P^1)^{\ell},\qquad n\in A,
\]
form a normal family, and every subsequential limit is biholomorphic onto its image.
\end{thm}

\medskip

An immediate consequence of Theorem~\ref{thm:non-uniform hyperbolicity} (2) is that, for $\mu_\bif$-a.e. parameter $t\in\sM_d$, the Lyapunov exponent at every critical value $v$ of $f_t$ satisfies
\[
    \chi(f_t,v)=\chi(f_t).
\]
In particular, $\mu_\bif$-almost every rational map in $\sM_d$ satisfies the Collet--Eckmann condition. This answers a question raised by De Th\'elin, Gauthier, and Vigny \cite[Introduction]{DeThelinGauthierVigny2020} and addresses the problem of understanding the dynamics of $\mu_\bif$-typical rational maps, highlighted by Dujardin in his ICM report \cite[p.~3470]{dujardin23}.  

\medskip

Our relative ergodic theorems (Theorems~\ref{thm:ergodic} and~\ref{thm:ergodic-singular}) and generic transversality theorem (Theorem~\ref{thm:ae-transversality}) have a number of applications to the geometry and rigidity of bifurcation measures. In a forthcoming paper: (1) We establish a formula for the Hausdorff dimension of $\mu_{\Phi,a}$ in the setting of this subsection; (2) We show that, when every $f_i$ is non-isotrivial, $\mu_{\Phi,a}$ is singular with respect to Lebesgue measure unless all the $f_i$ are families of flexible Latt\`es maps;  (3) For an algebraic family $f$ of rational maps, we will also give a criterion for the bifurcation measure $\mu_\bif=(dd^c L)^{\dim S}$, where $L(t)=\chi(f_t)$, to give zero mass to the boundary of a hyperbolic component;  (4) When $\dim S=2$, we will obtain estimates for the genus growth of algebraic curves in $S$ defined by given a multiplier of a periodic cycle or by requiring a marked point to be preperiodic.

\medskip

After the first version of this paper appeared on arXiv, Bianchi and He informed us  that they had independently proved this equality and the joint equidistribution of the critical orbits. They also established joint equidistribution, equality of Lyapunov exponents, and transversality for marked points in holomorphic families of a single rational map \cite[Theorems~1.1(a) and~1.2]{BianchiHeRegularization2026}.
\medskip

We summarize some previous results. For the unicritical family $f_c(z)=z^d+c$ and the marked point $0$, parts (1) and (2) of Theorem \ref{thm:non-uniform hyperbolicity} were proved by Graczyk and \'Swi\k{a}tek \cite{GraczykSwiatek2000,GraczykSwiatek2011, GraczykSwiatek2015} using external rays and Makarov's theorem on harmonic measures, which do not apply to general families of rational maps. See also Smirnov \cite{Smirnov2000Symbolic}. In the space of degree-$d$ polynomials, Dujardin and Favre \cite{Dujardin2008} showed that almost every polynomial for the bifurcation measure is topologically Collet--Eckmann and that the orbit of every finite critical point is dense in the Julia set. For a one-parameter algebraic family $(f,a)$ of rational maps with a marked point, De Th\'elin, Gauthier, and Vigny \cite{de2021parametric} proved that the lower Lyapunov exponent of $a$ is at least $\tfrac12\log d$ for $\mu_{f,a}$-a.e. parameter using techniques from laminar currents.

\medskip

Theorem~\ref{thm:product-renormalization} can be thought of as a generalization of Tan Lei's work \cite{Tan1990}, in which she obtained such a similarity for the marked critical point at Misiurewicz parameters in the Mandelbrot set. Rivera-Letelier \cite[Theorem B]{Letelier2001} generalized Tan's result by proving such a similarity at semi-hyperbolic parameters in the Mandelbrot set. Under a set of non-uniformly hyperbolic conditions, Astorg-Gauthier-Mihalache-Vigny \cite{astorg2019collet} establish in a higher-dimensional setting the similarity for marked critical points, but without the lower asymptotic density estimate. The one-dimensional case of Theorem~\ref{thm:product-renormalization} for a marked critical point was treated in \cite[Theorem 5.2]{ji2023dao}.

The above results are for marked critical points. For non-critical marked points, Gauthier \cite[Section 3.1]{gauthier2018dynamical} and Favre-Gauthier \cite[Section 4.1.4]{favre2022arithmetic} prove such a similarity at (countably many) properly prerepelling parameters.

\medskip

\subsection{Strategy of the proof}

\subsubsection*{Step 1. The relative ergodic theorem}
We first prove a uniform large deviation theorem for families of endomorphisms of $\P^k$ (Theorem~\ref{thm:uniform-large-deviations}), by adapting Dinh--Nguyen--Sibony's proof for a single map \cite[Theorem~5.9]{DNS2010}. We next establish exponential convergence of the normalized iterated graphs and the associated measures (\mbox{Theorems}~\ref{thm:exp-main} and~\ref{thm:exp-bif}). These two theorems are inspired by the work of De Th\'elin \cite{DeThelin25}, who proved the degree estimate in Lemma~\ref{lem:marked-degree-growth}. For singular test functions, we also obtain exponential estimates near the singular set (Lemma~\ref{lem:relative-singular-tails}). Combining these three ingredients gives \mbox{Theorems}~\ref{thm:ergodic} and~\ref{thm:ergodic-singular}. Their analogues for split maps yield Theorem~\ref{thm:non-uniform hyperbolicity} (1) and~(2).

\subsubsection*{Step 2. Generic transversality}
As in \cite[Lemma~4.5]{ji2023dao}, we deduce Theorem~\ref{thm:ae-transversality} from exponential growth of the smallest singular value of $d\xi_{a,n}$ (Proposition~\ref{prop:parameter-inverse-decay}), which we prove using curvature estimates and pluripotential theory. A crucial argument for the curvature estimates is that Griffiths positivity for a Hermitian vector bundle is preserved under quotient. The analogue of Theorem~\ref{thm:ae-transversality} for split maps yields Theorem~\ref{thm:non-uniform hyperbolicity} (3).

\subsubsection*{Step 3. Renormalization}
We extend the renormalization procedure of \cite[Theorem~5.2]{ji2023dao} to several marked points. Following Alves and Alves--Bonatti--Viana \cite{Alves2000,ABV2000}, we study the frequency of hyperbolic times and the corresponding inverse branches (Lemmas~\ref{lem:frequent-hyperbolic-times} and~\ref{lem:moving-inverse-branches}). We thus establish the renormalization procedure in Theorem~\ref{thm:product-renormalization} for points satisfying the three conditions in Theorem~\ref{thm:non-uniform hyperbolicity}, namely the genericity of the orbit, the Lyapunov exponent equality, and the transversality.

\subsubsection*{Step 4. The non-degeneracy criterion}
We first establish a mixed Hodge--Riemann relation for geometric adelic line bundles in Section~\ref{sec:mixed-HR} (Proposition~\ref{prop:HR}). As an application, we get a restriction lemma for hypersurfaces for which the first marked point is preperiodic (Lemma~\ref{lem: preperiodic-hypersurface}). We then prove Theorem~\ref{thm:intro-nondegeneracy} by induction, using Lemma~\ref{lem: preperiodic-hypersurface}, DeMarco's criterion for the vanishing of bifurcation currents \cite{demarco2016bifurcations}, submodularity for the map $\kappa_I$ (Proposition~\ref{prop:submodularity}), and Theorem~\ref{thm:non-degenerate Bogomolov} (1), which is a special case of the relative dynamical Manin--Mumford and Bogomolov conjecture for split maps.

\subsubsection*{Step 5. Relative dynamical Manin--Mumford, Bogomolov and DAO}
Following the strategy of \cite{ji2023dao}, we combine renormalization, arithmetic equidistribution (Proposition~\ref{prop: equidistribution}), a Diophantine approximation result based on arithmetic intersection theory (Proposition~\ref{prop: separation}), and local rigidity \cite[Theorem~1.7]{jixielocal2022} to prove a special case of the relative dynamical Manin--Mumford and Bogomolov conjecture for split maps (Theorem~\ref{thm:non-degenerate Bogomolov}) independently of Step~4. Combining \mbox{Theorems}~\ref{thm:intro-nondegeneracy} and~\ref{thm:non-degenerate Bogomolov}, we finally prove the relative dynamical Manin--Mumford and Bogomolov conjecture for split maps (Theorem~\ref{thm:intro-relative-dmm}). Applying \mbox{Theorems}~\ref{thm:intro-nondegeneracy} and~\ref{thm:intro-relative-dmm} to the marked critical points, we get the DAO conjecture (Theorem~\ref{thm:intro-dao}).

\medskip

\subsection{Organization of the paper}
In Section~\ref{sec:uniform-large-deviations} we prove Theorem~\ref{thm:uniform-large-deviations}. In Section~\ref{sec:relative-ergodic} we prove Theorems~\ref{thm:exp-main}, \ref{thm:exp-bif} and~\ref{thm:ergodic-singular} and deduce Theorem~\ref{thm:ergodic}. Section~\ref{sec:transversality} is devoted to Theorem~\ref{thm:ae-transversality} and Section~\ref{sec:renormalization} to Theorems~\ref{thm:non-uniform hyperbolicity} and~\ref{thm:product-renormalization}. The local rigidity result of Section~\ref{sec:local-rigidity} is used in Section~\ref{sec:nondegenerate-case} to prove Theorem~\ref{thm:non-degenerate Bogomolov}. In Sections~\ref{sec:mixed-HR} and~\ref{sec:nondegeneracy} we prove Proposition~\ref{prop:HR} and Theorem~\ref{thm:intro-nondegeneracy}, respectively. Finally, we prove Theorems~\ref{thm:intro-relative-dmm} and~\ref{thm:intro-dao} in Section~\ref{sec:applications}.

\medskip

\subsection*{Acknowledgement}
The relative ergodic theorem (Theorems \ref{thm:ergodic} and \ref{thm:ergodic-singular}) was reported by the authors on several occasions, including the {\em First Annual Conference on Differential Equations and Dynamical Systems} at the University of Science and Technology of China in October 2025. We thank the organizers of these events for their hospitality.

We thank Joseph Silverman and Jit Wu Yap for their useful comments on the first version of the paper.  We are particularly grateful to Jihao Liu for sharing with us the AI-generated proof of DAO discussed below. Studying two arguments in that proof played an important role in extending our original approach from marked critical points to arbitrary marked points.

\subsection*{Funding}
Zhuchao Ji is supported by the National Key R\&D Program of China (No. 2025YFA1018300), NSFC Grant (No. 12401106), and ZPNSF Grant (No. XHD24A0201). Junyi Xie is supported by NSFC Grant (No. 12271007) and by the Xplorer Prize from the New Cornerstone Science Foundation.

\subsection*{History of this work and AI disclosure}

This project unfolded over several years at a slow, human pace.

In early 2024, we obtained a proof of the DAO conjecture in arbitrary dimension without the use of any AI tools. We communicated this result to several experts in the field on various occasions, including during the 2024 Simons Symposium on \emph{Algebraic, Complex, and Arithmetic Dynamics}.

Our original proof of DAO was independent of Theorems~\ref{thm:ae-transversality} and~\ref{thm:intro-nondegeneracy}. In the particular setting of DAO, the required transversality could be obtained using Levin's transversality theorem for critical orbits, while the weaker form of non-degeneracy needed for the proof could be established by induction. The key to this induction was that the product map in the case of DAO is of the form $f\times\cdots\times f$. At each step, we could therefore cut the parameter space by a hypersurface on which two of the marked points became dynamically related, which allowed us to obtain simultaneous expansion along their orbits.

There were two main reasons why it took us so long to write up the proof. First, we felt that the relative ergodic theory developed in the course of this project provided a rather general framework in dynamics, and we planned to develop it more systematically in a separate paper. Second, we had long hoped to extend our results from marked critical points to arbitrary marked points. One of the main difficulties was that Levin's transversality theorem only applies to critical orbits. In trying to circumvent this difficulty, we came to appreciate the importance of woven currents. Although this line of thought did not resolve the problem for arbitrary marked points, it led to our work on the genus and gonality of small curves~\cite{JiXie2026Genus} and our joint work with Dami\'an Gvirtz-Chen and Zhizhong Huang on rational points on loxodromic K3 surfaces~\cite{GvirtzChenHuangJiXie2026}. These two projects further delayed the writing of the present paper.

In November 2026, Jihao Liu told us that he had obtained a proof of DAO using GPT-6-Astra and kindly sent us a copy of the proof. We told him that we had already proved DAO some time before, but had not yet finished writing up our proof. To expedite the completion of this project, we decided to combine the two papers we had originally planned into one.

We only skimmed the proof sent to us by Jihao Liu. Our impression was that, like our own proof, it followed the general framework we had developed in \cite{ji2023dao} for the one-dimensional case of DAO, and that it relied heavily on rather involved explicit calculations to carry out each step of this framework. Two steps in particular caught our attention, namely transversality and non-degeneracy. The arguments there were quite different from ours, and the calculations seemed to require neither that the marked points be critical nor that the maps $f_i$ coincide.

We then took a closer look at these two steps. More precisely, the AI-generated proof contained arguments based on explicit \mbox{calculations} for what are now Proposition~\ref{prop:theta-curvature}, used in the proof of the generic transversality theorem, and Lemma~\ref{lem: preperiodic-hypersurface}, used in the proof of the non-degeneracy criterion. After working through these calculations, we found more conceptual arguments based respectively on the positivity of curvature and a mixed Hodge--Riemann relation for geometric adelic line bundles. Replacing the corresponding steps of our original proof by these arguments enabled us to extend our results to arbitrary marked points (Theorem \ref{thm:intro-relative-dmm}) and led us to prove the non-degeneracy criterion (Theorem \ref{thm:intro-nondegeneracy}).

Having devoted several years of our lives to the proof of DAO, we had grown deeply attached to this project. As our original proof had been obtained entirely by hand, we had hoped to write the whole paper by hand as well, as a small tribute to the way we used to do mathematics before the advent of AI.

On December 16, 2026, when we were approaching the end of the writing process, Jihao Liu informed us that another proof of DAO, obtained largely using AI according to its contributor, had appeared on \href{https://hexagonmath.org/2612.02814v1}{Hexagon}. To finish the paper as soon as possible, we decided to use AI to help write the remaining parts of the paper, namely the proofs of Propositions~\ref{prop: equidistribution} and~\ref{prop: separation}, Section~\ref{sec:mixed-HR}, and the proof of Lemma~\ref{lem: preperiodic-hypersurface}.

For Propositions~\ref{prop: equidistribution} and~\ref{prop: separation}, one of the difficulties was to work with heights over finitely generated fields. We instructed AI to first apply the equidistribution theorem for Moriwaki heights on the total space of a model and then slice the resulting equality of measures, thereby avoiding the need for equidistribution on individual fibers. For Section~\ref{sec:mixed-HR}, we provided AI with our handwritten notes on the mixed Hodge--Riemann relation for geometric adelic line bundles. For Lemma~\ref{lem: preperiodic-hypersurface}, we instructed AI to use Ruoyi Guo's integration formula \cite{Guo2025} to translate intersections of currents into intersection numbers of geometric adelic line bundles and then apply the results of Section~\ref{sec:mixed-HR}. We also used AI to check the paper and improve the exposition.

This experience reminds us of an episode near the end of the classical Chinese novel \emph{Journey to the West}. Having finally obtained the Buddhist scriptures after a long and arduous journey, the pilgrims still had one last ordeal to undergo. The scriptures fell into a river. As the pilgrims gathered them up after laying them out to dry on a rock, a few pages stuck to the rock and were torn. The Monkey King consoled his master by observing that even Heaven and Earth are imperfect.

\emph{Perhaps the true Dao, too, is a little imperfect.}

\medskip

\section{Uniform large deviations in holomorphic families}
\label{sec:uniform-large-deviations}

We fix the Fubini--Study form $\om_{\FS}$ on $\P^k$, normalized such that $\int_{\P^k}\om_{\FS}^k=1,$ and we define $\sigma:=\om_{\FS}^k,$ which is a smooth probability measure. Let $\dist$ be the distance induced by $\om_{\FS}$.

For $\phi\in L^1(\mu_g)$, we define
\[
    \langle\mu_g,\phi\rangle:=\int_{\P^k}\phi\,d\mu_g, \qquad S_{n,g}\phi:=\frac1n\sum_{j=0}^{n-1}\phi\circ g^j.
\]

For $0<\alpha\leq1$, we define the $\alpha$-H\"older semi-norm and norm by
\[
    [\phi]_\alpha:=\sup_{z\neq w} \frac{|\phi(z)-\phi(w)|}{\dist(z,w)^\alpha}, \qquad \norm{\phi}_{C^\alpha}:=\norm{\phi}_{C^0}+[\phi]_\alpha.
\]

\medskip

We recall the following form of the large deviation theorem of Dinh--Nguyen--Sibony \cite[Theorem 5.9]{DNS2010}.

\begin{thm}[Large deviation theorem, Dinh--Nguyen--Sibony]
\label{thm:DNS-large-deviations}
Let $g:\P^k\to\P^k$ be a holomorphic endomorphism of degree $d\geq2$, and let $\phi$ be a real-valued H\"older continuous function on $\P^k$. Then for every $\ep>0$, there exist $h>0$ and $n_0\geq2$ such that for all $n\geq n_0$,
\[
    \mu_g\left\{z\in\P^k: |S_{n,g}\phi(z)-\langle\mu_g,\phi\rangle|>\ep\right\} \leq\exp\left(-\frac{hn}{(\log n)^2}\right).
\]
\end{thm}

\medskip

The following is the main result of this section, which can be seen as a uniform version of Theorem \ref{thm:DNS-large-deviations}. We follow the proof methods in \cite{DNS2010}.

\begin{thm}[Uniform large deviation theorem]\label{thm:uniform-large-deviations}
Let $f:S\times \P^k\to S\times \P^k$ be a holomorphic family of degree $d\geq2$. Fix a compact set $K\Subset S$ and $0<\alpha\leq1$. Then there exist constants $C\geq1$ and $h>0$, depending only on $f$, $K$, and $\alpha$, such that the following holds. For every $M>0$, every $\ep>0$, and every function
\[
    \phi:K\times\P^k\to\R, \qquad \phi_t(z):=\phi(t,z),
\]
such that, for every $t\in K$, $\phi_t\in C^\alpha(\P^k)$ and $\sup_{t\in K}[\phi_t]_\alpha\leq M,$ we have, for every $t\in K$ and every $n\geq 2$,
\begin{equation}\label{eq:quantitative-uniform-LDT}
    \mu_t\left\{z\in\P^k: |S_{n,f_t}\phi_t(z)-\langle\mu_t,\phi_t\rangle| >\ep\right\} \leq C\exp\left(-\frac{h\ep^2n}{M^2(\log n)^2}\right).
\end{equation}

\end{thm}

\medskip

Theorem~\ref{thm:uniform-large-deviations} will be proved at the end of this section. We will first establish the uniform estimates needed in its proof.

We recall the {\em moderate} condition for finite positive Borel measures, which is the normalized form of the moderation condition in \cite[Section~1]{DNS2010} on $\P^k$. A function $v:\P^k\to \R\cup\{-\infty\}$ is called {\em quasi-p.s.h.} if it is locally the sum of a p.s.h. function and a smooth function.

Let
\[
    \sQ:=\left\{v\text{ quasi-p.s.h. on }\P^k: dd^cv\geq-\om_{\FS},\quad\sup_{\P^k}v=0\right\}.
\]

\begin{defi}\label{def:moderate}

A finite positive Borel measure $\nu$ on $\P^k$ is called {\em moderate} if there exist $a,C>0$ such that
\[
    \sup_{v\in\sQ}\int_{\P^k}e^{-av}\,d\nu\leq C.
\]
A family $(\nu_t)_{t\in K}$ is {\em uniformly moderate} if we can choose the same $a,C$ for every $t\in K$.

\end{defi}

\medskip

\begin{prop}
\label{prop:uniform-moderation}
The family of measures $(\mu_t)_{t\in K}$ is uniformly moderate.
\end{prop}

\begin{proof}

By the compactness of $K$ and \cite[Remark 1.40]{Dinh2010}, the functionals $v\mapsto\langle\mu_t,v\rangle$, $t\in K$, are uniformly H\"older continuous on each fixed bounded subset of $\DSH(\P^k)$, with respect to the $L^1(\sigma)$ distance. By the proof of \cite[Proposition 1.38]{Dinh2010}, we get the result.
\end{proof}

\medskip

For a real closed $(1,1)$-current $R$ on $\P^k$, define
\[
    \norm{R}_*:=\inf_{R=R^+-R^-} \max\{\norm{R^+},\norm{R^-}\}, \qquad \norm{R^\pm}:=\int_{\P^k}R^\pm\wedge\om_{\FS}^{k-1},
\]
where $R^\pm$ are positive closed $(1,1)$-currents, with the convention that the infimum is $+\infty$ if there is no such decomposition. A function on $\P^k$ is called {\em d.s.h.} if, outside a pluripolar set, it is the difference of two quasi-p.s.h. functions. For a d.s.h. function $v$, we use the norms
\[
    \norm{v}_{\DSH}:=\norm{v}_{L^1(\sigma)}+\norm{dd^cv}_*, \qquad \norm{v}_{\DSH,t}:=|\langle\mu_t,v\rangle|+\norm{dd^cv}_*.
\]
If $dd^cv=R^+-R^-$, then $R^+$ and $R^-$ are cohomologous and have the same mass. These are equivalent norms on $\DSH(\P^k)$. See \cite[p.~283 and Proposition~A.43]{Dinh2010}.

\medskip

\begin{prop}
\label{prop:uniform-DSH-estimates}
There exist $a,C>0$ such that, for every $t\in K$ and every function satisfying $\norm{v}_{\DSH}\leq1$,
\begin{equation}\label{eq:uniform-DSH-integrability}
    \int_{\P^k}e^{a|v|}\,d\mu_t\leq C,
\end{equation}
and
\begin{equation}\label{eq:uniform-DSH-norms}
    C^{-1}\norm{v}_{\DSH} \leq\norm{v}_{\DSH,t} \leq C\norm{v}_{\DSH}.
\end{equation}
\end{prop}

\begin{proof}
By Proposition~\ref{prop:uniform-moderation}, the measures $\mu_t$, $t\in K$, are uniformly moderate. The estimate \eqref{eq:uniform-DSH-integrability} follows from \cite[p.~187 and Proposition A.42]{Dinh2010}. In particular,
\begin{equation}\label{eq:norm equivalence}
    \sup_{t\in K}\sup_{\norm{v}_{\DSH}\leq1}|\langle\mu_t,v\rangle|\leq C
\end{equation}
for some uniform constant $C>0$.

To prove \eqref{eq:uniform-DSH-norms}, define $c_v:=\int_{\P^k}v\,d\sigma$ and $ w:=v-c_v.$ By the equivalence of the fixed norms on $\DSH(\P^k)$ recalled in \cite[p.~283]{Dinh2010}, $\norm{w}_{\DSH}\leq C\norm{dd^cv}_*$ for some uniform constant $C>0$.

Since $\mu_t$ is a probability measure, by (\ref{eq:norm equivalence}) we have
\[
    |c_v| \leq |\langle\mu_t,v\rangle|+|\langle\mu_t,w\rangle| \leq |\langle\mu_t,v\rangle|+C\norm{dd^cv}_*.
\]
Consequently,
\[
    \norm{v}_{\DSH} \leq \norm{w}_{\DSH}+|c_v| \leq C\bigl(|\langle\mu_t,v\rangle|+\norm{dd^cv}_*\bigr) =C\norm{v}_{\DSH,t}.
\]
Conversely, we also have
\[
    \norm{v}_{\DSH,t} =|\langle\mu_t,v\rangle|+\norm{dd^cv}_* \leq C\norm{v}_{\DSH}.
\]
We note that all constants are independent of $t\in K$. The proof is finished.
\end{proof}

\medskip

For $t\in K$, following \cite{Dinh2010}, we define the following operator $\La_t$: for a real-valued function $v$ on $\P^k$, define
\[
    \La_t v(z):=d^{-k}\sum_{f_t(w)=z}v(w),
\]
where preimages are counted with multiplicity. If $v$ is a H\"older continuous function, then $\La_t v$ is still H\"older continuous, but may not have the same H\"older exponent.

By \cite[Proposition~1.81]{Dinh2010}, the operator $\La_t$ extends uniquely to a bounded operator of norm one on $L^2(\mu_t)$ and is the adjoint of the operator $v\mapsto v\circ f_t$.
\begin{prop}
\label{prop:uniform-transfer-estimates}

For each $0<\alpha\leq1$, there exist $a>0 $ and $L>0$ such that for every $t\in K$, every $n\geq0$, and every $v$ with $\langle\mu_t,v\rangle=0$ and $\norm{v}_{C^\alpha}\leq1$, we have
\begin{equation}\label{eq:uniform-transfer-moment}
    \int_{\P^k}\exp\left(a d^{n\alpha/2} |\La_t^nv|\right)\,d\mu_t\leq L.
\end{equation}

\end{prop}

\begin{proof}
By \cite[p.~186, proof of Theorem~1.35]{Dinh2010}, we have, for every $n\geq 0$ and $w\in\DSH(\P^k)$,
\[
    \norm{dd^c\La_t^n w}_*\leq d^{-n}\norm{dd^cw}_*.
\]

Combining this with Proposition~\ref{prop:uniform-DSH-estimates}, we can follow the proofs of \cite[Corollaries~1.41 and~1.42]{Dinh2010} to obtain constants $a$ and $L$ independent of $t\in K$.
\end{proof}

\medskip

\begin{proof}[Proof of Theorem~\ref{thm:uniform-large-deviations}]
Let $D:=\diam(\P^k)$ and $H:=(1+D^\alpha)M$. For $t\in K$, we define a function
\[
    v_t:=H^{-1}\bigl(\phi_t-\langle\mu_t,\phi_t\rangle\bigr).
\]
Since $\norm{\phi_t-\langle\mu_t,\phi_t\rangle}_{C^0}\leq D^\alpha M$, we have $\langle\mu_t,v_t\rangle=0$ and $\norm{v_t}_{C^\alpha}\leq1$. Choose $0<a\leq1$ and $L\geq2$ as in Proposition~\ref{prop:uniform-transfer-estimates} and define $\psi_t:=av_t$ and $\delta:=d^{\alpha/2}$. By \eqref{eq:uniform-transfer-moment}, we have $\langle\mu_t,\psi_t\rangle=0$, $\norm{\psi_t}_{C^0}\leq1$ and, for every $n\geq 0$,
\begin{equation}\label{eq:normalized-transfer-moment}
    \int_{\P^k}e^{\delta^n|\La_t^n\psi_t|}\,d\mu_t\leq L.
\end{equation}

Fix a parameter $t\in K$. We write instead $F:=f_t$, $\mu:=\mu_t$, $\La:=\La_t$ and $\psi:=\psi_t$. We will follow the proof of \cite[Theorem~6.1]{DNS2010}, keeping track of the dependence of the constants. Choose $\rho>1$ with $\rho^5<\delta$ and define $\theta:=\rho^5/\delta$, $c_0:=1-\theta,$ and
\[
    \Phi:=\sum_{n\geq0}\rho^{5n}|\La^n\psi|.
\]

By \cite[proof of Lemma~5.10]{DNS2010} and \eqref{eq:normalized-transfer-moment}, we have
\begin{equation}\label{eq:weighted-transfer-moment}
    \int_{\P^k}e^{c_0\Phi}\,d\mu \leq c_0\sum_{n\geq0}\theta^n \int_{\P^k}e^{\delta^n|\La^n\psi|}\,d\mu\leq L.
\end{equation}
In particular, the series $u:=-\sum_{n\geq1}\La^n\psi$ converges absolutely a.e. with respect to $\mu$ and also in $L^2(\mu)$, and $|u|\leq\Phi$. Define
\[
    \xi:=\psi-u+u\circ F.
\]
This is Gordin's martingale--coboundary decomposition \cite{Gordin1969}, in the form given in \cite[Lemma~5.3]{DNS2010}. By \cite[proof of Lemma~5.3]{DNS2010}, we have $\La\xi=0$, and
\[
    \sum_{j=0}^{n-1}\psi\circ F^j =\sum_{j=0}^{n-1}\xi\circ F^j+u-u\circ F^n.
\]

The idea is to prove estimates for $\xi$ and $u-u\circ F^n$ separately. By \cite[proofs of Lemmas~5.4 and~5.5]{DNS2010}, using \eqref{eq:weighted-transfer-moment}, for every $n\geq 1$, $r>0$ and $\ell\geq 1$, we have
\begin{align}
    \mu\{|u-u\circ F^n|>nr/2\} &\leq2L e^{-c_0nr/4},
    \label{eq:coboundary-exp-tail}\\
    \mu\{|\xi|>5\ell\} &\leq2L e^{-c_0\rho^{5\ell}}.
    \label{eq:xi-double-exp-tail}
\end{align}
Note that all constants in these estimates are independent of $t$ and of the observable $\psi$.

For $n\geq2$, let $\ell:=\left\lceil\frac{\log n}{5\log\rho}\right\rceil$ and let $b:=5\ell.$ Then $\rho^b\geq n$ and $b\leq5+\log n/\log\rho$. Following \cite[proof of Lemma~5.7]{DNS2010}, we define the Borel sets $E_b$ and $W_b$ and the Borel measurable function $\xi_b$ as
\[
    E_b:=\{|\xi|>b\},\qquad W_b:=F^{-1}(F(E_b)),\qquad \xi_b:=\xi\,\ch_{\P^k\setminus W_b}.
\]
By definition we have $|\xi_b|\leq b$. Since $W_b$ is a union of fibers of $F$, we have $\La\xi_b=0$. By total invariance of $\mu$ and \eqref{eq:xi-double-exp-tail}, we have
\begin{equation}\label{eq:estimate-inverse-Wb}
    \mu\left(\bigcup_{j=0}^{n-1}F^{-j}(W_b)\right) \leq n\mu(W_b)=n\mu(F(E_b)) \leq nd^k\mu(E_b)\leq2Ld^k n e^{-c_0n}.
\end{equation}
By \cite[Lemma~6.2]{DNS2010} and the induction in the proof of \cite[Lemma~5.7]{DNS2010}, we have, for every $\la\in\R$,
\[
    \int_{\P^k}\exp\left(\la\sum_{j=0}^{n-1}\xi_b\circ F^j\right)\,d\mu \leq\left(\frac{e^{\la b}+e^{-\la b}}2\right)^n \leq e^{n\la^2b^2/2}.
\]
For $0<r\leq1$, taking $\la=r/(2b^2)$ and applying the exponential Markov inequality, we obtain

\begin{equation}\label{eq:estimate-xib}
    \mu\left\{\left|\sum_{j=0}^{n-1}\xi_b\circ F^j\right|>nr/2\right\} \leq2e^{-\la nr/2+n\la^2b^2/2} =2e^{-nr^2/(8b^2)}.
\end{equation}

The sums of $\xi$ and $\xi_b$ agree outside the Borel set $\bigcup_{j=0}^{n-1}F^{-j}(W_b)$. Consequently, by \eqref{eq:coboundary-exp-tail}, \eqref{eq:estimate-inverse-Wb} and \eqref{eq:estimate-xib}, we have
\begin{equation}\label{eq:normalized-LDT-combined}
    \mu\{|S_{n,F}\psi|>r\} \leq2Ld^k n e^{-c_0n}+2e^{-nr^2/(8b^2)}+2L e^{-c_0nr/4}.
\end{equation}

\smallskip

By \eqref{eq:normalized-LDT-combined} and the bound $b\leq5+\log n/\log\rho$, there exist constants $h_0>0$ and $C\geq1$ such that, for every $n\geq2$ and $0<r\leq1$,
\begin{equation}\label{eq:normalized-LDT}
    \mu\{|S_{n,F}\psi|>r\} \leq C\exp\left(-\frac{h_0r^2n}{(\log n)^2}\right).
\end{equation}

If $\ep\geq H$, the set on the left-hand side of \eqref{eq:quantitative-uniform-LDT} is empty. Otherwise, we can apply \eqref{eq:normalized-LDT} with $r:=a\ep/H$ and, using the definition of $\psi_t$, obtain \eqref{eq:quantitative-uniform-LDT} with $h:=h_0a^2(1+D^\alpha)^{-2}$. The constants $C$ and $h$ depend only on $f$, $K$ and $\alpha$. The proof is finished.
\end{proof}

\medskip

\section{Relative ergodic theory}
\label{sec:relative-ergodic}

\subsection{Exponential convergence of iterated marked graphs}
\label{subsec:exp-marked-graphs}

Let $f$ be an algebraic family of endomorphisms of $\P^k$ parametrized by $S$ with $\dim S=k$, and let $a$ be a marked point. For $n\geq0$, let $\xi_{a,n}(t)=f_t^n(a(t))$ be the marked point and let $\Gamma_n\subseteq X:=S\times\P^k$ be the graph of $\xi_{a,n}$. In the following, $C^r$ norms are computed with respect to a fixed Hermitian metric on $X$.

Let $R_{f,a}$ be the positive closed $(k,k)$-current on $X$ defined by
\[
    R_{f,a}:=\int_S [X_t]\;d\mu_{f,a},
\]
where $X_t:=\pi^{-1}(t)$.

The following theorem establishes the exponential convergence of the normalized marked graphs $d^{-kn}[\Gamma_n]$ towards $R_{f,a}$. Both the statement and the proof were inspired by the work of De Th\'elin \cite{DeThelin25}. In fact, a weak form of \cite[Theorem 1]{DeThelin25} can be seen as a special case of the key Lemma~\ref{lem:exp-transfer}. In \cite[Theorem 1]{DeThelin25}, the function $\eta$ in Lemma~\ref{lem:exp-transfer} is a product of functions on the parameter space $S$ and the phase space $\P^k$. In Lemma~\ref{lem:exp-transfer} we deal with general functions whose variables cannot be separated.

\begin{thm}\label{thm:exp-main}
For every compact set $K\Subset S$, there is a constant $C_K>0$ such that, for every $n\geq0$ and every smooth $(k,k)$-form $\Om$ supported in $\pi^{-1}(K)$,
\begin{equation}\label{eq:exp-main}
    \left|d^{-kn}\langle[\Gamma_n],\Om\rangle -\langle R_{f,a}, \Om\rangle\right| \leq C_K\norm{\Om}_{C^1}d^{-n/2}.
\end{equation}
In particular,
\[
    d^{-kn}[\Gamma_n]\to R_{f,a}
\]
in the sense of currents.
\end{thm}

\medskip

Before proving Theorem \ref{thm:exp-main}, we first prove some lemmas. We fix balls $U_0\Subset U_1\Subset U\Subset S$. Let $\beta$ be a K\"ahler form on $U$. Let
\[
    S_n:=d^{-n}\xi_{a,n}^*\om_{\FS},\qquad R_n:=d^{-kn}[\Gamma_n].
\]

\medskip

For a real closed $(1,1)$-current $R$ on a relatively compact domain $V\Subset U$, define
\[
    \norm{R}_{*,V}:=\inf_{R=R^+-R^-} \max\bigl\{\norm{R^+}_V,\norm{R^-}_V\bigr\},
\]
where $R^\pm$ are positive closed $(1,1)$-currents of finite mass $\norm{R^\pm}_V:=\int_VR^\pm\wedge\beta^{k-1}$ on $V$. For a function $h$ on $U_1$, we write $\norm{dd^ch}_*:=\norm{dd^ch}_{*,U_1}$. In particular, $\norm{dd^ch}_*\leq C\norm{h}_{C^2(U_1)}$.

\begin{lemma}\label{lem:exp-local}
There is a constant $C>0$ such that, for every $n\geq0$ and every real-valued $h\in C_c^\infty(U_0)$,
\begin{equation}\label{eq:exp-base}
    \left|\int_S h\;d(S_n^k-\mu_{f,a})\right| \leq Cd^{-n}\norm{dd^ch}_{*,U_1}.
\end{equation}
\end{lemma}

\begin{proof}
Let $u$ be a smooth function on $\pi^{-1}(U)$ such that $f^*\om=d\om+dd^cu$. Define
\[
    v_n(t):=-\sum_{j=n}^{\infty}d^{-j-1}u(t,\xi_{a,j}(t)).
\]
Since $u\circ f^j$ is uniformly bounded on $\pi^{-1}(\overline U_1)$, there is $C>0$ independent of $n$ such that
\[
    S_n-T_{f,a}=dd^cv_n,\qquad \norm{v_n}_{C^0(U_1)}\leq Cd^{-n}.
\]
The partial sums $\sum_{j=0}^{n-1}d^{-j-1}u\circ f^j$ are locally uniformly bounded on $\pi^{-1}(U)$. Hence $S_n$ and $T_{f,a}$ have uniformly bounded local p.s.h. potentials. By the Chern--Levine--Nirenberg inequality \cite[Chapter III, Section~3, inequality (3.3)]{Demailly}, for every $p,q\geq0$, $p+q\leq k$, we have:
\[
    \int_{U_1}S_n^p\wedge T_{f,a}^q\wedge\beta^{k-p-q}\leq C.
\]
Let $dd^ch=R^+-R^-$ be a decomposition on $U_1$ into positive closed currents. By the Chern--Levine--Nirenberg inequality \cite[Chapter III, Section~3, inequality (3.3)]{Demailly}, for every $0\leq j\leq k-1$, we have
\[
    \int_{U_0}(R^++R^-)\wedge S_n^j\wedge T_{f,a}^{k-1-j} \leq C\bigl(\norm{R^+}_{U_1}+\norm{R^-}_{U_1}\bigr).
\]
Since $h$ is compactly supported in $U_0$, by integration by parts we have
\[
    \int_S h\;d(S_n^k-T_{f,a}^k) =\sum_{j=0}^{k-1}\int_{U_0} v_n\,dd^ch\wedge S_n^j\wedge T_{f,a}^{k-1-j}.
\]
Consequently,
\[
    \left|\int_S h\;d(S_n^k-T_{f,a}^k)\right| \leq Cd^{-n}\bigl(\norm{R^+}_{U_1}+\norm{R^-}_{U_1}\bigr).
\]
Taking the infimum over all such decompositions proves \eqref{eq:exp-base}. The proof is finished.
\end{proof}

\medskip

Let $\overline S$ be a smooth projective compactification of $S$, let $H$ be an ample line bundle on $\overline S$, and choose a K\"ahler form $\beta$ representing $c_1(H)$. Let $p_n:\overline S\dashrightarrow\P^k$ be the rational extension of $\xi_{a,n}$. Choose a resolution $\tau_n:Z_n\to\overline S$ of this rational map, so that $q_n:=p_n\circ\tau_n:Z_n\to\P^k$ is a morphism. For smooth forms $\theta$ on $\P^k$ and $\eta$ on $\overline S$, we define
\[
    p_n^*\theta:=(\tau_n)_*(q_n^*\theta), \qquad (p_n)_*\eta:=(q_n)_*(\tau_n^*\eta).
\]
Here the pullbacks on the right are the usual pullbacks of smooth forms, while pushforwards are understood in the sense of currents. These definitions are independent of the chosen resolution.

\begin{lemma}
\label{lem:marked-degree-growth}

There is a constant $C>0$, independent of $n$, such that
\begin{equation}\label{eqn:2.4}
    \int_{\overline S}\beta\wedge p_n^*\om_{\FS}^{k-1} \leq Cd^{(k-1)n}.
\end{equation}
\end{lemma}

\begin{proof}
This is the upper degree estimate proved by De Th\'elin \cite[Section~2.2]{DeThelin25}, applied with one marked point.
\end{proof}

\medskip

\begin{lemma}\label{lem:exp-transfer}
For every $\eta\in C_c^\infty(U_0\times\P^k)$, we have
\begin{equation}\label{eq:exp-term}
    \left|\langle R_n-R_{f,a},\eta p^*\sigma\rangle\right| \leq Cd^{-n/2}\norm{\eta}_{C^1},
\end{equation}
where $C$ is independent of $n$ and $\eta$.
\end{lemma}

\begin{proof}
It suffices to consider real-valued $\eta$. For $h\in C_c^\infty(U_0)$, extended by zero to $\overline S$, following De Th\'elin \cite[Section~1.3]{DeThelin25}, we define
\[
    \La_nh:=d^{-kn}(p_n)_*h, \qquad \widetilde\La_nh:=\La_nh-\int_{\P^k}\La_nh\,d\sigma.
\]
Choose $C_0>0$ such that $-C_0\beta\leq dd^ch\leq C_0\beta$ whenever $\norm{h}_{C^2}\leq1$, and let $P_n:=C_0d^{-kn}(p_n)_*\beta$. By Lemma~\ref{lem:marked-degree-growth}, we have $\norm{P_n}\leq Cd^{-n}$. Since pushforward commutes with $dd^c$, we also have $-P_n\leq dd^c\widetilde\La_nh\leq P_n$.

Let $u_n$ be a quasi-p.s.h. function on $\P^k$ satisfying
\[
    dd^cu_n=P_n-\norm{P_n}\om_{\FS}, \qquad \int_{\P^k}u_n\,d\sigma=0.
\]
The functions $u_n\pm\widetilde\La_nh$ have mean zero with respect to the volume $\sigma$. We also have
\[
    dd^c(u_n\pm\widetilde\La_nh)\geq -\norm{P_n}\om_{\FS}.
\]

By \cite[Proposition~2.1]{DinhSibony2006}, there is a uniform constant $C>0$, independent of $n$ and $h$, such that
\[
    u_n\pm\widetilde\La_nh\leq C\norm{P_n}.
\]
Since $\int_{\P^k}u_n\,d\sigma=0$, whenever $\norm{h}_{C^2}\leq1,$ we obtain
\begin{equation}\label{eq:exp-envelope}
    \int_{\P^k}|\widetilde\La_nh|\,d\sigma \leq\int_{\P^k}(C\norm{P_n}-u_n)\,d\sigma =C\norm{P_n}\leq Cd^{-n}.
\end{equation}

Define $\overline{\eta}$ to be the following average:
\[
    \overline\eta(t):=\int_{\P^k}\eta(t,z)\,d\sigma(z).
\]
For each $m\geq 1$, we choose a nonnegative smooth partition of unity $\{\psi_{m,j}\}_j$ on $\P^k$ such that each $\psi_{m,j}$ is supported on a ball of radius $r_m$, and $r_m\to 0$. We choose points $z_{m,j}\in\supp\psi_{m,j}$. The functions
\[
    \eta_m(t,z):=\sum_jh_{m,j}(t)\psi_{m,j}(z), \qquad h_{m,j}(t):=\eta(t,z_{m,j}),
\]
converge uniformly to $\eta$, and $\norm{h_{m,j}}_{C^2}\leq \norm{\eta}_{C^2}$.

By the pointwise estimate $|\widetilde\La_n h_{m,j}|\leq \norm{\eta}_{C^2}(C\norm{P_n}-u_n)$ obtained above and the identity $\sum_j\psi_{m,j}=1$, we have
\[
    \begin{aligned}
        \left|\langle R_n,\eta_m p^*\sigma\rangle -\int_S\overline{\eta_m}\,S_n^k\right| &=\left|\int_{\P^k}\sum_j \psi_{m,j}\widetilde\La_nh_{m,j}\,d\sigma\right|\\
        &\leq Cd^{-n}\norm{\eta}_{C^2}.
    \end{aligned}
\]

Passing to the uniform limit and applying Lemma~\ref{lem:exp-local} to $\overline\eta$, with $\norm{dd^c\overline\eta}_*\leq C\norm{\eta}_{C^2}$, we obtain, for a uniform constant $C>0$,
\begin{equation}\label{eq:exp-transfer-C2}
    \left|\langle R_n-R_{f,a},\eta p^*\sigma\rangle\right| \leq Cd^{-n}\norm{\eta}_{C^2}.
\end{equation}
Since the local masses of $S_n^k$ and $\mu_{f,a}$ are uniformly bounded, we have, for a uniform constant $C>0$,
\begin{equation}\label{eq:exp-transfer-C0}
    \left|\langle R_n-R_{f,a},\eta p^*\sigma\rangle\right| \leq C\norm{\eta}_{C^0}.
\end{equation}
By the interpolation lemma applied to \eqref{eq:exp-transfer-C2} and \eqref{eq:exp-transfer-C0}, we can get a $C^1$ estimate from the $C^2$ and $C^0$ estimates, as in \cite[Section~1.3]{DeThelin25}. Thus we obtain \eqref{eq:exp-term}. The proof is finished.
\end{proof}

\medskip

Another key idea in the proof of Theorem~\ref{thm:exp-main} is to decompose the test form $\Om$ into a purely vertical smooth form $\eta \cdot p^*\sigma$ and a remainder smooth form $Q$ whose restriction to every fiber vanishes. We estimate the pairing $\langle R_n,Q\rangle$ by combining pointwise estimates for differential forms with global volume bounds and Wirtinger's formula.

\begin{proof}[Proof of Theorem~\ref{thm:exp-main}]
After a finite partition of unity in the parameter space $S$, we may assume that $\Om$ is compactly supported in $U_0\times \P^k$.

Let $\eta\in C_c^\infty (U_0\times \P^k)$ be the smooth function defined by $\Om|_{X_t}=\eta(t,\cdot)\sigma$. Let $Q:=\Om-\eta \cdot p^*\sigma$. Then we have
\[
    Q|_{X_t}=0,\qquad \norm{\eta}_{C^1}+\norm{Q}_{C^0}\leq C\norm{\Om}_{C^1},
\]
for some uniform constant $C>0$.

We decompose $Q=\sum_{r=1}^{2k}Q_r$ by horizontal degree. Here by horizontal we mean the local coordinate in  $S$, and $r$ counts the total number of factors coming from the parameter space $S$ (including both $dt_i$ and $d\bar t_i$) in each wedge monomial. There is no degree-zero term in the expression $Q=\sum_{r=1}^{2k}Q_r$ since $Q|_{X_t}=0$.

Locally, we choose a unitary frame $\left\{\Theta_{r,\alpha}\right\} $ for the Hermitian metric $h$ associated to $\om+\pi^*\beta$, which is adapted to the horizontal and vertical directions. By definition, we have $h(\Theta_{r,\alpha},\Theta_{r,\alpha})=1$ and $h(\Theta_{r,\alpha},\Theta_{r',\alpha'})=0$ if $r\neq r'$ or $\alpha\neq \alpha'$. Let
\[
    Q_r=\sum_\alpha q_{r,\alpha}\Theta_{r,\alpha}.
\]
Here the $\Theta_{r,\alpha}$ are the corresponding orthonormal wedge monomials of horizontal degree $r$, and $q_{r,\alpha}$ are smooth functions on the corresponding product chart.

We define the following pointwise norms $|Q_r|_{\om+\pi^*\beta}^2$, which are non-negative smooth functions on $U_0\times \P^k$:
\[
    |Q_r|_{\om+\pi^*\beta}^2 :=\sum_\alpha|q_{r,\alpha}|^2,
\]
and we define
\[
    |Q|_{\om+\pi^*\beta}^2 :=\sum_{r=1}^{2k}|Q_r|_{\om+\pi^*\beta}^2 .
\]
These pointwise norms are independent of the adapted unitary frame, since the induced changes of wedge bases are unitary. See \cite[Chapter~VI, Section~5.1, formula~(5.1)]{Demailly}. Hence they are globally defined on $U_0\times\P^k$.

Replacing $\beta$ by $d^n\beta$, we have
\[
    |Q|_{\om+d^n\pi^*\beta}^2 =\sum_{r=1}^{2k}\sum_\alpha d^{-nr}|q_{r,\alpha}|^2 =\sum_{r=1}^{2k}d^{-nr}|Q_r|_{\om+\pi^*\beta}^2 \leq d^{-n}|Q|_{\om+\pi^*\beta}^2.
\]

Since $(\om+d^n\pi^*\beta)|_{\Gamma_n}=d^n(S_n+\beta),$ there is a uniform constant $C>0$ such that
\[
    d^{-kn}\int_{\Gamma_n\cap\pi^{-1}(U_0)} (\om+d^n\pi^*\beta)^k =\int_{U_0}(S_n+\beta)^k\leq C.
\]
By Wirtinger's formula \cite[Theorem A.2]{Dinh2010}, the volume form induced on $\Gamma_n$ by $\om+d^n\pi^*\beta$ is $(\om+d^n\pi^*\beta)^k/k!$. Bounding the restriction of $Q$ to $\Gamma_n$ by its pointwise norm, we obtain
\begin{equation}\label{eq:exp-horizontal}
    \begin{aligned}
        |\langle R_n,Q\rangle| &\leq Cd^{-kn} \int_{\Gamma_n\cap\pi^{-1}(U_0)} |Q|_{\om+d^n\pi^*\beta} (\om+d^n\pi^*\beta)^k\\
        &\leq Cd^{-n/2}\norm{Q}_{C^0}\, d^{-kn}\int_{\Gamma_n\cap\pi^{-1}(U_0)} (\om+d^n\pi^*\beta)^k\\
        &\leq Cd^{-n/2}\norm{Q}_{C^0}.
    \end{aligned}
\end{equation}

Moreover, since $Q|_{X_t}=0$, by the definition of $R_{f,a}$ we have
\[
    \langle R_{f,a},Q\rangle =\int_S\left(\int_{X_t}Q|_{X_t}\right)d\mu_{f,a}(t)=0.
\]
By \eqref{eq:exp-horizontal} and Lemma~\ref{lem:exp-transfer}, we conclude that
\begin{align*}
    |\langle R_n-R_{f,a},\Om\rangle| &\leq |\langle R_n-R_{f,a},\eta p^*\sigma\rangle| +|\langle R_n,Q\rangle|\\
    &\leq Cd^{-n/2} \bigl(\norm{\eta}_{C^1}+\norm{Q}_{C^0}\bigr)\\
    &\leq Cd^{-n/2}\norm{\Om}_{C^1}.
\end{align*}
The proof is finished.
\end{proof}

\medskip

\subsection{Exponential convergence of iterated bifurcation measures}\label{sec:exp-bif}

In this subsection, we will apply Theorem \ref{thm:exp-main} to get the following exponential convergence of $d^{-kn}[\Gamma_n]\wedge T_f^k$ towards $R_{f,a}\wedge T_f^k$.

Fix a product distance $\dist_X$ on $X=S\times \P^k$ induced by Hermitian metrics on the two factors. For $0<\alpha\leq1$, define the H\"older seminorm and norm by
\[
    [\phi]_\alpha :=\sup_{x\neq y}\frac{|\phi(x)-\phi(y)|}{\dist_X(x,y)^\alpha}, \qquad \norm{\phi}_{C^\alpha} :=\norm{\phi}_{C^0}+[\phi]_\alpha.
\]

\begin{thm}\label{thm:exp-bif}
For every compact set $K\Subset S$, there exist constants $C_K>0$ and $\theta_K>1$ such that, for every $n\geq0$, every $0<\alpha\leq1$, and every $\alpha$-H\"older continuous function $\phi$ supported in $K\times \P^k$, one has
\begin{equation}\label{eq:exp-bif}
    \left| d^{-kn}\langle[\Gamma_n]\wedge T_f^k,\phi\rangle -\langle R_{f,a}\wedge T_f^k,\phi\rangle \right| \leq C_K\norm{\phi}_{C^\alpha}\theta_K^{-\alpha n}.
\end{equation}
\end{thm}

\begin{proof}
Let
\[
    \nu_n:=R_n\wedge T_f^k,\qquad \nu:=R_{f,a}\wedge T_f^k,\qquad \Delta_n:=R_n-R_{f,a}.
\]
Choose a compact neighborhood $K'\Subset S$ of $K$. On a fixed neighborhood of $K'\times \P^k$, let $0<\tau\leq1$ be the H\"older exponent of the local potentials of $T_f$.

We first establish an estimate for smooth test functions. After a finite partition of unity, consider a smooth function $\psi$ supported in a ball $U\Subset S\times \P^k$ where $T_f=dd^cu$. Let $u_\delta$ be a standard convolution regularization of $u$, and let $T_\delta:=dd^cu_\delta$. More precisely, we choose a nonnegative $\chi\in C_c^\infty(B(0,1))$ on $\C^{2k}$ with $\int\chi\,dV=1$, where $dV$ is Lebesgue measure. Choose a smaller ball $U_0$ such that $\supp\psi\Subset U_0\Subset U$. On $U_0$, define
\[
    u_\delta(x):=\int_{\C^{2k}} u(x-\delta y)\chi(y)\,dV(y), \qquad T_\delta:=dd^cu_\delta,
\]
for sufficiently small $\delta>0$. Then $u_\delta$ is smooth and p.s.h.

On $U_0$, there is a constant $C>0$ such that
\begin{equation}\label{eq:green-regularization}
    \norm{u-u_\delta}_{C^0}\leq C\delta^\tau, \qquad \norm{T_\delta^k}_{C^1}\leq C\delta^{-(2k+1)}.
\end{equation}
To prove the bound for $\norm{T_\delta^k}_{C^1}$ in \eqref{eq:green-regularization}, let $\chi_\delta(x):=\delta^{-4k}\chi(x/\delta).$ Then, for $j=2,3$, we have
\[
    \norm{D^ju_\delta}_{C^0} \leq \norm{u}_{C^0}\norm{D^j\chi_\delta}_{L^1} \leq C\delta^{-j}.
\]
Since $T_\delta=dd^cu_\delta$, it follows that
\[
    \norm{T_\delta}_{C^0}\leq C\delta^{-2}, \qquad \norm{T_\delta}_{C^1}\leq C\delta^{-3}.
\]
Each coefficient of $T_\delta^k$ is a sum of products of $k$ coefficients of $T_\delta$. Thus there is a uniform constant $C>0$ such that
\[
    \norm{T_\delta^k}_{C^1}\leq C\delta^{-(2k+1)}.
\]
All constants are independent of $0<\delta\leq1$.

Since $u$ and $u_\delta$ are uniformly bounded, by the Chern--Levine--Nirenberg inequality \cite[Theorem A.31]{Dinh2010}, for every $0\leq j\leq k-1$, we have uniform mass bounds on $U_0$ for
\[
    (R_n+R_{f,a})\wedge T_f^j\wedge T_\delta^{k-1-j}.
\]
By using
\[
    T_f^k-T_\delta^k =dd^c(u-u_\delta)\wedge \sum_{j=0}^{k-1}T_f^j\wedge T_\delta^{k-1-j}
\]
and by integrating by parts, we obtain
\begin{align*}
    &\left| \left\langle \Delta_n\wedge(T_f^k-T_\delta^k),\psi \right\rangle \right|\\
    &\quad= \left| \sum_{j=0}^{k-1} \left\langle (u-u_\delta)\Delta_n\wedge T_f^j \wedge T_\delta^{k-1-j},dd^c\psi \right\rangle \right|\\
    &\quad\leq C\delta^\tau\norm{\psi}_{C^2}.
\end{align*}

On the other hand, applying Theorem~\ref{thm:exp-main} to the smooth form $\psi T_\delta^k$, we get
\[
    |\langle\Delta_n,\psi T_\delta^k\rangle| \leq Cd^{-n/2}\delta^{-(2k+1)}\norm{\psi}_{C^2}.
\]
Thus we get
\[
    |\langle\nu_n-\nu,\psi\rangle| \leq C\norm{\psi}_{C^2} \left(\delta^\tau+d^{-n/2}\delta^{-(2k+1)}\right).
\]
We let $\delta=\delta_0d^{-n/(2(\tau+2k+1))}$ with a fixed sufficiently small $\delta_0>0$. Summing over the partition of unity, we obtain a uniform constant $C>0$ such that for every smooth function $\psi$ supported in $K'\times \P^k$,
\begin{equation}\label{eq:exp-bif-C2}
    |\langle\nu_n-\nu,\psi\rangle| \leq Cd^{-\gamma n}\norm{\psi}_{C^2}.
\end{equation}
Here $\gamma:=\frac{\tau}{2(\tau+2k+1)}.$

\smallskip

We next pass to H\"older test functions. First, $\nu_n$ and $\nu$ have uniformly bounded masses on $K'\times \P^k$. For an $\alpha$-H\"older function $\phi$ supported in $K\times \P^k$, choose smooth regularizations $\phi_\ep$ supported in $K'\times \P^k$ such that
\[
    \norm{\phi-\phi_\ep}_{C^0} \leq C\ep^\alpha\norm{\phi}_{C^\alpha}, \qquad \norm{\phi_\ep}_{C^2} \leq C\ep^{\alpha-2}\norm{\phi}_{C^\alpha}.
\]
The constant $C>0$ can be chosen uniformly for $0<\alpha\leq1$. By \eqref{eq:exp-bif-C2}, we have
\[
    |\langle\nu_n-\nu,\phi\rangle| \leq C\norm{\phi}_{C^\alpha} \left(\ep^\alpha +d^{-\gamma n}\ep^{\alpha-2}\right).
\]
Taking $\ep=\ep_0d^{-\gamma n/2}$, with $\ep_0>0$ fixed and sufficiently small, we get
\begin{equation}\label{eq:exp-bif-holder}
    |\langle\nu_n-\nu,\phi\rangle| \leq C\norm{\phi}_{C^\alpha}\theta_K^{-\alpha n},
\end{equation}
where $\theta_K:=d^{\gamma/2}>1$. The proof is finished.
\end{proof}

\medskip

\subsection{The relative ergodic theorem}

In this subsection, we introduce a local relative version of the class of observables defined by Dupont \cite[Definition 2.1]{Dupont2010}. Let $U\subseteq S$ be a connected open set. We use the product distance $\dist_X$ fixed in Section~\ref{sec:exp-bif}.

\begin{defi}\label{def:singular-observables}
A function
\[
    \psi:U\times\P^k\to\R\cup\{-\infty\}
\]
belongs to the class $\sU(U)$ if:
\begin{enumerate}
\item $e^\psi$ is locally H\"older continuous;
\item $N_\psi:=\{\psi=-\infty\}$ is a possibly empty proper analytic subset of $U\times\P^k$;
\item for every compact set $K\Subset U$, there are constants $r_K,C_K>0$ such that, for every $x\in K\times\P^k$, we have
\[
    \psi(x)\geq r_K\log\delta_\psi(x)-C_K,
\]
where $\delta_\psi(x):=\min\{1,\inf_{y\in N_\psi}\dist_X(x,y)\}$, and $\delta_\psi:=1$ when $N_\psi=\varnothing$.
\end{enumerate}
\end{defi}

In particular, every real-valued locally H\"older continuous function on $U\times\P^k$ belongs to $\sU(U)$.

\medskip

The following is a strong form of the relative ergodic Theorem~\ref{thm:ergodic}, where test functions in $\sU(U)$ are allowed.
\begin{thm}[Strong relative ergodic theorem]\label{thm:ergodic-singular}
Let $U\subseteq S$ be a connected open set and let $\psi\in\sU(U)$. Write $\psi_t(z):=\psi(t,z)$. There exists an integer $n_\psi\geq0$ such that, for $\mu_{f,a}$-a.e. $t\in U$, one has $\psi_t\in L^1(\mu_t)$ and
\[
    \lim_{n\to\infty} \frac1n\sum_{j=n_\psi}^{n_\psi+n-1} \psi\bigl(t,f_t^j(a_t)\bigr) =\langle\mu_t,\psi_t\rangle.
\]
One may take $n_\psi=0$ if $\Gamma_j|_U\not\subseteq N_\psi$ for every $j\geq0$, where $\Gamma_j|_U$ is the graph of $\xi_{a,j}$ over $U$.
\end{thm}
We first establish the following two lemmas. As in the proof of Theorem~\ref{thm:exp-bif}, define
\[
    \nu_n:=d^{-kn}[\Gamma_n]\wedge T_f^k, \qquad \nu:=R_{f,a}\wedge T_f^k.
\]
By invariance of $T_f$, for every compactly supported continuous function $h$ on $X$,
\[
    \langle\nu_n,h\rangle=\int_S h(t,\xi_{a,n}(t))\,d\mu_{f,a}(t),\quad \nu=\int_S\mu_t\,d\mu_{f,a}(t) =(\pi^*T_{f,a})^k\wedge T_f^k.
\]

\medskip

Recall that a positive measure $m$ on a complex manifold $M$ is called \emph{locally moderate} if, for every open set $V\subseteq M$, every compact set $K\Subset V$, and every family $\sF$ of p.s.h. functions on $V$ that is compact in $L^1_{\loc}(V)$, there exist constants $c,C>0$ such that
\begin{equation}\label{eq:estimate-locally-moderate}
    \sup_{u\in\sF}\int_K e^{-cu}\,dm\leq C,
\end{equation}
see \cite[pp.~465--466]{DNS2010}.

\medskip

\begin{lemma}[Exponential estimates near the singular set]
\label{lem:relative-singular-tails}
Let $\psi\in\sU(U)$. For every compact set $K\Subset U$, there exist $b,C,\kappa>0$ such that, for every $R>0$ and $n\geq0$, we have
\begin{align}
    \nu\bigl((K\times\P^k)\cap\{\psi<-R\}\bigr) &\leq Ce^{-bR},
    \label{eq:relative-singular-tail}\\
    \mu_{f,a}\{t\in K:\psi(t,\xi_{a,n}(t))<-R\} &\leq Ce^{-bR}+Ce^{R-\kappa n}.
    \label{eq:marked-singular-tail}
\end{align}
\end{lemma}

\begin{proof}
Since $T_f$, $T_{f,a}$ and $\pi^*T_{f,a}$ have H\"older continuous local potentials, by \cite[Theorem~1.1]{DNS2010}, the measures $\nu$ and $\mu_{f,a}$ are locally moderate. In particular, they give no mass to pluripolar sets.

Choose a compact neighborhood $K'\Subset U$ of $K$. We first show that there are constants $C,\gamma>0$ such that for every $0<r<1$,
\[
    \nu\bigl((K'\times\P^k)\cap\{\delta_\psi<r\}\bigr) \leq Cr^\gamma.
\]
If $N_\psi\cap(K'\times\P^k)=\varnothing$, this is trivial after increasing $C$. Otherwise, we can cover $N_\psi\cap(K'\times\P^k)$ by finitely many balls $V_i$. On a larger neighborhood of $\overline V_i$, we choose a nonzero holomorphic function $h_i$ vanishing on $N_\psi$. Since $\nu$ is locally moderate, we can apply \eqref{eq:estimate-locally-moderate} to the p.s.h. function $\log|h_i|$. Thus there is $\gamma_i>0$ such that
\[
    \int_{V_i}|h_i|^{-\gamma_i}\,d\nu<+\infty.
\]
For sufficiently small $r$, the set $(K'\times\P^k)\cap\{\delta_\psi<r\}$ is covered by the $V_i$, and $|h_i|\leq C_i r$ on its intersection with $V_i$. Letting $\gamma:=\min_i\gamma_i$, we have
\[
    \begin{aligned}
        \nu\bigl((K'\times\P^k)\cap\{\delta_\psi<r\}\bigr) &\leq\sum_i(C_i r)^{\gamma_i} \int_{V_i}|h_i|^{-\gamma_i}\,d\nu \leq Cr^\gamma.
    \end{aligned}
\]
By Definition~\ref{def:singular-observables}(3), we have
\[
    \{\psi<-R\}\cap(K'\times\P^k) \subseteq\{\delta_\psi<e^{(C_{K'}-R)/r_{K'}}\}\cap(K'\times\P^k).
\]
This proves \eqref{eq:relative-singular-tail}.

Since $e^\psi$ is locally H\"older continuous, there exist $0<\alpha\leq1$ and $C>0$ such that the following holds: for every $R>0$, we can construct a function $F_R\in C_c^\alpha(U\times\P^k)$ with the following properties:
\smallskip

(1) $0\leq F_R\leq1$ and $\supp F_R\subseteq K'\times\P^k$;

\smallskip

(2) $F_R=1 \;\text{on }(K\times\P^k)\cap\{\psi<-R\}$, and $F_R=0 \;\text{when }\psi\geq-R+\log2$;

\smallskip

(3) $\norm{F_R}_{C^\alpha}\leq Ce^R$.

\medskip

We apply Theorem~\ref{thm:exp-bif} to the function $F_R$, since $\norm{F_R}_{C^\alpha}\leq Ce^R$, we have
\[
    |\langle\nu_n-\nu,F_R\rangle\bigr| \leq C\norm{F_R}_{C^\alpha}\theta_{K'}^{-\alpha n} \leq Ce^R\theta_{K'}^{-\alpha n}.
\]
By the above estimate and \eqref{eq:relative-singular-tail}, after increasing $C$, we have
\begin{align*}
    &\mu_{f,a}\{t\in K:\psi(t,\xi_{a,n}(t))<-R\}\\
    &\quad\leq\langle\nu_n,F_R\rangle\\
    &\quad\leq\langle\nu,F_R\rangle +Ce^R\theta_{K'}^{-\alpha n}\\
    &\quad\leq \nu\bigl((K'\times\P^k)\cap\{\psi<-R+\log2\}\bigr) +Ce^R\theta_{K'}^{-\alpha n}\\
    &\quad\leq Ce^{-bR}+Ce^{R-\kappa n},
\end{align*}
where $\kappa:=\alpha\log\theta_{K'}>0$. This proves \eqref{eq:marked-singular-tail}. The proof is finished.
\end{proof}

\medskip

\begin{lemma}
\label{lem:relative-singular-integrability}
Let $\psi\in\sU(U)$. Then the following hold.

\smallskip

(1) We have $\psi_t\in L^1(\mu_t)$ for $\mu_{f,a}$-a.e. $t\in U$.

\smallskip

(2) For every compact set $K\Subset U$, there is $A>0$ such that, for $\mu_{f,a}$-a.e. $t\in K$,
\begin{equation}\label{eq:marked-log-bound}
    |\psi(t,\xi_{a,n}(t))|\leq A\log n
\end{equation}
for all sufficiently large $n$.

\smallskip

(3) There exists $n_\psi\geq0$ such that $\psi(t,\xi_{a,n}(t))$ is finite for every $n\geq n_\psi$ and for $\mu_{f,a}$-a.e. $t\in U$. One may take $n_\psi=0$ if $\Gamma_n|_U\not\subseteq N_\psi$ for every $n\geq0$.
\end{lemma}

\begin{proof}
(1) Since $\psi$ is locally bounded above, by \eqref{eq:relative-singular-tail}, we have $\psi\in L^1_{\loc}(\nu)$. By Fubini's theorem, $\psi_t\in L^1(\mu_t)$ for $\mu_{f,a}$-a.e. $t\in U$.

\smallskip

(2) Fix a compact set $K\Subset U$, and let $b,C,\kappa>0$ be the constants in Lemma~\ref{lem:relative-singular-tails} for $K$. Choose $A>0$ with $Ab>2$. By \eqref{eq:marked-singular-tail}, we have
\[
    \begin{aligned}
        &\sum_{n\geq2}\mu_{f,a}\{t\in K:\psi(t,\xi_{a,n}(t))<-A\log n\}\\
        &\qquad\leq C\sum_{n\geq2}\bigl(n^{-Ab}+n^Ae^{-\kappa n}\bigr)<\infty.
    \end{aligned}
\]
By the Borel--Cantelli lemma and since $\psi$ is locally bounded from above, we obtain \eqref{eq:marked-log-bound} after increasing $A$.

\smallskip

(3) If $\mu_{f,a}(U)=0$, we can take $n_\psi=0$. Otherwise, choose a compact set $K_0\Subset U$ with $\mu_{f,a}(K_0)>0$. By \eqref{eq:marked-singular-tail}, with the constants for $K_0$ and $R=\kappa n/2$, we have
\[
    \mu_{f,a}\{t\in K_0:\psi(t,\xi_{a,n}(t))<-\kappa n/2\} \leq Ce^{-b\kappa n/2}+Ce^{-\kappa n/2} <\mu_{f,a}(K_0)
\]
for all sufficiently large $n$. Thus there exists $n_\psi\geq0$ such that $\Gamma_n|_U\not\subseteq N_\psi$ for every $n\geq n_\psi$. Each set $Z_n:=\{t\in U:(t,\xi_{a,n}(t))\in N_\psi\}$ is then a proper analytic subset of $U$. Since $\mu_{f,a}$ is locally moderate, we have $\mu_{f,a}\left(\bigcup_{n\geq n_\psi}Z_n\right)=0.$ The same argument applies with $n_\psi=0$ when every $\Gamma_n|_U$ is not contained in $N_\psi$. The proof is finished.
\end{proof}

\medskip

\begin{proof}[Proof of Theorem~\ref{thm:ergodic-singular}]

Fix a compact set $K\Subset U$ and a compact neighborhood $K'\Subset U$ of $K$. For $R\geq1$, we define $\psi_R:=\max\{\psi,-R\},$ $\psi_{R,t}(z):=\psi_R(t,z).$ Let $b_R(t):=\langle\mu_t,\psi_{R,t}\rangle$ and
\[
    \xi_R(t,z):=\psi_R(t,z)-b_R(t).
\]
Thus for every fixed $t\in U$, $\langle \xi_R(t,z), \mu_t\rangle=0.$

\smallskip

We first estimate the H\"older norm of $\xi_R$. Let $0<\alpha\leq1$ be a H\"older exponent of $e^\psi$ on a small neighborhood of $K'\times\P^k$. Since the function $s\mapsto\log\max\{s,e^{-R}\}$ is $e^R$-Lipschitz, there is $C>0$ independent of $R$ such that
\[
    \norm{\psi_R}_{C^\alpha(K'\times\P^k)}\leq Ce^R.
\]

By \cite[Remark~1.40]{Dinh2010}, applied to the $C^2$ unit ball, and interpolation as in \cite[proof of Corollary~1.42]{Dinh2010}, there exist constants $C>0$ and $0<\tau\leq1$ such that, for every $R\geq1$ and $t,s\in K'$, we have
\[
    \bigl|\langle\mu_t-\mu_s,\psi_{R,s}\rangle\bigr| \leq Cr^{\alpha\tau/2}\norm{\psi_{R,s}}_{C^\alpha} \leq Ce^Rr^{\alpha\tau/2},
\]
where $r$ is the distance between $t$ and $s$ in $S$.

Let $\alpha_0:=\alpha\tau/2$. For $x=(t,z)$ and $y=(s,w)$ in $K'\times\P^k$, we have
\begin{align*}
    &|\xi_R(t,z)-\xi_R(s,w)|\\
    &\quad\leq |\psi_R(t,z)-\psi_R(s,w)| +\norm{\psi_{R,t}-\psi_{R,s}}_{C^0}\\
    &\qquad +\bigl|\langle\mu_t-\mu_s,\psi_{R,s}\rangle\bigr|\\
    &\quad\leq Ce^R\bigl(\dist_X(x,y)^\alpha+r^\alpha+r^{\alpha\tau/2}\bigr)\\
    &\quad\leq Ce^R\dist_X(x,y)^{\alpha_0}.
\end{align*}
Since $\norm{\xi_R}_{C^0}\leq2\norm{\psi_R}_{C^0}\leq Ce^R$, we obtain
\begin{equation}\label{eq:relative-centered-holder}
    \norm{\xi_R}_{C^{\alpha_0}(K'\times\P^k)}\leq Ce^R.
\end{equation}

For $m\geq1$, define the function
\[
    G_{m,R}(t,z):=\frac1m\sum_{\ell=0}^{m-1}\xi_R\circ f^\ell(t,z).
\]
Let $L\geq1$ be the Lipschitz constant for $f$ on $K'\times\P^k$. By \eqref{eq:relative-centered-holder}, we have
\begin{equation}\label{eq:relative-block-holder}
    \norm{G_{m,R}}_{C^{\alpha_0}(K'\times\P^k)} \leq\frac{Ce^R}{m}\sum_{\ell=0}^{m-1}L^{\alpha_0\ell} \leq C\exp\bigl(C(m+R)\bigr)
\end{equation}
for some $C>0$ independent of $m$ and $R$.

\smallskip

Fix $\ep>0$ and $m\geq2$. By \eqref{eq:relative-block-holder}, we can choose a function $H\in C_c^{\alpha_0}(U\times\P^k)$ such that $0\leq H\leq1$, $\supp H\subseteq K'\times\P^k$, $H=1$ on $(K\times\P^k)\cap\{|G_{m,R}|>\ep\}$, and $H=0$ when $|G_{m,R}|\leq\ep/2$. Moreover, there exist $C_\ep>0$ independent of $m$ and $R$, $C>0$ independent of $m$, $R$ and $\ep$,   such that
\[
    \norm{H}_{C^{\alpha_0}} \leq C_\ep\exp\bigl(C(m+R)\bigr).
\]
Applying Theorem~\ref{thm:exp-bif} to the function $H$, we get
\[
    \bigl|\langle\nu_n-\nu,H\rangle\bigr| \leq C\norm{H}_{C^{\alpha_0}}\theta_{K'}^{-\alpha_0 n} \leq C_\ep\exp\bigl(C(m+R)-\kappa n\bigr),
\]
where $\kappa:=\alpha_0\log\theta_{K'}>0$. Thus we  obtain
\begin{align*}
    \mu_{f,a}\{t\in K:|G_{m,R}(t,\xi_{a,n}(t))|>\ep\}\leq\langle\nu,H\rangle +C_\ep\exp\bigl(C(m+R)-\kappa n\bigr),
\end{align*}
where we use \[   \mu_{f,a}\{t\in K:|G_{m,R}(t,\xi_{a,n}(t))|>\ep\}\leq \bigl|\langle\nu_n,H\rangle\bigr|.\]

Since $G_{m,R}(t,\cdot)=S_{m,f_t}\psi_{R,t}-b_R(t)$ and $\norm{\psi_{R,t}}_{C^\alpha}\leq Ce^R$ uniformly for $t\in K'$, by Theorem~\ref{thm:uniform-large-deviations}, applied on $K'$ with $M=Ce^R$, we have
\begin{align*}
    \langle\nu,H\rangle &\leq\int_{K'}\mu_t\{z:|G_{m,R}(t,z)|>\ep/2\} \,d\mu_{f,a}(t)\\
    &\leq C\exp\left(-\frac{h\ep^2e^{-2R}m}{(\log m)^2}\right).
\end{align*}
Combining the above estimates, we obtain
\begin{equation}\label{eq:marked-block-LDT}
    \begin{aligned}
        &\mu_{f,a}\{t\in K:|G_{m,R}(t,\xi_{a,n}(t))|>\ep\}\\
        &\quad\leq C\exp\left(-\frac{h\ep^2e^{-2R}m}{(\log m)^2}\right) +C_\ep\exp\bigl(C(m+R)-\kappa n\bigr),
    \end{aligned}
\end{equation}
where $C, h,\kappa>0$ are independent of $R,m,n,\ep$.

\smallskip

By Lemma~\ref{lem:relative-singular-integrability}(2), we may apply the preceding estimates to a sufficiently small positive multiple of $\psi$, with its own H\"older exponent and constants, so that
\begin{equation}\label{eq:normalized-marked-log-bound}
    |\psi(t,\xi_{a,n}(t))|\leq\tfrac18\log n
\end{equation}
for $\mu_{f,a}$-a.e. $t\in K$ and all sufficiently large $n$. We fix $n_\psi$ as in Lemma~\ref{lem:relative-singular-integrability}(3).

Define the following sequences of positive real numbers for $j\geq 1$.
\[
    n_j:=j^2,\qquad m_j:=n_{j+1}-n_j=2j+1, \qquad R_j:=\tfrac14\log (j+1).
\]
Note that $R_j\geq1$ for all sufficiently large $j$. As $j\to+\infty$, we have
\[
    \frac{m_je^{-2R_j}}{(\log m_j)^2} \asymp\frac{\sqrt j}{(\log j)^2}, \qquad C(m_j+R_j)-\kappa n_j=-\kappa j^2+O(j).
\]
Hence, for every fixed $\ep>0$, the right-hand side of \eqref{eq:marked-block-LDT}, with $n=n_j$, $m=m_j$, and $R=R_j$, is summable in $j$. By the Borel--Cantelli lemma, we have
\begin{equation}\label{eq:truncated-block-convergence}
    \frac1{m_j}\sum_{i=n_j}^{n_{j+1}-1}\psi_{R_j}(t,\xi_{a,i}(t)) -b_{R_j}(t)\to 0
\end{equation}
for $\mu_{f,a}$-a.e. $t\in K$.

For $\mu_{f,a}$-a.e. $t\in K$, for all sufficiently large $j$ and for every $n_j\leq i<n_{j+1}$, we have
\[
    -\psi(t,\xi_{a,i}(t))\leq \tfrac18\log i\leq \tfrac14\log (j+1)=R_j.
\]
Thus $\psi_{R_j}(t,\xi_{a,i}(t))=\psi(t,\xi_{a,i}(t))$ for all $n_j\leq i<n_{j+1}$.

By Lemma~\ref{lem:relative-singular-integrability}(1), we also have $\psi_t\in L^1(\mu_t)$ and hence $b_{R_j}(t)\to\langle\mu_t,\psi_t\rangle$ for $\mu_{f,a}$-a.e. $t\in K$. By \eqref{eq:truncated-block-convergence}, we obtain
\begin{equation}\label{eq:full-block-convergence}
    \frac1{m_j}\sum_{i=n_j}^{n_{j+1}-1}\psi(t,\xi_{a,i}(t)) \to \langle\mu_t,\psi_t\rangle
\end{equation}
for $\mu_{f,a}$-a.e. $t\in K$.

\smallskip

Fix $t$ for which \eqref{eq:full-block-convergence} holds and $\psi(t,\xi_{a,i}(t))$ is finite for every $i\geq n_\psi$, as in Lemma~\ref{lem:relative-singular-integrability}(3). For $N>n_\psi$, let
\[
    A_N(t):=\frac1{N-n_\psi}\sum_{i=n_\psi}^{N-1}\psi(t,\xi_{a,i}(t)).
\]
By \eqref{eq:full-block-convergence}, we have $A_{n_j}(t)\to \langle\mu_t,\psi_t\rangle$, since the finitely many initial terms have zero contribution. For all sufficiently large $j$ and $n_j\leq N<n_{j+1}$, we have
\[
    |A_N(t)-\langle\mu_t,\psi_t\rangle| \leq |A_{n_j}(t)-\langle\mu_t,\psi_t\rangle| +\frac{m_j\bigl(\log n_{j+1}+|\langle\mu_t,\psi_t\rangle|\bigr)}{n_j-n_\psi} \to0,
\]
because $m_j\log n_{j+1}/n_j\to 0$. The proof is finished.
\end{proof}

\medskip

We now deduce Theorem~\ref{thm:ergodic}.

\begin{proof}[Proof of Theorem~\ref{thm:ergodic}]
Since H\"older continuous functions are dense in $C(\P^k,\R)$ for the uniform norm, we may choose a countable dense family of real-valued H\"older functions. By Theorem~\ref{thm:ergodic-singular}, applied to these functions with $n_\psi=0$, their Birkhoff averages converge to their integrals against $\mu_t$ on a set $E$ of full $\mu_{f,a}$-measure. Thus the required weak convergence holds on $E$. The proof is finished.
\end{proof}

We have the following analogue relative ergodic theorem for algebraic families of split maps on $(\P^1)^k$.

\begin{prop}[Relative ergodic theorem for split maps]\label{prop:split-relative-ergodic}
Let $S$ be a smooth complex quasi-projective variety of dimension $k$. Let $\Phi=(f_1,\ldots,f_k)$ be an algebraic family on $(\P^1)^k$ with $\deg f_i=d\geq2$. Let $a:S\to (\P^1)^k$ be a marked point and let $\mu_t:=\bigotimes_{i=1}^k\mu_{f_{i,t}}$. Then $a_t$ is generic for $\mu_t$ for $\mu_{\Phi,a}$-a.e. $t\in S$.

More generally, let $U\subseteq S$ be a connected and open set, and let $\psi\in\sU(U)$ as in Definition~\ref{def:singular-observables}. Then there is an integer $n_\psi\geq0$ such that, for $\mu_{\Phi,a}$-a.e. $t\in U$, we have $\psi_t\in L^1(\mu_t)$ and
\[
    \lim_{n\to\infty}\frac1n\sum_{j=n_\psi}^{n_\psi+n-1} \psi\bigl(t,\Phi_t^j(a(t))\bigr)=\int_{(\P^1)^k}\psi_t\,d\mu_t .
\]
We may take $n_\psi=0$ if none of the graphs of $t\mapsto\Phi_t^j(a(t))$ over $U$ is contained in $N_\psi$.
\end{prop}

\begin{proof}
The proofs of Theorems~\ref{thm:ergodic-singular} and~\ref{thm:ergodic} carry over to $Y=(\P^1)^k$ once we establish the analogue of Lemma~\ref{lem:marked-degree-growth}. Let $H_1$ be an ample divisor on $(\P^1 )^k$ such that the product K\"ahler form satisfies $[\om]=c_1(H_1)$. Let $H_2$ be an ample divisor on $\overline S$ with $[\beta]=c_1(H_2)$. We consider the nef divisor classes
\[
    A_n:=q_n^*H_1,\qquad B_n:=\tau_n^*H_2
\]
on $Z_n$. Let $G$ be a resolution of the closure of the graph of $\Phi$ in $\overline S\times Y\times Y$. Denote its projections by $\pi:G\to\overline S$ and $r_1,r_2:G\to Y$. Since $\Phi_\eta^*H_1\sim dH_1$ on the generic fiber, there is a vertical divisor $E$ on $G$ such that
\[
    r_2^*H_1-d r_1^*H_1\sim E.
\]
By ampleness of $H_2$, we may choose an integer $m>0$ and a divisor $D\in|(d-1)mH_2|$ such that $\pi^*D\geq E$. Thus the nef divisors
\[
    M_i:=r_i^*H_1+m\pi^*H_2,\qquad i=1,2,
\]
satisfy $dM_1-M_2\sim\pi^*D-E\geq0$.

Let $c_n:=(B_n\cdot(A_n+mB_n)^{k-1})$, and let $W_n\subseteq G$ be the closure of the section $t\mapsto(t,p_n(t),p_{n+1}(t))$. The maps $(\pi,r_1)$ and $(\pi,r_2)$ send $W_n$ birationally onto the graph closures of $p_n$ and $p_{n+1}$, respectively. Hence
\[
    \begin{aligned}
        c_{n+1} &=\bigl(\pi^*H_2\cdot M_2^{k-1}\cdot[W_n]\bigr)\\
        &\leq\bigl(\pi^*H_2\cdot(dM_1)^{k-1}\cdot[W_n]\bigr) =d^{k-1}c_n.
    \end{aligned}
\]
The inequality holds, since $\pi^*D-E$ is effective, and the difference of the two intersection numbers is
\[
    \sum_{j=0}^{k-2} \bigl(\pi^*H_2\cdot(\pi^*D-E)\cdot (dM_1)^j\cdot M_2^{k-2-j}\cdot[W_n]\bigr)\geq0
\]
by nefness. Since $A_n$ and $B_n$ are nef, we conclude that
\[
    \int_{\overline S}\beta\wedge p_n^*(\om^{k-1}) =(B_n\cdot A_n^{k-1}) \leq c_n\leq d^{(k-1)n}c_0.
\]
This proves the required estimate.
\end{proof}

\section{The generic transversality theorem}
\label{sec:transversality}

Let $f:S\times\P^k\to S\times\P^k$ be a holomorphic family of degree $d\geq2$ with a marked point $a:S\to\P^k$ and $\dim S=k$. On each relatively compact ball $U\Subset S$ we use the Euclidean metric $\beta=\frac{i}{2}\sum_{j=1}^k dt_j\wedge d\bar t_j$ in the coordinates $t=(t_1,\ldots,t_k)$, and on $\P^k$ we use the Fubini--Study form $\om_{\FS}$.

Following \cite[Section~4.1]{ji2023dao}, we use the notation
\[
    F(t,z):=f_t(z),\qquad \xi_{a,n}(t):=f_t^n(a_t).
\]
Let $\sC_t$ be the critical set of $f_t$. For a linear map $A$ between Hermitian spaces, its operator norm is defined by
\[
    \norm{A}:=\sup_{v\ne0}\frac{\norm{Av}}{\norm{v}}.
\]

\medskip

Let $\partial_tF(t,z):T_tS\to T_{f_t(z)}\P^k$ be the derivative with respect to $t$. For a holomorphic map $g$, we write $dg_x$ for the tangent map at $x$.

\begin{defi}[The transversality condition]\label{def:transversality}
We say that $(f,a)$ satisfies the transversality condition at $s$ if $\xi_{a,n}(s)\nin\sC_{s}$ for every $n\geq0$ and the series
\begin{equation}\label{eq:transversality-series}
    \gamma_a(s) :=(d\xi_{a,0})_{s} +\sum_{j=0}^{+\infty} \bigl((df_{s}^{j+1})_{a_{s}}\bigr)^{-1} \partial_tF(s,\xi_{a,j}(s))
\end{equation}
converges absolutely in the operator norm to a linear isomorphism $T_{s}S\to T_{a_{s}}\P^k$.
\end{defi}

\medskip

The aim of this section is to prove Theorem \ref{thm:ae-transversality}. We will use methods from the theory of positive closed currents and pluripotential theory, together with curvature estimates.

Recall that the Chern curvature of a Hermitian vector bundle $(E,h)$ over a complex manifold $M$ assigns to each tangent vector $v\in T_x M$ a Hermitian endomorphism $R_h(v,\bar v)$ of the fiber $E_x$. The metric $h$ is called \emph{Griffiths semipositive} if $\langle R_h(v,\bar v)u,u\rangle_h\geq0$ for every $v\in T_xM$ and every $u\in E_x$. Its \emph{Ricci form} is the trace of this curvature, equivalently the curvature of the induced metric on $\det E$, which is a closed smooth $(1,1)$-form on $M$. In a local holomorphic frame, $\Ric(h)=-dd^c\log\det h$. In particular, a Griffiths semipositive metric has a semipositive Ricci form. See \cite[Chapters 0 and 1]{Griffiths1978} for an introduction to these notions.

For $b>0$, we consider the K\"ahler form $b\beta\oplus \om_{\FS}$ on $U\times \P^k$. Let $g_b$ be the Hermitian metric associated with $b\beta\oplus \om_{\FS}$. Since $\beta$ is Euclidean and $\om_{\FS}$ is Griffiths semipositive, $g_b$ is Griffiths semipositive. Let $\Gamma_n$ be the graph of the marked point $\xi_{a,n}$ over $U$. Via the isomorphism $\pi: \Gamma_n\to U$, we identify $\Gamma_n$ with $U$.

Let $(E_{n},g_{n,b})$ be the Hermitian vector bundle over $U$ defined by the restriction of the tangent bundle $(T(U\times \P^k), g_b)|_{\Gamma_n}$ to $\Gamma_n$. Let $(T_{n},q_{n,b})$ be the Hermitian vector bundle over $U$ defined by the tangent bundle $(T\Gamma_n, g_b)$ on $\Gamma_n$. Let $(N_{n},h_{n,b})$ be the Hermitian vector bundle over $U$ defined by the normal bundle of $\Gamma_n\subseteq U\times \P^k$. Here $h_{n,b}$ is the quotient metric.

The normal bundle exact sequence induces a holomorphic isometry
\[
    \det E_{n}\simeq\det T_n\tensor\det N_n.
\]
Thus we obtain, using the fact that $g_b$ is a product metric and $\beta$ is flat,
\begin{align}\label{eq:Ricci-formula}
    \Ric(h_{n,b}) &=\Ric(g_{n,b}) -\Ric(q_{n,b}) \notag \\
    &=\Ric(b\beta) +\xi_{a,n}^*\Ric(\om_{\FS}) -\Ric\bigl(q_{n,b}\bigr)\notag \\
    &=\xi_{a,n}^*\Ric(\om_{\FS}) -\Ric\bigl(q_{n,b}\bigr).
\end{align}

Since $(E_{n},g_{n,b})$ is Griffiths semipositive, its quotient $(N_{n},h_{n,b})$ is Griffiths semipositive by \cite[Chapter VII, Prop.~6.10(a)]{Demailly}. In particular $\Ric(h_{n,b})$ is a positive closed smooth $(1,1)$-form.

The induced K\"ahler form of $q_{n,b}$ is $b\beta+\xi_{a,n}^*\om_{\FS}$. By the formula for the difference of the Ricci forms of two K\"ahler metrics,
\[
    \Ric (q_{n,1})-\Ric(q_{n,2}) =dd^c\theta_n,
\]
where $\theta_n$ is a smooth function on $U$ defined by
\[
    \theta_n:=\log\frac{(2\beta+\xi_{a,n}^*\om_{\FS})^k}{(\beta+\xi_{a,n}^*\om_{\FS})^k}.
\]

By \eqref{eq:Ricci-formula}, we have
\begin{equation}\label{eq:dsh-decomposition}
    dd^c(\theta_n)=\Ric(h_{n,2})-\Ric(h_{n,1}),
\end{equation}
where both $\Ric(h_{n,2})$ and $\Ric(h_{n,1})$ are positive closed smooth (1,1)-forms.

Recall that for a ball $V\Subset U$,
\[
    \norm{dd^c\theta_n}_{*,V} =\inf_{dd^c\theta_n=R^+-R^-}\max\{\norm{R^+}_V,\norm{R^-}_V\},
\]
where $R^\pm$ are positive closed $(1,1)$-currents on $V$ and $\norm{R^\pm}_V=\int_V R^\pm\wedge\beta^{k-1}$.

\begin{prop}\label{prop:theta-curvature}
For every ball $V\Subset U$, there is a constant $C_V$ such that
\[
    \norm{dd^c\theta_n}_{*,V}\leq C_V d^n .
\]
\end{prop}

\begin{proof}
Let $b=1$ or $2$. By \eqref{eq:Ricci-formula}, we can choose a local p.s.h. potential $v_n$ of $\Ric(h_{n,b})$ defined by
\[
    v_n:=(k+1)d^n u_n+\log\frac{(b\beta+\xi_{a,n}^*\om_{\FS})^k}{\beta^k}, \qquad dd^c u_n=d^{-n}\xi_{a,n}^*\om_{\FS}.
\]
Here we use the fact that $\Ric(\om_{\FS})=(k+1)\om_{\FS}$. By the proof of Lemma~\ref{lem:exp-local}, $u_n$ is uniformly bounded on $U$. Since $\norm{d\xi_{a,n}}\leq L^n$ on compact subsets for some $L>1$ independent of $n$ and $V$, there exists $C>0$ independent of $n$ and $V$ such that $\norm{v_n}_{L^\infty}\leq Cd^n$. By the Chern--Levine--Nirenberg inequality, there exists $C_V>0$ such that $\norm{\Ric(h_{n,b})}_V\leq C_Vd^n$ for $b=1,2$. By \eqref{eq:dsh-decomposition} we get the conclusion.
\end{proof}

\medskip

For $t\in U$, let $V_n(t)=(d\xi_{a,n})_t:T_tS\to T_{\xi_{a,n}(t)}\P^k$ be the tangent map and let $\om_n:=\beta+\xi_{a,n}^*\om_{\FS}$. Let $s_n(t)$ be the minimal singular value of $V_n(t)$ with respect to $\beta$ and $\om_{\FS}$.
\begin{prop}\label{prop:theta-spectrum}
We have
\[
    \frac{\log 2}{1+s_n(t)^2}\leq\theta_n(t)\leq\frac{k}{1+s_n(t)^2}.
\]
Moreover,
\begin{equation}\label{eq:graph-angle}
    \theta_n\om_n^k\leq k\beta\wedge\om_n^{k-1}.
\end{equation}
\end{prop}

\begin{proof}
Fix $t$ and let $0\leq\sigma_1\leq\cdots\leq\sigma_k$ be the singular values of $V_n(t)$. In a $\beta$-orthonormal eigenbasis of $V_n(t)^*V_n(t)$, the matrix of $q_{n,b}$ is diagonal with entries $b+\sigma_j^2$. Thus we have
\[
    \theta_n(t)=\sum_{j=1}^k\log(1+(1+\sigma_j^2)^{-1}).
\]
Since $(\log 2)x\leq\log(1+x)\leq x$ on $[0,1]$, we get the first inequality. In the same basis, we have
\[
    \Bigl(\sum_{j=1}^k (1+\sigma_j^2)^{-1}\Bigr)\om_n^k =(\tr_{\om_n}\beta)\,\om_n^k =k\beta\wedge\om_n^{k-1}.
\]
Combining this identity with $\theta_n(t)\leq\sum_j (1+\sigma_j^2)^{-1}$, we get \eqref{eq:graph-angle}.
\end{proof}

\medskip

Recall that $S_n=d^{-n}\xi_{a,n}^*\om_{\FS}$. We have $\om_n=d^nS_n+\beta$.
\begin{prop}\label{prop:theta-integral}
For each ball $U_0\Subset U$ there exist $C,\delta>0$ independent of $n$ such that
\[
    \int_{U_0}\theta_n\,d\mu_{f,a}\leq C e^{-\delta n}.
\]
\end{prop}
\begin{proof}
Choose a ball $U_0\Subset V\Subset U$ and a smooth function $\psi\geq0$ on $V$ which vanishes on $U_0$ and equals $k+1$ near $\partial V$. Let
\[
    h_n:=\max\left\{\theta_n-\psi,0\right\}.
\]
Since $0\leq\theta_n\leq k$, the function $h_n$ has compact support in $V$, $h_n=\theta_n$ on $U_0$, and $h_n\leq\theta_n$.

By Proposition~\ref{prop:theta-curvature}, there is a positive closed current $P_n$ on $V$ of mass at most $Cd^n$ such that $dd^c(\theta_n-\psi)\geq-P_n$. Thus we have $dd^c h_n\geq -P_n$. Since $h_n$ has compact support, by Stokes' formula we have
\[
    \norm{P_n+dd^ch_n}_V=\norm{P_n}_V.
\]
Thus $\norm{dd^ch_n}_{*,V}\leq Cd^n$. Applying Lemma~\ref{lem:exp-local} at time $n+m$, we get
\[
    \left|\int_{V} h_n\,d\mu_{f,a}-\int_{V} h_n S_{n+m}^k\right| \leq Cd^{-m}.
\]

Let $\Om:=\beta\oplus \om_{\FS}$ be the K\"ahler form on $U\times \P^k$. We can choose $L>1$ depending only on $f$ and $U$ such that $f^*\Om\leq L\Om$ on $U\times\P^k$. Hence we have
\[
    S_{n+m}\leq d^{-n}L^m\om_n.
\]
Thus by \eqref{eq:graph-angle}, there exists $C>0$ independent of $n$ such that
\[
    \begin{aligned}
        \int_{V}h_n \;S_{n+m}^k &\leq L^{km}d^{-kn}\int_V\theta_n\;\om_n^k\\
        &\leq kL^{km}d^{-n}\int_V\beta\wedge(d^{-n}\om_n)^{k-1} \leq C L^{km}d^{-n},
    \end{aligned}
\]
where the last inequality follows from the uniformly bounded local potentials of $d^{-n}\om_n=S_n+d^{-n}\beta$.

Consequently,
\[
    \int_{U_0}\theta_n\,d\mu_{f,a}= \int_{U_0} h_n\,d\mu_{f,a} \leq C\bigl(d^{-m}+L^{km}d^{-n}\bigr).
\]
We finish the proof by taking $m=\lfloor\ep n\rfloor$ with $0<\ep<\log d/(k\log L)$.
\end{proof}

\medskip

\begin{prop}\label{prop:parameter-inverse-decay}
For $\mu_{f,a}$-a.e. $t\in S$, there exists $\eta_t>0$ such that the smallest singular value of $V_n(t)$ satisfies
\[
    s_n(t)\geq e^{\eta_t n}
\]
for sufficiently large $n$. In particular, $V_n(t)$ is invertible for all sufficiently large $n$.
\end{prop}

\begin{proof}
Fix a ball $U_0\Subset U$ and let $\delta>0$ be as in Proposition~\ref{prop:theta-integral}. By Markov's inequality, for some $C>0$ independent of $n$,
\[
    \mu_{f,a}\bigl(\{t\in U_0:\theta_n(t)>e^{-\delta n/2}\}\bigr) \leq e^{\delta n/2}\int_{U_0}\theta_n\,d\mu_{f,a} \leq C e^{-\delta n/2}.
\]
The right-hand side is summable. By the Borel--Cantelli lemma, for $\mu_{f,a}$-a.e. $t\in U_0$ we have $\theta_n(t)\leq e^{-\delta n/2}$ for all sufficiently large $n$. By Proposition~\ref{prop:theta-spectrum},
\[
    s_n(t)^2\geq(\log 2)e^{\delta n/2}-1.
\]
For such parameters $t\in U_0$ and all sufficiently large $n$, $V_n(t)$ is invertible and $s_n(t)$ is exponentially large. Since we can cover $S$ by countably many balls $U_0$, we finish the proof.
\end{proof}

\medskip

\begin{proof}[Proof of Theorem~\ref{thm:ae-transversality}]
For every $n\geq0$, define
\[
    D_n(t):=(df_t)_{\xi_{a,n}(t)},\qquad W_n(t):=\partial_tF(t,\xi_{a,n}(t)).
\]
For fixed $t\in S$, since $\P^k$ is compact, we have $\sup_n\norm{W_n(t)}<+\infty$. By the chain rule, we have
\begin{equation}\label{eq:transversality-recursion}
    V_{n+1}=D_nV_n+W_n.
\end{equation}
When $V_n$ and $V_{n+1}$ are invertible, let $E_n:=V_{n+1}^{-1}W_n$, which is a linear endomorphism of $T_tS$. By \eqref{eq:transversality-recursion}, we have
\begin{equation}\label{eq:transversality-factorization}
    D_n=V_{n+1}(I-E_n)V_n^{-1},
\end{equation}
where $I$ is the identity map on $T_tS$.

We may assume $\mu_{f,a}>0$. Proposition~\ref{prop:parameter-inverse-decay} in particular implies that there exists $t_*\in S$ such that $V_n(t_*)$ is invertible for all sufficiently large $n$ and $E_n(t_*)\to0$. By \eqref{eq:transversality-factorization}, $D_n(t_*)$ is also invertible for all sufficiently large $n$. We fix an integer $N\geq0$ such that $V_n(t_*)$ and $D_n(t_*)$ are invertible for every $n\geq N$. For each such $n$, the vanishing loci of $\det V_n$ and $\det D_n$ are proper analytic subsets of $S$. These subsets have zero $\mu_{f,a}$-measure. Thus for $\mu_{f,a}$-a.e. $t\in S$, both $V_n(t)$ and $D_n(t)$ are invertible for every $n\geq N$. In particular, for $b=\xi_{a,N}$, the orbit of $b_t=f_t^N(a(t))$ avoids $\sC_t$.

Fix a parameter $s$ such that $V_n(s)$ and $D_n(s)$ are invertible for every $n\geq N$, and the conclusion of Proposition~\ref{prop:parameter-inverse-decay} holds. All maps in the following argument are evaluated at $s$.

For every $m\geq0$, let
\[
    \gamma_m:=\bigl((df_{s}^m)_{b_{s}}\bigr)^{-1}V_{N+m}: T_{s}S\to T_{b_{s}}\P^k.
\]
We have $\gamma_0=V_N$. We only need to show that $\gamma_m$ converges to an invertible $\gamma$.

By the chain rule and \eqref{eq:transversality-factorization}, we obtain
\[
    \gamma_{m+1}=\gamma_m(I-E_{N+m})^{-1}.
\]

By Proposition~\ref{prop:parameter-inverse-decay} and the boundedness of $W_n(s)$, there exist $C,\eta>0$ such that
\[
    \norm{E_{N+m}}\leq Ce^{-\eta m}
\]
for every $m\geq0$. Hence, for all sufficiently large $m$,
\[
    \norm{(I-E_{N+m})^{-1}}\leq1+Ce^{-\eta m}, \qquad \norm{I-E_{N+m}}\leq1+Ce^{-\eta m}.
\]
Using $\prod_{m\geq0}(1+Ce^{-\eta m})<+\infty$, we obtain, for some $M>0$ independent of $m$,
\[
    \sup_{m\geq0}\bigl(\norm{\gamma_m}+\norm{\gamma_m^{-1}}\bigr)\leq M.
\]

We have, for some $C>0$ independent of $m$,
\begin{equation}\label{eq:transversality-product-convergence}
    \norm{\gamma_{m+1}-\gamma_m} =\norm{\gamma_{m+1}E_{N+m}} \leq Ce^{-\eta m}.
\end{equation}
By \eqref{eq:transversality-recursion}, the difference $\gamma_{m+1}-\gamma_m$ is precisely $((df_s^{m+1})_{b_s})^{-1}W_{N+m}$, the $m$-th summand in \eqref{eq:transversality-series} for $b$. Thus the series converges absolutely to $\gamma=\lim_{m\to +\infty} \gamma_m$. Since $\norm{\gamma_m^{-1}}\leq M$, we have $\norm{\gamma v}\geq M^{-1}\norm{v}$ for every $v\in T_sS$, so $\gamma$ is invertible.
\end{proof}

\medskip

We also have the following generic transversality theorem for holomorphic families of split maps on $(\P^1)^k$.

\begin{prop}[Generic transversality for split maps]\label{prop:split-transversality}
Let $S$ be a connected complex manifold of dimension $k$, and let $\Phi=(f_1,\ldots,f_k)$ be a holomorphic family on $(\P^1)^k$ with $\deg f_i=d\geq2$ for every $i$. For every holomorphic marked point $a:S\to (\P^1)^k$, there is an integer $N\geq0$ such that, with $b(t)=\Phi_t^N(a(t))$, the pair $(\Phi,b)$ satisfies the transversality condition of Definition~\ref{def:transversality} for $\mu_{\Phi,a}$-a.e. $t\in S$, with $(\P^1)^k$ in place of $\P^k$.
\end{prop}

\begin{proof}
We can follow exactly the proof of Theorem~\ref{thm:ae-transversality} for endomorphisms of $\P^k$, with only one difference: we replace the Fubini--Study form on $\P^k$ by the product Fubini--Study form on $(\P^1)^k$. The product Fubini--Study form is still Griffiths semipositive, which is sufficient for the argument to carry on.
\end{proof}

\medskip

\section{Non-uniform hyperbolicity and a renormalization procedure}
\label{sec:renormalization}

In this section we prove Theorems~\ref{thm:non-uniform hyperbolicity} and~\ref{thm:product-renormalization}. We first consider the case where the number of marked points is equal to the dimension of the parameter space.

Let $S$ be a smooth irreducible complex quasi-projective variety of dimension $k$. Let
\[
    \Phi=(f_1,\ldots,f_k):S\times(\P^1)^k\to S\times(\P^1)^k
\]
be an algebraic family of split maps with $\deg f_i=d\geq 2$ for every $i$, and let $a=(a_1,\ldots,a_k):S\to(\P^1)^k$ be a marked point. For $t\in S$, let $\mu_{i,t}$ be the Green measure of $f_{i,t}$. Recall that the Green measure $\mu_t$ of $\Phi_t$ and the bifurcation measure $\mu_{\Phi,a}$ of $(\Phi,a)$ are given respectively by
\[
    \mu_t=\bigotimes_{i=1}^k\mu_{i,t},\qquad \mu_{\Phi,a}=\pi_*(T_\Phi^k\wedge[\Gamma_a]),
\]
where $\pi$ is the projection from $S\times(\P^1)^k$ to $S$. For a multi-index $n=(n_1,\ldots,n_k)$, we write
\[
    \xi_{a,n}(t):=\bigl(f_{1,t}^{n_1}(a_{1,t}),\ldots,f_{k,t}^{n_k}(a_{k,t})\bigr).
\]
We use the Fubini--Study metric on $\P^1$.

\subsection{Generic non-uniform hyperbolicity conditions}

\begin{proof}[Proof of Theorem~\ref{thm:non-uniform hyperbolicity}]
By Proposition~\ref{prop:split-relative-ergodic}, for $\mu_{\Phi,a}$-a.e. $t\in S$, the point $a_t$ is generic with respect to $\mu_t$, which proves (1).

Let $N$ be given by Proposition~\ref{prop:split-transversality} and let $b_t:=\Phi_t^N(a_t)$. Then (3) holds. In particular, for $\mu_{\Phi,a}$-a.e. $t\in S$, the orbit of $b_{i,t}$ avoids the critical set of $f_{i,t}$ for every $i$.

For $1\leq i\leq k$, consider the function
\[
    \psi_i(t,z):=\log |(df_{i,t})_{z_i}|,\qquad z=(z_1,\ldots,z_k).
\]
Locally, $\psi_i$ is the sum of the logarithm of the absolute value of a holomorphic function and a smooth function. Thus $\psi_i\in\sU(S)$. See Definition~\ref{def:singular-observables}. By Proposition~\ref{prop:split-relative-ergodic} and the chain rule, we get
\[
    \begin{aligned}
        \lim_{n\to+\infty}\frac1n\log |(df_{i,t}^n)_{b_{i,t}}| &=\lim_{n\to+\infty}\frac1n\sum_{j=0}^{n-1}\psi_i(t,\Phi_t^j(b_t))\\
        &=\int_{\P^1}\log |(df_{i,t})_z|\,d\mu_{i,t}(z)=\chi(f_{i,t}).
    \end{aligned}
\]
This proves (2).
\end{proof}

\medskip

\subsection{A renormalization procedure}

The notion of a hyperbolic time was introduced by Alves \cite[Definition~2.5]{Alves2000}. We use the following variant of the definition of Alves--Bonatti--Viana \cite[Definition~5.1]{ABV2000}.

\begin{defi}[Hyperbolic times]\label{def:hyperbolic-times}
Let $g:\P^1\to\P^1$ be a rational map of degree at least two and let $\sC_g$ be its critical set. Assume that the orbit of $x\in\P^1$ avoids $\sC_g$. Fix $0<\kappa<\la$, $0<\delta<1$ and $C_0>0$. We say that an integer $m\geq1$ is a \emph{$(\la,\kappa,\delta,C_0)$-hyperbolic time} for $(g,x)$ if, for every $0\leq q<m$,
\begin{equation}\label{eq:hyperbolic-time}
    |(dg^{m-q})_{g^q(x)}|\geq C_0e^{\la(m-q)},\qquad \dist(g^q(x),\sC_g)\geq\delta e^{-\kappa(m-q)}.
\end{equation}
\end{defi}

\medskip

We have the following elementary Pliss lemma \cite[Lemma~3.1]{ABV2000}:

\begin{lemma}[Pliss lemma] \label{lem:pliss}
Let $M\geq c_2>c_1>0$ and let $\theta:=(c_2-c_1)/(M-c_1)$. If $s_0,\ldots,s_{n-1}$ are real numbers satisfying $s_j\leq M$ for all $j$ and $\sum_{j=0}^{n-1}s_j\geq c_2n$, then there are at least $\theta n$ integers $m\in\{1,\ldots,n\}$ such that
\[
    \sum_{j=q}^{m-1}s_j\geq c_1(m-q)\quad\text{for every }0\leq q<m.
\]
\end{lemma}

\medskip

We will use hyperbolic times to pull back disks of fixed radius along the marked orbits. The next lemma shows that assertions (1) and (2) of Theorem~\ref{thm:non-uniform hyperbolicity} give us a set of hyperbolic times of arbitrarily large lower density.

\begin{lemma}\label{lem:frequent-hyperbolic-times}
Let $g:\P^1\to\P^1$ be a rational map of degree at least two. Assume that

\smallskip

(1) $x$ is generic with respect to $\mu_g$;

\smallskip

(2) $\chi(g,x)=\chi(g)$.

\smallskip

Then for every $\ep>0$, there exist $0<\kappa<\la<\chi(g)$, $0<\delta<1$, $C_0>0$ and a set $H\subseteq\N$ with $\underline d(H)>1-\ep$ consisting of $(\la,\kappa,\delta,C_0)$-hyperbolic times for $(g,x)$. Moreover, for every $m\in H$ and $0\leq q<m$, we have
\begin{equation}\label{eq:frequent-hyperbolic-times}
    |(dg)_{g^q(x)}|\geq C_0e^{-\kappa(m-q)}.
\end{equation}
\end{lemma}

\begin{proof}
We may assume $0<\ep<1$. Let $u:=\log|dg|$ and $u_B:=\max\{u,-B\}$ for $B>0$. Fix $0<2\kappa<\la_0<\chi(g)$. For $\ell\geq1$, define the function
\[
    Q_{B,\ell}:=\max\left\{\la_0-\frac1\ell \sum_{j=0}^{\ell-1}u_B\circ g^j,0\right\}.
\]
Since $\int u_B\,d\mu_g\geq\chi(g)>\la_0$, by the Birkhoff ergodic theorem we have
\[
    \int_{\P^1} Q_{B,\ell}\,d\mu_g\to0
\]
as $\ell\to+\infty$. Since
\[
    \int_{\P^1} u_B\,d\mu_g\to\chi(g)
\]
as $B\to+\infty$, we may choose $B$ and $\ell$ sufficiently large so that
\[
    \int_{\P^1} Q_{B,\ell}\,d\mu_g+\int_{\P^1} u_B\,d\mu_g-\chi(g) <\frac{\ep\kappa}{2}.
\]
We fix the above $B$ and $\ell$. For each $j\geq 0$, let
\[
    v_j(x):=(Q_{B,\ell}+u_B-u)(g^j(x))\geq0.
\]
Since $Q_{B,\ell}$ and $u_B$ are continuous, we have
\[
    \lim_{n\to+\infty}\frac1n\sum_{j=0}^{n-1}v_j =\int Q_{B,\ell}\,d\mu_g+\int u_B\,d\mu_g-\chi(g) <\frac{\ep\kappa}{2}.
\]

Applying Lemma~\ref{lem:pliss}, we get that at least $(1-\ep/2)n$ integers $m\in\{1,\ldots,n\}$ satisfy
\begin{equation}\label{eq:hyperbolic-time-sums}
    \sum_{j=q}^{m-1}v_j\leq\kappa(m-q)\quad\text{for every }0\leq q<m.
\end{equation}
Let $H$ be the set of all integers $m\geq1$ satisfying \eqref{eq:hyperbolic-time-sums}. We have $\underline d(H)>1-\ep$.

Fix $m\in H$ and $0\leq q<m$. By the definition of $Q_{B,\ell}$ and \eqref{eq:hyperbolic-time-sums}, we get
\[
    \begin{aligned}
        \log |(dg^{m-q})_{g^q(x)}| &=\sum_{j=q}^{m-1}u(g^j(x))\\
        &\geq \la_0(m-q)-\sum_{j=q}^{m-1}v_j-2\ell\norm{u_B}_{L^\infty}\\
        &\geq(\la_0-\kappa)(m-q)-2\ell\norm{u_B}_{L^\infty}.
    \end{aligned}
\]
Moreover, since $0\leq v_q\leq\kappa(m-q)$, we have
\[
    u(g^q(x))\geq -B-v_q\geq-B-\kappa(m-q).
\]
Taking $\la:=\la_0-\kappa$ and $C_0:=\min\{e^{-2\ell\norm{u_B}_\infty},e^{-B}\}$, we obtain the first inequality in \eqref{eq:hyperbolic-time} and the estimate \eqref{eq:frequent-hyperbolic-times}. Finally, there exists $C_g\geq1$ such that
\[
    |(dg)_z|\leq C_g\dist(z,\sC_g)\quad\text{for every }z\in\P^1.
\]
It follows from \eqref{eq:frequent-hyperbolic-times} that the second inequality in \eqref{eq:hyperbolic-time} holds with $\delta:=C_0/C_g$. This finishes the proof.
\end{proof}

\medskip

We will now construct inverse branches at hyperbolic times and study their dependence on the parameter. Fix $g$ and $x$ as in Lemma~\ref{lem:frequent-hyperbolic-times}. Let $(g_t)_{t\in \D^k}$ be a holomorphic family of rational maps with $g_0=g$ parametrized by $\D^k$. We use local coordinates $t=(t_1,...,t_k) $ and let $|t|:=\max_i|t_i|$. Let $(g_t)$ be a holomorphic family of rational maps with $g_0=g$. For $q\geq0$, we choose $\sigma_q\in\PSU(2)$ sending $0$ to $g^q(x)$. Define
\[
    F_q(t,z):=\sigma_{q+1}^{-1}\circ g_t\circ\sigma_q(z).
\]

In the following lemma, $G_{m,t}$ represents an inverse branch of $g_t^m$ in the coordinates $\sigma_m$ at $g^m(x)$ and $\sigma_0$ at $x$.

\begin{lemma}\label{lem:moving-inverse-branches}
Let $H$ be as in Lemma~\ref{lem:frequent-hyperbolic-times}. For every $\eta>0$, there exist $r,C>0$ such that for all sufficiently large $m\in H$, there is a holomorphic family of maps $G_{m,t}:r\D\to\C$, parametrized by $|t|<e^{-\eta m}$, such that $G_{m,0}(0)=0$ and
\begin{equation}\label{eq:moving-inverse-branches}
    g_t^m\circ\sigma_0\circ G_{m,t}=\sigma_m.
\end{equation}
Moreover, for every $w\in r\D$,
\begin{equation}\label{eq:moving-inverse-estimate}
    |G_{m,t}(w)|\leq C\left(|t|+\frac{|w|}{|(dg^m)_x|}\right).
\end{equation}
\end{lemma}

\begin{proof}
Fix $m\in H$. For $q=m-1,\ldots,0$, we solve successively the following equations
\begin{equation}\label{eq:backward-orbit}
    z_m=w,\qquad F_q(t,z_q)=z_{q+1},
\end{equation}
where $z_q=z_q(t,w)$ are holomorphic functions  defined near 0.  By the choice of the $\sigma_q$ and since the orbit of $x$ does not meet the critical set of $g$, we have
\[
    F_q(0,0)=0,\qquad |\partial_z F_q(0,0)|=|(dg)_{g^q(x)}|>0.
\]
Applying the implicit function theorem successively, we get holomorphic functions $z_q=z_q(t,w)$ defined in a neighborhood of $(0,0)$ such that $z_q(0,0)=0$ and \eqref{eq:backward-orbit} holds. We want to show that, for $m$ sufficiently large, all the $z_q$ are defined on $e^{-\eta m}\D^k\times r\D$, where $r>0$ is independent of $m$.

Recall that $\sigma_q,\sigma_{q+1}\in\PSU(2)$ and $F_q(0,0)=0$. By compactness of $\PSU(2)$, the $F_q$ are uniformly bounded on a common neighborhood of $(0,0)$. Thus by Cauchy's estimates, there exist $b,C>0$ independent of $m$ and $q$ such that for $|t|,|z|<b$, we have
\begin{equation}\label{eq:cauchy-estimate}
    |\partial_t F_q(t,z)|\leq C,\qquad |\partial_z F_q(t,z)-\partial_z F_q(0,0)|\leq C(|t|+|z|).
\end{equation}

Let $0<r<b$ be chosen later. Fix $(t_*,w_*)$ with $|t_*|<e^{-\eta m}<b$ and $|w_*|<r$. Denote by $L$ the segment joining $(0,0)$ to $(t_*,w_*)$. We first continue the holomorphic function $z_q$ along $L$. Let $\Om\subseteq L$ be the set of all $(t,w)\in L$ such that the solutions can be continued along the segment from $(0,0)$ to $(t,w)$ and, along this segment, $|z_q|<b$ for every $q$ and
\begin{equation}\label{eq:inverse-distortion}
    \sum_{q=0}^{m-1} \left|\frac{\partial_z F_q(t,z_q)} {\partial_z F_q(0,0)}-1\right|<\frac12.
\end{equation}

We will show that actually $\Om=L$. Clearly, $(0,0)\in\Om$ and $\Om$ is open in $L$. It remains to show that $\Om$ is closed in $L$.

For $(t,w)\in\Om$ and $1\leq\ell\leq m-q$, by \eqref{eq:inverse-distortion}, we have
\begin{equation}\label{eq:product-derivatives}
    \prod_{j=q}^{q+\ell-1}|\partial_z F_j(t,z_j)| \geq\frac12 |(dg^\ell)_{g^q(x)}|.
\end{equation}

Differentiating \eqref{eq:backward-orbit} with respect to $w$ and $t$, respectively, we get
\[
    \partial_w z_q=\frac{\partial_w z_{q+1}} {\partial_z F_q(t,z_q)},\qquad \partial_t z_q=\frac{\partial_t z_{q+1}-\partial_t F_q(t,z_q)} {\partial_z F_q(t,z_q)}.
\]
Since $\partial_w z_m=1$ and $\partial_t z_m=0$, iterating the above identities and using \eqref{eq:cauchy-estimate}, we get, for every $(t,w)\in\Om$,
\begin{equation}\label{eq:inverse-coordinate-bound}
    \begin{aligned}
        |\partial_w z_q(t,w)| &\leq \frac{2}{|(dg^{m-q})_{g^q(x)}|},\\
        |\partial_t z_q(t,w)| &\leq C\sum_{\ell=1}^{m-q} \frac{1}{|(dg^\ell)_{g^q(x)}|}.
    \end{aligned}
\end{equation}
In particular, for fixed $m$, each $z_q$ is Lipschitz continuous on $\Om$. Thus $z_q$ extends continuously to $\overline{\Om}$.

We now show that $\Om$ is closed in $L$. For every $(t,w)\in\overline{\Om}$, by integrating \eqref{eq:inverse-coordinate-bound} along the segment from $(0,0)$ to $(t,w)$, we get
\[
    |z_q(t,w)| \leq \frac{2|w|}{|(dg^{m-q})_{g^q(x)}|} +C|t|\sum_{\ell=1}^{m-q} \frac{1}{|(dg^\ell)_{g^q(x)}|}.
\]

We estimate the two terms separately. For the first one we use that $m$ is a hyperbolic time, see \eqref{eq:hyperbolic-time}. For the second one, note that $\chi(g,x)=\chi(g)>0$ implies
\[
    \max_{0\leq j\leq m}\bigl|\log |(dg^j)_x|-j\chi(g)\bigr|=o(m).
\]
Hence
\[
    \frac{1}{|(dg^\ell)_{g^q(x)}|} =\frac{|(dg^q)_x|}{|(dg^{q+\ell})_x|} \leq e^{-\ell\chi(g)+o(m)}
\]
uniformly for $0\leq q<q+\ell\leq m$. Summing over $\ell$ and using $|t|<e^{-\eta m}$, we get
\[
    |z_q(t,w)|\leq C|w|e^{-\la(m-q)} +e^{-\eta m+o(m)}.
\]
We now estimate the left hand side of \eqref{eq:inverse-distortion}. By \eqref{eq:frequent-hyperbolic-times} and the above estimate with $\ell=1$, we have respectively
\[
    \frac{1}{|\partial_zF_q(0,0)|}\leq Ce^{\kappa(m-q)},\qquad \frac{1}{|\partial_zF_q(0,0)|}\leq e^{o(m)}.
\]
For $(t,w)\in\Om$, by  \eqref{eq:cauchy-estimate} we have 
\[
    \left|\frac{\partial_z F_q(t,z_q)} {\partial_z F_q(0,0)}-1\right| \leq C|w|e^{-(\la-\kappa)(m-q)} +e^{-\eta m+o(m)}.
\]
Since  $\kappa<\la$ and $|w|<r$, we get by summing over $q$ that 
\[
    \sum_{q=0}^{m-1} \left|\frac{\partial_z F_q(t,z_q)} {\partial_z F_q(0,0)}-1\right| \leq Cr+e^{-\eta m+o(m)}.
\]
Fix $r>0$ sufficiently small. For all sufficiently large $m\in H$, the above bound on $|z_q|$ gives $|z_q|<b$ on $\overline\Om$ for every $0\leq q\leq m$. By continuity, on $\overline\Om$ we also have
\[
    \sum_{q=0}^{m-1} \left|\frac{\partial_z F_q(t,z_q)} {\partial_z F_q(0,0)}-1\right|<\frac12.
\]

In particular, none of the $\partial_zF_q(t,z_q)$, $0\leq q<m$, vanishes on $\overline\Om$. By continuity, \eqref{eq:backward-orbit} still holds on $\overline\Om$. Applying again the implicit function theorem at each point of $\overline\Om$, we get $\overline\Om\subseteq\Om$. This proves that $\Om=L$. Thus $z_q$ extends holomorphically on $e^{-\eta m}\D^k\times r\D$.

Let $G_{m,t}(w):=z_0(t,w)$. By \eqref{eq:backward-orbit}, we have \eqref{eq:moving-inverse-branches}. Since $\chi(g,x)>0$, we have
\[
    \sum_{\ell\geq1}\frac{1}{|(dg^\ell)_x|}<+\infty,
\]
and hence, taking $q=0$ in \eqref{eq:inverse-coordinate-bound}, we get
\[
    |\partial_w G_{m,t}(w)|\leq\frac{2}{|(dg^m)_x|}, \qquad |\partial_t G_{m,t}(w)|\leq C.
\]
Since $G_{m,0}(0)=0$, we get \eqref{eq:moving-inverse-estimate}. This finishes the proof.
\end{proof}

\medskip

\begin{proof}[Proof of Theorem~\ref{thm:product-renormalization}]
Let $s\in\La$. We fix $\ep>0$ and $L>1$. For each $I$ with $|I|=k$, let $N_I$ be the integer in Theorem~\ref{thm:non-uniform hyperbolicity} for $(\Phi_I,a_I)$ and $N:=\max_{|I|=k}N_I$.  Let $b(t)=\xi_{a,N}(t)$ be the marked point.   We take local coordinates on $S$ centered at $s$. We may assume that $b_s=0$ and $s=0$. Without loss of generality we may assume $N=0$. For $1\leq i\leq \ell$, let  $g_i:=f_{i,0}$ be the rational map on the fiber $t=0$. 

 By Lemma~\ref{lem:frequent-hyperbolic-times}, for each $1\leq i\leq \ell$ we get a set $A_i$ of hyperbolic times for $(g_i,b_{i,0})$ with $\underline d(A_i)>1-\ep$.  For $n\in A$, let $D_{i,n}:=|(dg_i^{n_i})_{b_{i,0}}|.$ We choose $I=I_n$ consisting of $k$ indices with the largest $D_{i,n}$ and we let  $p_n:=\max_{i\in I_n}D_{i,n}^{-1}$. Thus $D_{j,n}p_n\leq1$ for every $j\nin I_n$. Since there are only finitely many choices of $I$, we may work with a fixed $I$ and take all constants uniformly in $I$.

Until we have proved the claim below, for simplicity of the notation, we write $b$, $\gamma_b$ and $\xi_{b,n}$ for $b_I$, $\gamma_{b_I}$ and $\xi_{b_I,n_I}$, respectively, where $n_I=(n_i)_{i\in I}$. Let $\Phi_t^n:=(f_{i,t}^{n_i})_{i\in I}.$ Let $\eta:=\frac{\log d}{4L}$. By the lower bound on the Lyapunov exponents and $\max_i n_i\leq L\min_i n_i$,  for all sufficiently large $\min_i n_i$ we have
\[
    \bignorm{((d\Phi_0^n)_{b_0})^{-1}}=p_n\leq d^{-\frac14\min_i n_i}\leq e^{-\eta\max_i n_i}.
\]

We apply Lemma~\ref{lem:moving-inverse-branches} in each of the $\ell$ factors at time $n_i\in A_i$, taking the initial rotation $\sigma_{i,0}=\id$ since $b_{i,0}=0$. Denote the corresponding inverse branches and rotations by $G_{i,n,t}$ and $\sigma_{i,n}$, respectively. We use $G_{n,t}$ and $\sigma_n$ to denote their products over $i\in I$. By \eqref{eq:moving-inverse-branches} and \eqref{eq:moving-inverse-estimate}, for $|t|<p_n$ and $w\in r\D^k$ we have
\begin{equation}\label{eq:simultaneous-inverses}
    \Phi_t^n(G_{n,t}(w))=\sigma_n(w),\qquad |G_{n,t}(w)|\leq Cp_n,
\end{equation}
where $r,C>0$ are independent of $n$.

We claim that there exists $0<r_0<r$ independent of $n$ such that when  $\min_i n_i$ is sufficiently large, the equation
\begin{equation}\label{eq:renormalization-equations}
    b_t=G_{n,t}(w)
\end{equation}
admits a holomorphic solution $t_n=t_n(w)$ on $r_0\D^k$ with $t_n(0)=0$ and $|t_n(w)|<p_n$.

Differentiating
\[
    \Phi_t^n(b_t)=\xi_{b,n}(t),\qquad \Phi_t^n(G_{n,t}(0))=\sigma_n(0)
\]
at $t=0$, we get
\[
    \frac{\partial (b_t-G_{n,t}(0))}{\partial t}\bigg|_{t=0} =\bigl((d\Phi_0^n)_{b_0}\bigr)^{-1}(d\xi_{b,n})_0.
\]
Hence
\[
    \frac{\partial (b_t-G_{n,t}(0))}{\partial t}\bigg|_{t=0} \to\gamma_b(0)
\]
as $\min_i n_i\to+\infty$.

Since $0\in\La_{I}$, $\gamma_b(0)$ is an isomorphism. Consider the holomorphic map
\[
    T_n (t,w):=t-\gamma_b(0)^{-1}\bigl(b_t-G_{n,t}(w)\bigr).
\]
We have $T_n(0,0)=0$ and $\partial_t T_n(0,0)\to0$ as $\min_i n_i\to+\infty$. Since $b_0=0$, by \eqref{eq:simultaneous-inverses}, we have
\[
    |T_n(t,w)|\leq Cp_n
\]
on $p_n\D^k\times r\D^k$. By Cauchy's estimates, choosing first $\rho>0$ sufficiently small and then $r_0>0$ sufficiently small, for $\min_i n_i$ sufficiently large, we have
\[
    |\partial_t T_n(t,w)|\leq\frac12,\qquad |T_n(0,w)|\leq\frac{\rho p_n}{2}
\]
for every $|t|\leq\rho p_n$ and $|w|<r_0$. Hence for every $w\in r_0\D^k$, the map $t\mapsto T_n(t,w)$ is a contraction of $\rho p_n\overline{\D}^k$ into itself. Starting from $t=0$ and iterating this map, we get a sequence of holomorphic maps of $w$ converging uniformly to the unique fixed point $t_n(w)$. Thus $t_n(w)$ is holomorphic. By the definition of $T_n$, we have $b_{t_n(w)}=G_{n,t_n(w)}(w)$, which proves the claim.

In the above we only consider the coordinates indexed by $I$. Let $j\nin I$ and we fix this index $j$. For the same holomorphic map $t_n=t_n(w)$ constructed in \eqref{eq:renormalization-equations}, we want to solve the equation $G_{j,n,t_n(w)}(z)=b_{j,t_n(w)}$ in $z$. Let
\[
    F_{j,n}(w,z):=\frac{G_{j,n,t_n(w)}(z)-b_{j,t_n(w)}}{\partial_zG_{j,n,0}(0)} \quad\text{on }r_0\D^k\times r\D.
\]
Recall that $b_{j,0}=0$, $|t_n(w)|<p_n$ and $D_{j,n}p_n\leq 1$.   Since $|\partial_zG_{j,n,0}(0)|=D_{j,n}^{-1}$, by \eqref{eq:moving-inverse-estimate} we get
\[
    |F_{j,n}(w,z)|\leq C\bigl(D_{j,n}|t_n(w)|+|z|\bigr)\leq C(1+r).
\]
We have $F_{j,n}(0,0)=0$ and $\partial_z F_{j,n}(0,0)=1$. Applying the same contraction argument to $z\mapsto z-F_{j,n}(w,z)$ and shrinking $r_0$ independently of $j$ and $n$, we obtain a holomorphic map $z_{j,n}:r_0\D^k\to r\D$ such that $F_{j,n}(w,z_{j,n}(w))=0$. Hence 
\[
    f_{j,t_n(w)}^{n_j}(b_{j,t_n(w)})=\sigma_{j,n}(z_{j,n}(w)).
\]

For $u\in\D^k$, define $\tau_n(u):=t_n(r_0u)$. Then $\tau_n(0)=0$ and $\diam\tau_n(\D^k)\to0$ as $\min_i n_i\to+\infty$. By \eqref{eq:simultaneous-inverses} and \eqref{eq:renormalization-equations}, we get
\[
    \pi_I\circ h_n(u)=\pi_I\circ\xi_{b,n}\circ\tau_n(u)=\sigma_n(r_0u),
\]
where $\pi_I$ is the projection onto the factors indexed by $I$. In particular, $h_n$ and hence $\tau_n$ are holomorphic embeddings. 

Let $J:=\left\{1,...,\ell\right\}\setminus I$.  By the definition of the holomorphic functions $z_{j,n}$, for every $j\in J$, we have 
\[
\pi_j\circ h_n(u)=\pi_j\circ\xi_{b,n}\circ\tau_n(u)=\sigma_{j,n}(z_{j,n}(r_0u)).
\]
By Montel's theorem applied to the holomorphic maps $z_{j,n}$ and the compactness of $\PSU(2)^\ell$, the maps $h_n$ form a normal family. For any subsequential limit $h$, we may pass to a further subsequence along which $I$ is fixed and $\sigma_n\to\sigma\in\PSU(2)^k$. Then $\pi_I\circ h(u)=\sigma(r_0u)$, so $h$ is biholomorphic onto its image. This finishes the proof.
\end{proof}

\medskip

\medskip

\section{Local rigidity of Green measures}
\label{sec:local-rigidity}
The following result is a consequence of the local rigidity theorem in \cite{jixielocal2022}.

Let $k\geq 1$. Let $g_1,...,g_k$ be rational maps on $\P^1$ of degree $d\geq 2$. Let $\nu=\mu_1\tensor\cdots\mu_k$ be the product measure, where $\mu_i$ is the Green measure of $g_i$. Let $U=D_1\times\cdots\times D_k\subseteq (\P^1)^k$ be a polydisk such that $U\cap \supp \nu\neq \emptyset$. Let $\pi:U\to D_1$ and $p:U\to D_2\times \cdots D_k$ be the two projections. Let $\nu_1:=\mu_2\tensor\cdots\mu_k$. When $k=1$, the empty product of disks is a single point and $\nu_1$ is the point mass.
\begin{prop}\label{prop: local rigidity}
Let $g$ be a non-exceptional rational map on $\P^1$ of degree $d$, and let $D\subseteq \P^1$ be a disk. Let $h:U\to D$ be a holomorphic map, and let $c>0$ be such that
\[
    h^*\mu_g\wedge p^*\nu_1=c\;\pi^*\mu_1\wedge p^*\nu_1
\]
where $\mu_g$ is the Green measure of $g$. Then $h$ depends only on the first coordinate, \ie $h=\tilde{h}\circ \pi$ for some holomorphic map $\tilde{h}:D_1\to D$. Moreover, the graph of $\tilde{h}$ is contained in a $(g_1,g)$-preperiodic curve in $\P^1\times \P^1$.
\end{prop}
\begin{proof}
The map $h$ is non-constant since $\pi^*\mu_1\wedge p^*\nu_1\neq 0$. For $t\in D_2\times \cdots\times D_k$, we let $L_t:=p^{-1}(t)$, which is isomorphic to $D_1$. Thus we can write $p^*\nu_1=\int [L_t]\;d\nu_1(t)$. Let $h_t:D_1\to D$ be the holomorphic map obtained from $h$ by fixing $t$. Thus we have
\[
    \int h_t^*\mu_g\;d\nu_1(t)=c\int \mu_1\;d\nu_1(t).
\]
By Fubini's theorem, for $\nu_1$-a.e. $t$ we have $ h_t^*\mu_g=c\mu_1$. Since $g$ is non-exceptional, by \cite[Theorem 1.7]{jixielocal2022}, the graph of $h_t$ is contained in a $(g_1,g)$-preperiodic curve in $\P^1\times \P^1$ for such $t$. Since there are at most countably many $(g_1,g)$-preperiodic curves in $\P^1\times \P^1$ and $\nu_1$ puts no mass on pluripolar sets, there is a $(g_1,g)$-preperiodic curve $\Gamma\subseteq \P^1\times \P^1$ such that the graph of $h_t$ is contained in $\Gamma$ for every $t\in D_2\times \cdots\times D_k$. Hence $h_t$ is independent of $t$, $h=\tilde{h}\circ \pi$ for some holomorphic map $\tilde{h}:D_1\to D$, and the graph of $\tilde{h}$ is contained in $\Gamma$. This finishes the proof.
\end{proof}

\medskip

\section{A non-degenerate case of Theorem \ref{thm:intro-relative-dmm}}
\label{sec:nondegenerate-case}

Let $S$ be a smooth complex quasi-projective variety of dimension $m\geq 1$, and let $\Phi=(f_1,\ldots,f_{m+1})$ be an algebraic family on $(\P^1)^{m+1}$ with $\deg f_i=d\geq2$ for every $i$. Let $a=(a_1,...,a_{m+1}):S\to (\P^1)^{m+1}$ be a marked point. Let $T_i$ be the bifurcation current on $S$ associated with $(f_i,a_i)$.

Throughout this section, we assume that for every $1\leq i\leq m+1$, we have
\begin{equation}\label{eq:non-degeneracy condition}
    \nu_i:=\bigwedge_{j\neq i} T_j\neq 0.
\end{equation}

\medskip

The main result of this section is Theorem \ref{thm:non-degenerate Bogomolov}, which can be seen as a special case of Theorem \ref{thm:intro-relative-dmm}.

\medskip

\subsection{Arithmetic equidistribution and bifurcation measures}
\label{subsec:arithmetic-equidistribution}

We call a sequence of points of $S$ {\em generic} if each proper closed subvariety contains only finitely many terms of the sequence.

\begin{prop}[Arithmetic equidistribution]\label{prop: equidistribution}
Assume that one of the following holds:
\smallskip

(1) the set $\left\{t\in S(\C): \text{$a_t$ is $\Phi_t$-preperiodic} \right\}$ is Zariski dense in $S$;

\smallskip

(2) the triple $(S,\Phi,a)$ is defined over $\overline{\Q}$ and $\left\{t\in S(\overline{\Q}): \widehat{h}_{\Phi_{t}}(a_{t})<\ep \right\}$ is Zariski dense in $S$ for every $\ep>0$.
\smallskip

Then
\[
    \frac{\nu_1}{\nu_1(S)}=\cdots=\frac{\nu_{m+1}}{\nu_{m+1}(S)}.
\]
\end{prop}

\medskip

We first give some preliminaries for Propositions~\ref{prop: equidistribution} and Proposition~\ref{prop: separation}. We use the notation of Yuan--Zhang \cite{yuan2021} for adelic line bundles.

Let $K\subseteq\C$ be a finitely generated field of definition of $(S,\Phi,a)$ containing $\sqrt{-1}$, and $Y$ a model of $S$ over $K$. In case (2) we take $K$ to be a number field. Let $r:=\trdeg_\Q K$.

When $r>0$, we use Moriwaki heights \cite{Moriwaki2000}, following \cite[Section~5.3]{yuan2021}. Let us first explain the choice of the polarization of $K$. Let $E$ be an elliptic curve over $\Q$. Choosing a transcendence basis of $K/\Q$ and a finite morphism $E^r\to(\P^1)^r$ over $\Q$, we may view $K$ and $\Q(E^r)$ as finite extensions of the same rational function field. We replace $K$ by their compositum in $\C$ and let $F$ be the algebraic closure of $\Q$ in $K$. Then $F$ is a number field. Let $X$ be the normalization of $E_F^r$ in $K$. After shrinking $X$, we may assume that the natural map $\rho:X\to E_F^r$ is \'etale. In particular, $X$ is smooth over $F$ and $K=F(X)$.

We endow a symmetric ample line bundle on $E^r$ with its canonical metric and denote by $\overline H$ its pullback by $\rho$. Then $\overline H$ is a nef adelic line bundle on $X$ and satisfies the following Moriwaki condition
\[
    \overline H^{r+1}=0,\qquad \widetilde H^r>0,
\]
where a tilde denotes the geometric part. The first equality follows by applying the projection formula to multiplication by $2$. At the given archimedean place $v$ of $F$, $\om_X:=c_1(\overline H)_v^r$ is a smooth positive volume form.

Shrinking $X$ and $Y$ if necessary, we spread out the data to a smooth morphism $\pi:U\to X$ with generic fiber $Y$. The given embedding of $K$ defines $b_0\in X(\C)$ with $U_{b_0}=S$. Shrinking $S$ does not affect either assertion since the $\nu_i$ put no mass on proper analytic subsets. When $r=0$, we take $F=K$, $X=\Spec F$, $U=Y$, $\om_X=1$ and omit the factors $\overline H$. In this case we use the usual heights.

After shrinking $U$ we may assume that each $f_i$ admit regular homogeneous lifts on $U$. Thus $f_i^*L=dL$, where  $L$ is  the pullback of $\sO_{\P^1}(1)$ to $U\times\P^1$. Let $\overline L_{f_i}$ be the invariant nef adelic line bundle extending $L$, see \cite[Theorem~6.1.1]{yuan2021}. Define 
\[
    \overline L_i:=(\id,a_i)^*\overline L_{f_i},\qquad \sT_i:=c_1(\overline L_i)_v.
\]
By our construction,  $\sT_i|_{U_{b_0}}=T_i$. For $I\subseteq\{1,\ldots,m+1\}$ with $|I|\geq m$, we define
\[
    \overline M_I:=\sum_{i\in I}\overline L_i,\quad R_I:=\sum_{i\in I}\sT_i,\quad \eta_I:=R_I^m\wedge\pi^*\om_X.
\]
By \eqref{eq:non-degeneracy condition} and Guo's integration formula \cite[Theorem~1.2]{Guo2025}, we have
\[
    D_I:=\deg_{\widetilde M_I}(Y/K)=\int_S\Big(\sum_{i\in I}T_i\Big)^m>0,
\]
where we used invariance of geometric intersections under field extension.

\begin{fact}\label{fact:common-measure}
Assume that (1) or (2) in Proposition~\ref{prop: equidistribution} holds. Then for every  $I\subseteq\{1,\ldots,m+1\}$ with $|I|\geq m$, we have 
\[
    \overline M_I^{m+1}\cdot(\pi^*\overline H)^r=0
\]
and the measure $\eta_I/D_I$ on $U(\C)$ is independent of $I$. Moreover, for every $\psi\in C_c(U(\C))$, we have
\[
    \int_{U(\C)}\psi\,d\eta_I=\int_{X(\C)}\left(\int_{U_b}\psi\,(R_I|_{U_b})^m\right)\om_X(b),
\]
where the integral over $U_b$ is a continuous function of $b$. The above equality also holds for every nonnegative Borel function $\psi$ on $U(\C)$.
\end{fact}

\begin{proof}
We first choose a generic sequence $(x_n)$ in $Y(\OK)$. In case (1), we require that $a_{x_n}$ be $\Phi_{x_n}$-preperiodic and in case (2) that $\widehat h_{\Phi_{x_n}}(a_{x_n})<1/n$.

In case (1), by the invariance of $\overline L_{f_i}$, the vector-valued height of $x_n$ with respect to $\overline L_i$ vanishes for every $i$, see \cite[Proposition~6.1.4]{yuan2021}. In case (2), each $\widehat h_{f_{i,x_n}}(a_{i,x_n})$ is nonnegative and their sum is less than $1/n$. Hence the same sequence $(x_n)$ is small with respect to all the $\overline M_I$. Since $\overline M_I$ is nef, by the fundamental inequality \cite[Theorem~5.3.2]{yuan2021}, we have
\[
    0\leq h_{\overline M_I}^{\overline H}(Y)\leq\liminf_{n\to\infty}h_{\overline M_I}^{\overline H}(x_n)=0.
\]
It follows that $\overline M_I^{m+1}\cdot(\pi^*\overline H)^r=0$.

For every $n\geq 1$, let $\Delta(x_n)$ be the Zariski closure of the image of $x_n$ in $U$. By the equidistribution theorem of Yuan--Zhang \cite[Theorems~5.4.3 and~5.4.6]{yuan2021}, we have
\[
    \frac{[\Delta(x_n)(\C)]\wedge\pi^*\om_X}{[K(x_n):K]}\to\frac{\eta_I}{D_I}
\]
in the weak-* sense on $U(\C)$. Since the left-hand side does not depend on $I$, the measure $\eta_I/D_I$ is independent of $I$.

We now prove the integration formula. Since $R_I$ has continuous local potentials, the slices $\langle R_I^m,\pi,b\rangle=(R_I|_{U_b})^m$ are well defined for every $b\in X(\C)$ and depend continuously on $b$.
The desired integration formula then follows from the slicing formula for positive closed currents \cite[Appendix~A.3]{Dinh2010}. The assertion for nonnegative Borel functions follows by the monotone class theorem.

%
\end{proof}

\begin{proof}[Proof of Proposition~\ref{prop: equidistribution}]
We need to compare the measures on the fiber $U_{b_0}=S$. Let $I=\{1,\ldots,m+1\}\setminus\{i\}$.  Fix $\psi\in C_c(U(\C))$. Applying Fact~\ref{fact:common-measure} to $\psi\cdot\pi^*\chi$ for every $\chi\in C_c(X(\C))$, we get that
\[
    \frac{1}{D_I}\int_{U_b}\psi\,(R_I|_{U_b})^m
\]
is independent of $I$ for $\om_X$-a.e. $b\in X(\C)$. Since this function is continuous in $b$ and $\om_X$ has full support, the same holds for every $b$. Taking $b=b_0$  we get
\[
    (R_I|_{U_{b_0}})^m=\Bigl(\sum_{j\neq i}T_j\Bigr)^m=m!\,\nu_i, \qquad D_I=m!\,\nu_i(S),
\]
where we used $T_j^2=0$. Thus $\nu_i/\nu_i(S)$ is independent of $i$. This finishes the proof.
\end{proof}

\medskip

\subsection{A Diophantine approximation result}
\begin{prop}\label{prop: separation}
Let $m=1$. Assume that $a_1$ and $a_2$ are dynamically independent and that (1) or (2) in Proposition~\ref{prop: equidistribution} holds. With the notation of Fact~\ref{fact:common-measure}, let $\nu_{1,b}:=\sT_2|_{U_b}$ for $b\in X(\C)$.

Then for $\om_X$-a.e. $b\in X(\C)$, $\nu_{1,b}$-a.e. $t\in U_b$ and every $A\subseteq\N$ with $\underline d(A)>0$, the sequence $(\Phi_t^n(a_t))_{n\in A}$ has a limit point outside the union of all $\Phi_t$-preperiodic curves.
\end{prop}

\begin{proof}[Proof of Proposition~\ref{prop: separation}]
We follow the proof of \cite[Theorem~3.12]{ji2023dao}. Let
\[
    p_n(t):=(t,\Phi_t^n(a_t)),\qquad
    \eta:=\sT_2\wedge\pi^*\om_X,\qquad
    \sP:=\overline L_2\cdot(\pi^*\overline H)^r.
\]
By Fact~\ref{fact:common-measure} and  nefness, we have $\overline L_1\cdot\sP=0$ and $\overline L_2\cdot\sP=0$.

Fix a smooth projective compactification $U'$ of $U$. Let $\left\{V_n\right\}_{n\geq 1}$ be the set of  all Zariski closures in $U'\times(\P^1)^2$ of the Galois orbits over $F(U)$ of the $\Phi$-preperiodic curves. For $t$ generic over $F$, every $\Phi_t$-preperiodic curve is contained in some $V_{n,t}$ (cf.~\cite[Section~3.2]{ji2023dao}). By our assumption, $p_n(U)\not\subseteq V_i$ for all $n\geq 1$ and $i\geq 1$.

Fix $i\geq 1$ and let  $A_i:=\sO(V_i)$ be the adelic line bundle with a model metric making its canonical section $s_i$ small. Recall that a section $s$ of an adelic line bundle $\overline L$ is called \emph{small} if $\|s\|_{w}\leq 1$ for every place $w$ of $F$. Let $g_i:=-\log\norm{s_i}_v\geq0$ be the Green function. Recall that  $v$ is the archimedean place of $F$ induced by the given embedding $F\hookrightarrow\C$. For any $\psi\in C_c^\infty(U(\C))$ with $0\leq\psi\leq g_i\circ p_n$, let $\overline{\sO}_v(\psi)$ be the trivial adelic line bundle with
$\norm{1}_v=e^{-\psi}$ and the trivial metric at all other places. Then $p_n^*s_i$ is a nonzero small section of
$p_n^*\overline A_i-\overline{\sO}_v(\psi)$. By the nefness of the factors of $\sP$ and
\cite[Lemma~5.2.13(b)]{yuan2021}, we get
\[
\int_{U(\C)}\psi\,d\eta
=\frac12\,\overline{\sO}_v(\psi)\cdot\sP
\leq \frac12\,p_n^*\overline A_i\cdot\sP.
\]
Taking the supremum over all such $\psi$, we obtain
\[
\int_{U(\C)}g_i\circ p_n\,d\eta
\leq \frac12\,p_n^*\overline A_i\cdot\sP.
\]

Let $(e_1,e_2)$ be the bidegree of $V_i$ on the generic fiber and let $\overline N_1$ (resp. $\overline N_2$)  be the pullback of $\overline L_{f_1}$ (resp. $\overline L_{f_2}$) to $U\times(\P^1)^2$ via the first (resp. second)  coordinate. Since $\overline A_i$ and $e_1\overline N_1+e_2\overline N_2$ have isomorphic underlying line bundles on the generic fiber, their difference is bounded above and below by pullbacks of fixed adelic divisors from $U$, as in the proof of \cite[Theorem~5.3.1]{yuan2021}. This comparison uses only the nefness of the factors of $\sP$. Since each $p_n$ is a section, we obtain
\begin{align*}
p_n^*\overline A_i\cdot\sP
&= e_1\,p_n^*\overline N_1\cdot\sP+e_2\,p_n^*\overline N_2\cdot \sP +O_i(1)\\
&=d^n(e_1\,\overline L_1\cdot\sP+e_2\,\overline L_2\cdot\sP)+O_i(1)\\
&=O_i(1).
\end{align*}

Choose $C_i\geq0$ such that $\int_{U(\C)}  g_i\circ p_n\,d\eta\leq C_i$ for all $n$ and let
\[G:=\sum_{i\geq1}2^{-i}\frac{g_i}{1+C_i}.\]
 Then $\int_{U(\C)} G\circ p_n\,d\eta\leq1$ for every $n$. By Fatou's lemma,
\[
    \liminf_{N\to\infty}\frac1N\sum_{n=1}^N G(p_n(t))<+\infty
\]
for $\eta$-a.e. $t$. Also, $\eta$-a.e. $t$ is generic over $F$.  By the slicing formula in Fact~\ref{fact:common-measure}, both properties hold for $\om_X$-a.e. $b$ and $\nu_{1,b}$-a.e. $t\in U_b$.

Fix such a $t$ and any $A\subseteq\N$ with $\underline d(A)>0$. If all limit points along $A$ lay in $\bigcup_{i\geq 1} V_{i,t}$, by compactness and lower semicontinuity, we have $G(p_n(t))\to+\infty$ along $A$, since $G(t,\cdot)$ is infinite on this union. Since $G\geq0$ and $\underline d(A)>0$, the above averages would tend to infinity, a contradiction. This finishes the proof.
\end{proof}

\medskip

\subsection{A non-degenerate case of Theorem \ref{thm:intro-relative-dmm}}

\begin{thm}\label{thm:non-degenerate Bogomolov}
Assume that \eqref{eq:non-degeneracy condition} holds and that each $f_i$ is non-exceptional. In the case $m=1$ we further assume that $a_1$ and $a_2$ are dynamically independent. Then the following assertions hold.

\smallskip

(1) The set of parameters $t\in S(\C)$ for which $a_t$ is $\Phi_t$-preperiodic is not Zariski dense in $S$.

\smallskip

(2) If $(S,\Phi,a)$ is defined over $\overline{\Q}$, then there exists $\ep>0$ such that the set
\[
    \left\{t\in S(\overline{\Q}):\widehat h_{\Phi_t}(a_t)<\ep\right\}
\]
is not Zariski dense in $S$.
\end{thm}

\begin{proof}
Suppose by contradiction that (1) or (2) does not hold. When $m=1$, in order to apply Proposition~\ref{prop: separation}, we first explain how to choose the embedding of $K$ into $\C$. If $r=0$, in particular in case (2), we keep the given embedding. If $r>0$, we are in case (1). Since $F$ is countable, we may choose $b\in X(\C)$ as in Proposition~\ref{prop: separation} which is generic over $F$. The embedding $K=F(X)\inj\C$ defined by $b$ extends to an automorphism of $\C$. Hence non-exceptionality, dynamical independence and the Zariski density of the preperiodic parameters are preserved. By the degree formula in Fact~\ref{fact:common-measure},
\[
    \int_{U_b}\sT_i|_{U_b}=D_{\{i\}}=\int_S T_i>0,\qquad i=1,2.
\]
Thus \eqref{eq:non-degeneracy condition} still holds. In this case we replace $S$ by $U_b$ and keep the same notation.

By Proposition~\ref{prop: equidistribution}, we have $\nu_i=c_i\nu$ for a common probability measure $\nu$ and $c_i:=\nu_i(S)>0$. Recall that $\La\subseteq S$ is the set given by Theorem \ref{thm:product-renormalization}, which has full $\nu$-measure. Since $\nu$ puts no mass on pluripolar sets, we may therefore choose $s\in\La$ so that for every $1\leq i\leq m+1$, $f_{i,s}$ is non-exceptional. If $m=1$, we also choose $s$ satisfying the conclusion of Proposition~\ref{prop: separation}.

Let $\mu_i:=\mu_{i,s}$ be the Green measure of $f_{i,s}$. By Theorem~\ref{thm:non-uniform hyperbolicity}(2), some iterate of each $a_{i,s}$ has a positive Lyapunov exponent and hence lies in the Julia set $\supp\mu_i$. Apply Theorem~\ref{thm:product-renormalization} with $\ep<1/(m+1)$ and $L=2$. Restrict to diagonal times $(n,\ldots,n)$ with $n\in B:=\bigcap_{i=1}^{m+1} A_i$, so that $\underline d(B)>0$. We write $\tau_n$ for $\tau_{(n,\ldots,n)}$. Passing to a subsequence, we have $\tau_n\to s$ and
\[
    h_n:=\xi_{a,n}\circ\tau_n\to h=(h_1,\ldots,h_{m+1})
\]
locally uniformly on $\D^m$, where $h$ is biholomorphic onto its image and $h(0)=\lim\Phi_s^n(a_s)\in\prod_{i=1}^{m+1}\supp\mu_i$. If $m=1$, we first apply Proposition~\ref{prop: separation} to $B$ to ensure that $h(0)$ lies on no $\Phi_s$-preperiodic curve.

Let $h_{i,n}$ be the $i$-th coordinate of $h_n$. Let
\[
    q_{i,n}:=(\tau_n, h_{i,n}): \D^m\to S\times \P^1
\]
be the product map. Since $f_i^*T_{f_i}=dT_{f_i}$, for every fixed $1\leq i\leq m+1$ we have
\begin{equation}\label{eq: intersection-limit}
    d^{mn}\tau_n^*\nu =\frac{1}{c_i}\bigwedge_{j\neq i}q_{j,n}^*T_{f_j} \to \frac{1}{c_i}\bigwedge_{j\neq i}h_j^*\mu_j.
\end{equation}

After relabeling, $z=(h_1,\ldots,h_m)$ gives local coordinates near $0$. On a small polydisk $U$ about $z(0)$, we set $H:=h_{m+1}\circ(h_1,\ldots,h_m)^{-1}$ and let $\pi_j$ be the projection to the $j$-th coordinate, $\pi_j(z)=z_j$, $1\leq j\leq m$. For $1\leq i\leq m$, by comparing the limits for $i$ and $m+1$ in \eqref{eq: intersection-limit}, we have
\begin{equation*}
    H^*\mu_{m+1}\wedge\bigwedge_{\substack{1\leq j\leq m\\ j\neq i}}\pi_j^*\mu_j =\frac{c_i}{c_{m+1}}\bigwedge_{\substack{1\leq j\leq m}}\pi_j^*\mu_j \quad\text{on }U.
\end{equation*}

The right-hand side is nonzero since $z(0)\in\prod_{j=1}^m\supp\mu_j$. By Proposition~\ref{prop: local rigidity}, $H$ depends only on $z_i$ for each $1\leq i\leq m$. If $m\geq2$, this forces $H$ to be a constant, contradicting the above identity. If $m=1$, Proposition~\ref{prop: local rigidity} implies that the graph of $H$ is contained in a $\Phi_s$-preperiodic curve, which contradicts our choice of $h(0)$. The proof is finished.
\end{proof}

\medskip

\section{A mixed Hodge--Riemann relation for geometric adelic~line~bundles}
\label{sec:mixed-HR}

In this section, we use the theory of geometric adelic line bundles developed by Yuan--Zhang \cite{yuan2021} to establish a mixed Hodge--Riemann relation on a quasi-projective variety (Proposition~\ref{prop:HR}(1)). As a consequence, we obtain a proportionality relation between intersection numbers on arbitrary irreducible hypersurfaces (Proposition~\ref{prop:HR}(2)).

\subsection{Integrable adelic divisors and intersection numbers}
Let $U$ be a smooth quasi-projective variety of dimension $m\geq 2$ over an algebraically closed field of characteristic zero. Fix a smooth projective compactification $X_0$ and an effective Cartier divisor $D$ with support $X_0\setminus U$. Let $\sX$ be the system of smooth projective models $X\to X_0$ which are isomorphisms over $U$. We identify divisors with their pullbacks.

For every model divisor $E\in\varinjlim_{X\in\sX}\Div(X)_{\R}$, let
\[
    |E|_D:=\inf\{a\geq0:-aD\leq E\leq aD\}.
\]
Note that $|E|_D<+\infty$ if and only if $E|_U=0$. Thus $|\cdot|_D$ is an extended norm on the space of model divisors, which restricts to a norm on the subspace of model divisors supported on the boundary. We call the topology induced by $|\cdot|_D$ the \emph{boundary topology}. The space of adelic divisors is defined as the completion of the space of model divisors with respect to the boundary topology.

\begin{definition}\label{def:integrable-adelic-divisors}
We say that an adelic divisor is \emph{nef} if it is the limit of a sequence of nef model divisors in the boundary topology. We denote by $\Nef(\sX)$ the cone of nef adelic divisors. An adelic divisor is called \emph{integrable} if it is the difference of two nef adelic divisors. We denote by
\[
    \Int(\sX):=\Nef(\sX)-\Nef(\sX)
\]
the real vector space of integrable adelic divisors.
\end{definition}

\medskip

Let $Z$ be an irreducible closed subvariety of $U$ of dimension $p\geq1$. For every $X\in\sX$, let $Z_X$ be the Zariski closure of $Z$ in $X$. Let $L_1,\ldots,L_p\in\Nef(\sX)$. For every $1\leq i\leq p$, let $(L_{i,n})_{n\geq1}$ be a sequence of nef model divisors converging to $L_i$ in the boundary topology. For each $n$, let $X_n$ be a common model for $L_{1,n},\ldots,L_{p,n}$.

\begin{prodefi}\label{prodefi:adelic-intersection}
	
The  limit
	\[
	(L_1\cdots L_p\mid Z) :=\lim_{n\to\infty}(L_{1,n}\cdots L_{p,n}\cdot Z_{X_n})
	\]
	exists and is independent of the choice of the approximations. We call it the \emph{intersection number} of $L_1,\ldots,L_p$ on $Z$. When $Z=U$, we simply write $(L_1\cdots L_p)$.
\end{prodefi}

\begin{proof}
	Fix an ample divisor $H$ on $X_0$ such that $H-D$ is nef. Let $M_1,\ldots,M_{p-1}$ be nef model divisors and let $E$ be a model divisor with $|E|_D\leq\delta$. On a common model $X$, we have
	\begin{equation}\label{eq:HR-cycle-estimate}
		|(E\cdot M_1\cdots M_{p-1}\cdot Z_X)| \leq\delta(H\cdot M_1\cdots M_{p-1}\cdot Z_X).
	\end{equation}

	We choose $n_0$ sufficiently large such that
	\[
	|L_{i,n}-L_{i,n_0}|_D\leq1 \qquad\text{for all }1\leq i\leq p \text{ and }n\geq n_0.
	\]
	Let $B_i:=L_{i,n_0}+H$. By \eqref{eq:HR-cycle-estimate}, for any nef model divisors $M_1,\ldots,M_{p-1}$, we have
	\[
	(L_{i,n}\cdot M_1\cdots M_{p-1}\cdot Z_X) \leq(B_i\cdot M_1\cdots M_{p-1}\cdot Z_X)
	\]
	on a common model $X$.
	
	By multilinearity, \eqref{eq:HR-cycle-estimate} and successive applications of the above inequality, we obtain for every $n,n'\geq n_0$,
	\[
	\begin{aligned}
		&\left|(L_{1,n}\cdots L_{p,n}\cdot Z_{X_n}) -(L_{1,n'}\cdots L_{p,n'}\cdot Z_{X_{n'}})\right|\\
		&\qquad\leq \sum_{i=1}^p |L_{i,n}-L_{i,n'}|_D \left(H\cdot\prod_{i'\neq i}B_{i'}\cdot Z_{X_{n_0}}\right),
	\end{aligned}
	\]
	where we have used the projection formula.Since the right-hand side tends to zero as $n,n'\to+\infty$, the limit exists. Interlacing two sequences of approximations shows that the limit is independent of the choice of the approximations.
\end{proof}

By multilinearity, we thus get an intersection pairing for integrable adelic divisors and real cycles on $U$. As in the projective case, the intersection number depends only on the adelic line bundles associated with the divisors.

\medskip

\subsection{The integrable norm and intersections with hypersurfaces}

Let $Z\subseteq U$ be an irreducible hypersurface. We would like to compute $(L_1\cdots L_{m-1}\mid Z)$ by intersecting the $L_i$ with the model divisor $Z_X$ and letting $X$ vary. The difficulty is that for a morphism of models $f:Y\to X$, the divisor $f^*Z_X$ may have components in $Y\setminus U$ besides the strict transform $Z_Y$. To estimate the contribution of these components we introduce the following norm.

Fix an ample divisor $A$ on $X_0$ with $A\geq D$. Replacing $D$ by $A$ in the definition of $|\cdot|_D$, we get a norm $|\cdot|_A$ on the space of model divisors $E$ such that $|E|_A<+\infty$. Let $N_A$ be the closure, in the completion of this space, of the cone of nef model divisors of finite $|\cdot|_A$-norm.

\begin{definition}\label{def:integrable-norm}
Let $\Int_A(\sX):=N_A-N_A$. For $L\in\Int_A(\sX)$, we define its \emph{integrable norm} by
\[
    \norm{L}_{\intnorm,A}:=\inf_{L=P-Q,\ P,Q\in N_A}(|P|_A+|Q|_A).
\]
\end{definition}

We may compare this definition with the definition of $\norm{dd^cv}_*$ for a d.s.h.\ function $v$ in Section~\ref{sec:uniform-large-deviations}. By definition, $|L|_A\leq\norm{L}_{\intnorm,A}$. For $L\in N_A$, taking $P=L$ and $Q=0$ we get the equality.

\begin{prop}\label{prop:HR-integrable-norm}
	The following assertions hold.
	
	\smallskip
	
	(1) The space $\Int_A(\sX)$ is complete with respect to the integrable norm.
	
	\smallskip
	
	(2) Every model divisor $E$ with $|E|_A<+\infty$ belongs to $\Int_A(\sX)$.
	
	\smallskip
	
	(3) The intersection pairing of model divisors of finite $|\cdot|_A$-norm extends to a symmetric multilinear pairing on $\Int_A(\sX)$. For every $E,L_2,\ldots,L_m\in\Int_A(\sX)$, we have
	\begin{equation}\label{eq:HR-int}
		|(E\cdot L_2\cdots L_m)| \leq (A^m)|E|_A \prod_{i=2}^m\norm{L_i}_{\intnorm,A}.
	\end{equation}
\end{prop}
\begin{proof}
(1) Let $(L_n)_{n\geq 1}$ be  a sequence of adelic divisors such that $\sum_n\norm{L_n}_{\intnorm,A}<+\infty$. We may write $L_n=P_n-Q_n$ with $P_n,Q_n\in N_A$ and $\sum_n(|P_n|_A+|Q_n|_A)<+\infty$. Thus $\sum_n P_n$ and $\sum_n Q_n$ converge for $|\cdot|_A$. Since $N_A$ is closed, the tails of both series are elements of $N_A$, on which the integrable norm and $|\cdot|_A$ norm coincide. Hence $\sum_n L_n$ converges for the integrable norm.
	
	\smallskip
	
	(2) Let $f:X\to X_0$ be a model on which $E$ is defined and let $H$ be an ample divisor on $X$. For $\ell$ large enough, the divisor $H':=H+f^*(\ell A-f_*H)$ is ample. Since  $H-f^*f_*H$ is exceptional, $H'$ is supported on $f^*A$. For $\ell'$ large enough, both $E+\ell' H'$ and $\ell' H'$ are ample and have finite $|\cdot|_A$-norm. By taking their difference, we get (2).
	
	\smallskip
	
	(3) Assume first that $E,L_2,\ldots,L_m$ are model divisors of finite $|\cdot|_A$-norm and that $L_2,\ldots,L_m$ are nef. Since the two divisors $|E|_A A\pm E$ are effective, we have
	\[
	|(E\cdot L_2\cdots L_m)|\leq |E|_A(A\cdot L_2\cdots L_m) \leq (A^m)|E|_A\prod_{i=2}^m|L_i|_A,
	\]
	where the last inequality follows by applying successively the inequalities $L_i\leq |L_i|_A A$ for $2\leq i\leq m$.
	
	As in the previous subsection,  by using the above estimate, we may define the intersection number of $m$ elements of $N_A$ by approximation. By multilinearity, we thus get an intersection pairing on $\Int_A(\sX)$.
	
	Let $E\in\Int_A(\sX)$ and $L_2,\ldots,L_m\in N_A$. Let $E=P-Q$ with $P,Q\in N_A$. We can approximate $P,Q$ and the $L_i$ by nef model divisors, by  passing to the limit in the above inequality, we get
	\[
	|(E\cdot L_2\cdots L_m)|\leq (A^m)|E|_A\prod_{i=2}^m|L_i|_A.
	\]
	In general, for every $2\leq i\leq m$, Let  $L_i=P_i-Q_i$ with $P_i,Q_i\in N_A$. By multilinearity and the above inequality, we have
	\[
	|(E\cdot L_2\cdots L_m)|\leq (A^m)|E|_A\prod_{i=2}^m(|P_i|_A+|Q_i|_A).
	\]
	By taking the infimum over all such decompositions, we get \eqref{eq:HR-int}.
\end{proof}
\medskip

\begin{lem}\label{lem:HR-cycle-test}
Let $Z\subseteq U$ be an irreducible hypersurface and let $L_1,\ldots,L_{m-1}$ be integrable adelic divisors. Then we have
\[
    (L_1\cdots L_{m-1}\mid Z)=\lim_{X\in\sX}(Z_X\cdot L_1\cdots L_{m-1}),
\]
where $Z_X$ is viewed as a model divisor and $\sX$ is ordered by domination.
\end{lem}

\begin{proof}
	By multilinearity, we may assume that $L_1,\ldots,L_{m-1}$ are nef. Let $Z_0:=Z_{X_0}$.
	
	For every integer $\ell\geq1$, we can first blow up the scheme-theoretic intersection of $Z_0$ and $\ell D$, and  take a resolution of	singularities, then we obtain effective model divisors
	\[
	B_\ell:=\min\{Z_0,\ell D\},\qquad G_\ell:=Z_0-B_\ell,\qquad R_\ell:=\ell D-B_\ell,
	\]
	where the minimum is taken coefficientwise and commutes with pullbacks to higher models. Moreover, $G_\ell$ and $R_\ell$ have disjoint supports.
	
	We first show that
	\begin{equation}\label{eq:HR-inf}
		\lim_{X\in\sX}(Z_X\cdot L_1\cdots L_{m-1}) =\inf_{\ell\geq1}(G_\ell\cdot L_1\cdots L_{m-1}).
	\end{equation}
	For any morphism of models $\pi:Y\to X$, we have $Z_Y\leq\pi^*Z_X$. Thus by nefness,  the limit on the left-hand side exists. For every fixed $X$, we have $Z_0-Z_X\leq \ell D$ on $X$ for $\ell$ large enough. Hence on a common model $\pi:Y\to X$ on which $G_\ell$ is defined, we have
	\[
	Z_Y\leq G_\ell=\max\{Z_0-\ell D,0\}\leq\pi^*Z_X.
	\]
	Since the first inequality holds for every $\ell\geq1$, we get \eqref{eq:HR-inf}.
	
	Let $L_{i,n}$ be nef model divisors converging to $L_i$. We claim that
	\[
	(G_\ell\cdot L_{1,n}\cdots L_{m-1,n}) \to (G_\ell\cdot L_1\cdots L_{m-1})
	\]
	uniformly in $\ell$.
	
	Choose an ample divisor $A\geq D+Z_0$ on $X_0$ such that $A-D$ and $A-D+Z_0$ are ample and $|L_{i,n}|_A<+\infty$ for all $i,n$. Since $|\cdot|_A\leq|\cdot|_D$, we have
	\[
	C:=\sup_{i,n}\norm{L_{i,n}}_{\intnorm,A} =\sup_{i,n}|L_{i,n}|_A<+\infty.
	\]
	For every $\ell\geq1$, the divisor
	\[
	P_\ell:=A+\frac{G_\ell}{\ell} =A-D+\frac{Z_0}{\ell}+\frac{R_\ell}{\ell}
	\]
	is nef, since $A-D+Z_0/\ell$ is ample and $G_\ell$ and $R_\ell$ have disjoint supports.  Since $0\leq G_\ell\leq A$, we get
	\[
	\norm{G_\ell/\ell}_{\intnorm,A} \leq |P_\ell|_A+|A|_A\leq3.
	\]
	
	Let $E$ be a model divisor with $|E|_D<+\infty$. On a common model, let $E'$ be obtained from $E$ by removing all its components contained in $\Supp R_\ell$.	Since $\ell D=B_\ell+R_\ell$ and $B_\ell\leq A$, we have
	\[
	E\cdot G_\ell=E'\cdot G_\ell,\qquad |\ell E'|_A\leq |E|_D.
	\]
	Applying \eqref{eq:HR-int} to $\ell E'$ and $G_\ell/\ell$ with $E=L_{i,n}-L_{i,n'}$, by multilinearity we obtain
	\[
	\begin{aligned}
		&|(G_\ell\cdot L_{1,n}\cdots L_{m-1,n}) -(G_\ell\cdot L_{1,n'}\cdots L_{m-1,n'})|\\
		&\qquad\leq 3(A^m)C^{m-2} \sum_{i=1}^{m-1}|L_{i,n}-L_{i,n'}|_D.
	\end{aligned}
	\]
	This proves the claim.
	
	By \eqref{eq:HR-inf}, uniform convergence and the projection formula, we conclude that
	\[
	\begin{aligned}
		&\lim_{X\in\sX}(Z_X\cdot L_1\cdots L_{m-1})\\
		&\quad=\inf_{\ell\geq1}(G_\ell\cdot L_1\cdots L_{m-1})\\
		&\quad=\lim_{n\to\infty}\inf_{\ell\geq1} (G_\ell\cdot L_{1,n}\cdots L_{m-1,n})\\
		&\quad=\lim_{n\to\infty} (L_{1,n}\cdots L_{m-1,n}\mid Z)\\
		&\quad=(L_1\cdots L_{m-1}\mid Z).
	\end{aligned}
	\]
	This finishes the proof.
\end{proof}

\medskip

\subsection{The mixed Hodge--Riemann relation}
Let $V:=\Int(\sX)$. Fix nef adelic divisors $M_3,\ldots,M_m$ and we let $M:=M_3\cdots M_m$, with $M=1$ if $m=2$. Let $q$ be the symmetric bilinear form on $V$ defined by
\[
    q(L,N)=(L\cdot N\cdot M),\qquad L,N\in V,
\]
and let $K$ be its radical. Let $Z\subseteq U$ be an irreducible hypersurface. If $L\in K$, then $q(L,Z_X)=0$ for every model $X$. Letting $X$ vary, by Lemma~\ref{lem:HR-cycle-test} we get
\begin{equation}\label{eq:HR-radical}
    L\in K\quad\Longrightarrow\quad (L\cdot M\mid Z)=0.
\end{equation}

\medskip

\begin{prop}\label{prop:HR}
Let $Q$ be the quadratic form associated with $q$, \ie $Q(L)=q(L,L)$ for $L\in V$.

\smallskip
(1) Assume that $Q(B)>0$ for some $B\in V$. For every $L\in V$, we have
\[
    q(B,L)=0\quad\Longrightarrow\quad Q(L)\leq 0,
\]
where equality holds if and only if $L\in K$. In other words, $q$ induces a negative definite form on $B^\perp/K$.

\smallskip
(2) Let $L_1,L_2\in V$ be such that
\[
    Q(L_1)\geq 0,\qquad Q(L_2)\geq 0,\qquad q(L_1,L_2)=0.
\]
Then $L_1$ and $L_2$ are linearly dependent modulo $K$. If moreover there exists $P\in V$ such that $q(P,L_1)>0$ and $q(P,L_2)>0$, let
\[
    c:=\frac{q(P,L_2)}{q(P,L_1)}.
\]
For every irreducible hypersurface $Z\subseteq U$, we have
\[
    (L_2\cdot M\mid Z)=c(L_1\cdot M\mid Z).
\]
\end{prop}

\begin{proof}
	(1) We first deduce the inequality from the Hodge index theorem. Let $B=B^+-B^-$ and $L=L^+-L^-$, where $B^\pm,L^\pm$ are nef. Let $B_n^\pm,L_n^\pm$ and $M_{i,n}$ be nef model divisors on the same model $X_n$ converging respectively to $B^\pm,L^\pm$ and $M_i$. Let
	\[
	B_n=B_n^+-B_n^-,\quad L_n=L_n^+-L_n^-,\qquad q_n(F,G)=(F\cdot G\cdot M_{3,n}\cdots M_{m,n}).
	\]
	By the definition of the intersection numbers, we have
	\[
	\begin{aligned}
		q_n(B_n,B_n)&\to Q(B),\\
		q_n(B_n,L_n)&\to q(B,L),\\
		q_n(L_n,L_n)&\to Q(L).
	\end{aligned}
	\]
	Since $Q(B)>0$, we have $q_n(B_n,B_n)>0$ for $n$ sufficiently large. We claim that for such $n$,
	\[
	q_n(B_n,L_n)^2\geq q_n(B_n,B_n)q_n(L_n,L_n).
	\]
	For $m=2$, this is just the Hodge index theorem on $X_n$. For $m>2$, by continuity we may assume that the $M_{i,n}$ are ample $\Q$-divisors. Taking a general member of a sufficiently divisible multiple of each $M_{i,n}$, we get a smooth complete intersection surface. Applying the Hodge index theorem to the restrictions of $B_n$ and $L_n$ to this surface gives the claim. Letting $n\to\infty$, we get
	\[
	q(B,L)^2\geq Q(B)Q(L).
	\]
	In particular, $Q(L)\leq 0$ for every $L\in B^\perp$. Let $L\in B^\perp$ be such that $Q(L)=0$. For every $N\in B^\perp$ and every $t\in\R$, we have
	\[
	0\geq Q(L+tN)=2tq(L,N)+t^2Q(N).
	\]
	Let $t$ of both signs arbitrarily close to $0$, we get $q(L,N)=0$. Since $V=\R B\oplus B^\perp$, we get $L\in K$. The converse statement is clear.
	
	\smallskip
	(2) We may assume that $q\neq 0$, since otherwise $V=K$. We will first find $B\in V$ with $Q(B)>0$. Since $V$ is spanned by nef adelic divisors and $q$ is nonnegative on pairs of such divisors, there exist $F,G\in\Nef(\sX)$ with $q(F,G)>0$. Let $B=F+G$, we get
	\[
	Q(B)\geq 2q(F,G)>0.
	\]
	Take $a,b\in\R$, not both zero, such that $aL_1+bL_2\in B^\perp$. By (1) and the assumptions on $L_1,L_2$, we have
	\[
	0\geq Q(aL_1+bL_2)=a^2Q(L_1)+b^2Q(L_2)\geq 0.
	\]
	Thus equality holds. By the equality case in (1), we get $aL_1+bL_2\in K$. This proves the first assertion of (2). If $P$ is as in the second assertion, we have
	\[
	a\,q(P,L_1)+b\,q(P,L_2)=0.
	\]
	Since $q(P,L_1)>0$, we have $b\neq 0$ and $-a/b=c$. Hence $L_2-cL_1\in K$. We conclude by \eqref{eq:HR-radical}.
\end{proof}

\medskip

\section{The non-degeneracy criterion}
\label{sec:nondegeneracy}

In this section we prove Theorem~\ref{thm:intro-nondegeneracy}. We keep the notation of Section~\ref{sec:criterion of non-degeneracy}. Let $S$ be a smooth complex quasi-projective variety of dimension $m\geq 1$. For $1\leq i\leq k$, let $f_i$ be an algebraic family of rational maps of degree $d\geq 2$ parametrized by $S$, with a marked point $a_i:S\to\P^1$. Let $T_i$ be the bifurcation current of $(f_i,a_i)$.

We first apply Proposition~\ref{prop:HR} to the restriction of the bifurcation currents to a hypersurface on which one of the marked points is persistently preperiodic.
\begin{lem}\label{lem: preperiodic-hypersurface}
Let $2\leq\ell\leq m$ and let $H$ be an irreducible hypersurface of $S$ on which $a_1$ is persistently preperiodic. Assume that
\[
    T_1\wedge\cdots\wedge T_\ell=0,\quad T_1\wedge T_3\wedge \cdots\wedge T_\ell\neq 0, \quad T_2\wedge T_3\wedge \cdots\wedge T_\ell\neq 0.
\]
Then on the smooth locus of $H$ we have
\[
    ( T_2\wedge T_3\wedge \cdots\wedge T_\ell)|_{H^\reg}=0.
\]
\end{lem}

\begin{proof}
Since $T_i$ have continuous local potentials, the trace measures of their products on $S$ and of the corresponding products on $H^\reg$ put no mass on proper analytic subsets. Thus we may replace $S$ by any Zariski open subset $U$ meeting $H$. We choose $U$ such that $Z:=H\cap U$ is smooth and the $f_i$ and $a_i$ admit regular homogeneous lifts on $U$.

Let $P$ be a very ample line bundle on a smooth projective compactification of $U$ and let $\om$ be a Fubini--Study form associated with $P$.

As in Section~\ref{subsec:arithmetic-equidistribution}, let $\overline L_i:=(\id,a_i)^*\overline L_{f_i}$ be the nef adelic line bundle on $U$ over $\C$ associated with $(f_i,a_i)$. Denote by $\widetilde L_i$ its geometric part. By the definition of the bifurcation current, we have
\[
    c_1(\overline L_i|_V)=T_i|_V,\qquad V=U,Z.
\]

Let 
\[
    M=\widetilde L_3\cdots \widetilde L_\ell P^{m-\ell},\qquad \Theta=T_3\wedge\cdots\wedge T_\ell\wedge\om^{m-\ell}.
\]
Since $T_1\wedge T_3\wedge\cdots\wedge T_\ell$ and $T_2\wedge T_3\wedge\cdots\wedge T_\ell$ are nonzero, by Guo's integration formula \cite[Theorem~1.2]{Guo2025}, we get
\[
    \begin{aligned}
        (\widetilde L_1\cdot \widetilde L_2\cdot M)&=\int_U T_1\wedge T_2\wedge\Theta=0, \\
        (P\cdot \widetilde L_i\cdot M)&=\int_U T_i\wedge\om\wedge\Theta>0 \quad (i=1,2).
    \end{aligned}
\]
 Again by Guo's formula, $(\widetilde L_i^2\cdot M)=0$ since $T_i^2=0$. Thus by Proposition~\ref{prop:HR}, there exists a constant $c>0$ such that
\[
    (\widetilde L_2\cdot M\mid Z)=c(\widetilde L_1\cdot M\mid Z).
\]
On $Z$ the iterates of $a_1$ form a finite family, whence $T_1|_Z=0$. Apply Guo's formula on $Z$, we get 
\[
    \int_Z (T_2\wedge\Theta)|_Z =c\int_Z (T_1\wedge\Theta)|_Z=0.
\]
It follows that $(T_2\wedge\cdots\wedge T_\ell)|_Z=0$. This finishes the proof.
\end{proof}

\medskip

For an irreducible subvariety $X\subseteq S$ and $J\subseteq \left\{1,...,k\right\}$, we let $n_X(J):=\dim\overline{\kappa_J(X)}$, with $n_X(\emptyset)=0$. See Section \ref{sec:criterion of non-degeneracy} for the definition of the map $\kappa_J$.

\medskip

\begin{prop}\label{prop:submodularity}
The function $n_S$ is submodular, \ie for any $I,J\subseteq\{1,\ldots,k\}$, we have
\[
    n_S(I\cup J)+n_S(I\cap J)\leq n_S(I)+n_S(J).
\]
\end{prop}

\begin{proof}
Fix a general point $s\in S$. For every nonempty $I\subseteq\{1,\ldots,k\}$, let
\[
    V_I:=\Ker(d\kappa_I)_s\subseteq T_sS
\]
and set $V_\emptyset:=T_sS$. Then
\[
    n_S(I)=m-\dim V_I.
\]
Since $V_{I\cup J}=V_I\cap V_J$ and $V_I+V_J\subseteq V_{I\cap J}$, we obtain
\[
    \begin{aligned}
        n_S(I\cup J)+n_S(I\cap J) &=2m-\dim V_{I\cup J}-\dim V_{I\cap J}\\
        &\leq 2m-\dim(V_I\cap V_J)-\dim(V_I+V_J)\\
        &=2m-\dim V_I-\dim V_J\\
        &=n_S(I)+n_S(J).
    \end{aligned}
\]
This finishes the proof.
\end{proof}
\medskip

\proof[Proof of Theorem \ref{thm:intro-nondegeneracy}]

We first prove that conditions (1), (2) and (3) are necessary for the non-degeneracy of $\bigwedge_{i\in I} T_i$. Conditions (1) and (2) are necessary since $T_i^2=0$ and dynamically related active marked points have proportional currents, as recalled in Section~\ref{sec:criterion of non-degeneracy}. For (3), suppose by contradiction that there is a nonempty subset $J\subseteq I$ such that
\[
    r:=\dim\overline{\kappa_J(S)}<|J|.
\]
Then after a generically finite base change and shrinking $S$, $(\Phi_J,a_J)$ can be parametrized by an algebraic variety of dimension $r$. That is to say, there exists a family of split maps with marked points $(g_i,b_i)_{i\in J}$ parametrized by a smooth quasi-projective variety $B$ of dimension $r$, together with a surjective morphism $\phi:S\to B$ such that for every $t\in S$ and $i\in J$,
\[
    f_{i,t}=g_{i,\phi(t)},\qquad a_{i,t}=b_{i,\phi(t)}.
\]

Let $T_{g_i,b_i}$ be the bifurcation current on $B$ associated with the pair $(g_i,b_i)$. Then for every $i\in J$, $T_i=\phi^*T_{g_i,b_i}$. Thus we have
\[
    \bigwedge_{i\in J} T_i=\phi^*\left(\bigwedge_{i\in J} T_{g_i,b_i}\right)=0
\]
for dimensional reasons, a contradiction. Thus (3) holds.

\medskip

Next we prove that conditions (1), (2) and (3) are sufficient to imply the non-degeneracy of $\bigwedge_{i\in I} T_i$. We proceed by induction on $\ell:=|I|$. The case $\ell=1$ holds trivially. Suppose by contradiction that (1), (2) and (3) hold and $\bigwedge_{i\in I}T_i=0$. We may assume $I=\{1,\ldots,\ell\}$, where $2\leq\ell\leq m$, and let $I':=I\setminus\{1\}$. By shrinking $S$, we may assume that all $f_{i,s}$ are non-exceptional, and for every nonempty $J\subseteq I$, the differential of $\kappa_J$ has constant rank $n_S(J)$ on $S$.

An irreducible hypersurface $H$ on which $a_1$ is persistently preperiodic is called {\em good} if
\[
    n_H(J)\geq |J|\qquad\text{for every }J\subseteq I',
\]
and {\em bad} otherwise. We claim that there are infinitely many good hypersurfaces.

Let $J_0$ be the union of all $J\subseteq I'$ satisfying $n_S(J)=|J|$. By Proposition~\ref{prop:submodularity} and condition (3), we have $n_S(J_0)=|J_0|$.

For every bad hypersurface $H$, there exists $J\subseteq I'$ such that
\[
    |J|\leq n_S(J)\leq n_H(J)+1\leq |J|.
\]
Thus $J\subseteq J_0$ and $\overline{\kappa_J(H)}\subsetneq\overline{\kappa_J(S)}$. Since $\kappa_J$ factors through $\kappa_{J_0}$, we get
\[
    \overline{\kappa_{J_0}(H)} \subsetneq\overline{\kappa_{J_0}(S)}.
\]

For a very general $s\in S$, let $F$ be the irreducible component of $\kappa_{J_0}^{-1}(\kappa_{J_0}(s))$ containing $s$, taking $F=S$ if $J_0=\emptyset$. Since there are at most countably many bad hypersurfaces, $F$ meets none of them.

On the other hand, by condition (3),
\[
    \rank \;d(\kappa_{\{1\}}|_F)_s =n_S(J_0\cup\{1\})-n_S(J_0)\geq1.
\]
Since $a_{1,s}$ is not preperiodic, $a_1|_F$ is active. Thus $a_1$-preperiodic parameters are Zariski dense in $F$. It follows that infinitely many good hypersurfaces meet $F$, since none contains $F$. This proves the claim.
\medskip

By the induction hypothesis and Lemma~\ref{lem: preperiodic-hypersurface}, for every good hypersurface $H$, we have
\[
    \Bigl(\bigwedge_{i\in I'}T_i\Bigr)\Big|_{H^\reg}=0.
\]
Since condition (3) holds for $I'$ on $H^\reg$, the induction hypothesis implies that either condition (1) or (2) fails. After relabeling and passing to an infinite collection $\sH$ of good hypersurfaces, we are in one of the following two cases.

\smallskip
\noindent{\em Case 1.} $a_2$ is persistently preperiodic on every $H\in\sH$.

\smallskip
\noindent{\em Case 2.} $a_2$ and $a_3$ are active and dynamically related on $H^\reg$ for every $H\in\sH$.

\smallskip
Let $q=1$ in Case~1 and $q=2$ in Case~2. Take a very general complete intersection subvariety $Y\subseteq S$ of dimension $q$. We have
\[
    n_Y(J)=\min\{q,n_S(J)\}\geq |J| \qquad\text{for every }J\subseteq I\text{ with }|J|\leq q.
\]
Moreover, the marked points remain pairwise dynamically independent on $Y$. In particular, none of the marked points is persistently preperiodic on $Y$. Since $n_Y(\{i\})\geq 1$ and $a_i|_Y$ is not persistently preperiodic, each $a_i|_Y$ is active. As $q<\ell$, by the induction hypothesis
\[
    \bigwedge_{\substack{1\leq j\leq q+1\\j\neq i}} (T_j|_Y)\neq 0 \qquad\text{for every }1\leq i\leq q+1.
\]
By Theorem~\ref{thm:non-degenerate Bogomolov} (1), the set
\[
    \{t\in Y:a_{1,t},\ldots,a_{q+1,t} \text{ are simultaneously preperiodic}\}
\]
is not Zariski dense in $Y$. In the following we deduce a contradiction in both cases.

\smallskip
\noindent{\em Case 1.} Since $Y$ is very general, the sets $Y\cap H$, $H\in\sH$, are nonempty and pairwise disjoint. Thus $a_1$ and $a_2$ are simultaneously preperiodic at infinitely many points of the curve $Y$, a contradiction.

\smallskip
\noindent{\em Case 2.} Since $Y$ is very general, the curves $C_H:=Y\cap H$, $H\in\sH$, are irreducible and pairwise distinct. Moreover, for $i=2,3$, we have
\[
    n_{C_H}(\{i\})=\min\{1,n_H(\{i\})\}=1,
\]
and $a_i$ is not persistently preperiodic on $C_H$. Thus $a_2$ and $a_3$ remain active and dynamically related on $C_H$. Thus for all but finitely many $t\in C_H$, we have
\[
    a_{2,t}\text{ is }f_{2,t}\text{-preperiodic} \quad\iff\quad a_{3,t}\text{ is }f_{3,t}\text{-preperiodic}.
\]
By the activity of $a_2$ on $C_H$, there are infinitely many such parameters where $a_2$ is preperiodic. Since $a_1$ is persistently preperiodic on $C_H$, the simultaneous preperiodic parameters are Zariski dense in every $C_H$, and hence in $Y$, a contradiction. This finishes the proof.
\endproof

\medskip

\section{The relative dynamical Manin--Mumford and Bogomolov conjectures and the DAO conjecture}
\label{sec:applications}

The aim of this section is to prove Theorem \ref{thm:intro-relative-dmm} and Theorem \ref{thm:intro-dao}.

\subsection{The tautological marked point of a subvariety}

Let $S$ be a smooth complex quasi-projective variety and $\Phi=(f_1,\ldots,f_k)$ be an algebraic family of split maps of degree $d\geq2$ on $(\P^1)^k$ over $S$. Let $X\subseteq S\times(\P^1)^k$ be an irreducible subvariety which is flat and dominant over $S$.

Let $U:=X^\reg$ and denote by $\pi:U\to S$ the natural projection. Pulling back by $\pi$, we obtain an algebraic family
\[
    \Phi_U=(f_{1,U},\ldots,f_{k,U})
\]
over $U$.

The projection $p:X\to (\P^1)^k$ induces a marked point
\[
    a=(a_1,\ldots,a_k):U\to(\P^1)^k, \qquad (t,x)\mapsto x.
\]
We call $a$ the \emph{tautological marked point} associated with $X$. Denote by $\Gamma_a\subseteq U\times(\P^1)^k$ its graph and by $T_i$ the bifurcation current of $(f_{i,U},a_i)$.

Clearly, for every $s=(t,x)\in U$, we have
\[
    \Phi_{U,s}^n(a_s)=\Phi_t^n(x) \qquad\text{for every }n\geq0.
\]
In particular, this correspondence preserves preperiodicity of a point and canonical heights. The following proposition shows that it also preserves both the geometric rank and the dynamical rank.

\begin{prop}\label{prop:tautological-marked-point}
We have
\[
    \rank_\Phi(X)=\rank_{\Phi_U}(\Gamma_a)
\]
and
\[
    r_\Phi(X)=r_{\Phi_U}(\Gamma_a).
\]
\end{prop}

\begin{proof}
We first consider the geometric rank. Let $\iota:U\to S\times(\P^1)^k$ be the inclusion and let $\iota_a:U\to U\times(\P^1)^k$ be the graph embedding of $a$. By the definition of the relative Green currents, we have
\[
    \iota^*T_\Phi =\iota_a^*T_{\Phi_U} =\sum_{i=1}^k T_i.
\]
Since $T_\Phi$ has continuous local potentials, $T_\Phi^\ell\wedge[X]$ puts no mass on $X\setminus U$. It follows that
\[
    \rank_\Phi(X)=\rank_{\Phi_U}(\Gamma_a).
\]

We next consider the dynamical rank. Let $K=\C(S)$ and $L=\overline{\C(X)}$. We view $a$ as a point of $(\P^1)^k(L)$ and let
\[
    Z:=\overline{\{\Phi^n(a):n\geq0\}} \subseteq(\P^1_L)^k.
\]
Thus
\[
    r_\Phi(X)=\dim Z.
\]

Applying the same claim to $\Gamma_a$ and observing that $\C(\Gamma_a)=\C(X)$, we obtain
\[
    r_\Phi(X)=\dim Z=r_{\Phi_U}(\Gamma_a).
\]
This finishes the proof.
\end{proof}

\medskip

\subsection{Proof of Theorem~\ref{thm:intro-relative-dmm}}

\begin{proof}
By Proposition~\ref{prop:tautological-marked-point}, we may assume that $X=\Gamma_a$ is the graph of a marked point $a=(a_1,\ldots,a_k)$ over $S$.

The implication $(2)\Rightarrow(1)$ follows from \cite[Theorem~1.5]{DeMarcoMavrakiRelative}. In the arithmetic setting, the implication $(1)\Rightarrow(3)$ follows since for every $n>m\geq0$, the locus $\{t\in S:\Phi_t^n(a_t)=\Phi_t^m(a_t)\}$ is defined over $\overline{\Q}$ and its $\overline{\Q}$-points are Zariski dense.

It remains to prove that either (1) or (3) implies (2). Let $r:=r_\Phi(\Gamma_a)$. We may assume that $r\geq1$. After relabeling, we may assume $a_1,\ldots,a_r$ are dynamically independent. In particular, $a_i$ is not preperiodic for $1\leq i\leq r$. Let $I=\{1,\ldots,r\}$.

We claim that
\[
    n_S(J)\geq |J| \qquad\text{for every }J\subseteq I.
\]

First, $n_S(\{i\})\geq1$ for every $i\in I$. Otherwise $(f_i,a_i)$ is constant up to conjugacy. Since $a_i$ is not persistently preperiodic, it is nowhere preperiodic and, in the arithmetic setting, has constant positive canonical height. This contradicts either (1) or (3). Hence every $a_i$, $i\in I$, is active.

Suppose by contradiction that $J\subseteq I$ is minimal with respect to inclusion such that $n_S(J)<|J|$. By minimality, for every $i\in J$, we have
\[
    |J|-1\leq n_S(J\setminus\{i\}) \leq n_S(J)<|J|.
\]
Hence
\[
    m:=n_S(J)=|J|-1\geq1.
\]

We take a general complete intersection subvariety $B\subseteq S$ of dimension $m$ such that
\[
    \kappa_J|_B:B\to \overline{\kappa_J(S)}
\]
is dominant and generically finite. In the arithmetic setting, we take $B$ defined over $\overline{\Q}$. After shrinking $B$ and $\overline{\kappa_J(S)}$, we may assume that this map is finite and surjective.

Since the marked pairs indexed by $J$ are conjugate along the fibers of $\kappa_J$, both preperiodicity and canonical heights are constant along these fibers. This implies that the density assumption (1) or (3) holds for $(\Phi_J,a_J)$ on $B$. Moreover, since $\kappa_J(B)$ is Zariski dense in $\overline{\kappa_J(S)}$, the marked points $(a_i)_{i\in J}$ remain dynamically independent on $B$, and
\[
    n_B(J')=n_S(J') \qquad\text{for every }J'\subseteq J.
\]
In particular, for every $i\in J$, $a_i|_B$ is not persistently preperiodic and $n_B(\{i\})=n_S(\{i\})\geq1$. Thus $a_i|_B$ is active by \cite{demarco2016bifurcations}. By the minimality of $J$ and Theorem~\ref{thm:intro-nondegeneracy}, we obtain
\[
    \bigwedge_{j\in J\setminus\{i\}}(T_j|_B)\neq0 \qquad\text{for every }i\in J.
\]
Since $|J|=\dim B+1$, this contradicts Theorem~\ref{thm:non-degenerate Bogomolov}. This proves the claim.

Applying Theorem~\ref{thm:intro-nondegeneracy} once again, we obtain
\[
    T_1\wedge\cdots\wedge T_r\neq0.
\]
By Proposition~\ref{prop:tautological-marked-point},
\[
    \rank_\Phi(\Gamma_a)\geq r=r_\Phi(\Gamma_a).
\]
The reverse inequality follows from \cite[Proposition~2.2]{DeMarcoMavrakiRelative}. This finishes the proof.
\end{proof}

\medskip

\subsection{Proof of Theorem~\ref{thm:intro-dao}}

\begin{proof}
Recall that $X\subseteq\sM_d$ is an irreducible subvariety of dimension $N$. Let $K=\overline{\C(X)}$ and let $g:\P^1_K\to\P^1_K$ be a rational map representing the geometric generic point of $X$. Let $r$ be the maximal number of dynamically independent critical points of $g$.

We need to show that PCF maps are Zariski dense in $X$ if and only if $r\leq N$.

The case $N=0$ is immediate. If $g$ is exceptional, then $g$ is PCF. In this case $r=0$ and every map in a dense open subset of $X$ is PCF. Thus we may assume that $N\geq1$ and $g$ is non-exceptional.

After passing to a generically finite cover $S\to X$ of a dense open subset of $X$, we obtain an algebraic family $f$ over $S$ with all critical points $c_1,\ldots,c_{2d-2}$ marked and counted with multiplicity, whose geometric generic fiber is conjugate to $g$. Let
\[
    \Phi=(f,\ldots,f),\qquad c=(c_1,\ldots,c_{2d-2}),
\]
and denote by $\Gamma_c$ the graph of $c$. We have $r_\Phi(\Gamma_c)=r.$

We claim that
\[
    \rank_\Phi(\Gamma_c)=\min\{N,r\}.
\]

The upper bound is immediate. For the lower bound, let $\ell:=\min\{N,r\}$. We may assume that $\ell\geq1$ and, after relabeling, that $c_1,\ldots,c_\ell$ are dynamically independent.

Since $f$ is non-isotrivial, each of these critical points is active by \cite{demarco2016bifurcations}. Moreover, since the moduli map $S\to\sM_d$ is generically finite onto its image, we have
\[
    n_S(J)=N\geq |J| \qquad\text{for every nonempty } J\subseteq\{1,\ldots,\ell\}.
\]
By Theorem~\ref{thm:intro-nondegeneracy},
\[
    T_{f,c_1}\wedge\cdots\wedge T_{f,c_\ell}\neq0.
\]
Thus $\rank_\Phi(\Gamma_c)\geq\ell$, which proves the claim.

Finally, by Theorem~\ref{thm:intro-relative-dmm}, PCF maps are Zariski dense in $X$ if and only if
\[
    \rank_\Phi(\Gamma_c)=r_\Phi(\Gamma_c),
\]
or equivalently,
\[
    \min\{N,r\}=r.
\]
This is precisely condition (2).
\end{proof}


\medskip

\begin{thebibliography}{GCHJX26}
	
	\bibitem[ABV00]{ABV2000}
	Jos{\'e}~F. Alves, Christian Bonatti, and Marcelo Viana.
	\newblock {SRB} measures for partially hyperbolic systems whose central
	direction is mostly expanding.
	\newblock {\em Invent. Math.}, 140(2):351--398, 2000.
	
	\bibitem[AGMV19]{astorg2019collet}
	Matthieu Astorg, Thomas Gauthier, Nicolae Mihalache, and Gabriel Vigny.
	\newblock Collet, {E}ckmann and the bifurcation measure.
	\newblock {\em Inventiones mathematicae}, 217(3):749--797, 2019.
	
	\bibitem[Alv00]{Alves2000}
	Jos{\'e}~Ferreira Alves.
	\newblock {SRB} measures for non-hyperbolic systems with multidimensional
	expansion.
	\newblock {\em Ann. Sci. {\'E}cole Norm. Sup. (4)}, 33(1):1--32, 2000.
	
	\bibitem[Ast22]{Astorg2022}
	Matthieu Astorg.
	\newblock Summability condition and rigidity for finite type maps.
	\newblock {\em Ann. Sc. Norm. Super. Pisa Cl. Sci. (5)}, 23(1):399--423, 2022.
	
	\bibitem[BB07]{BassanelliBerteloot2007}
	Giovanni Bassanelli and Fran{\c{c}}ois Berteloot.
	\newblock Bifurcation currents in holomorphic dynamics on {$\mathbb{P}^k$}.
	\newblock {\em Journal f{\"u}r die reine und angewandte Mathematik},
	608:201--235, 2007.
	
	\bibitem[BD01]{Briend2001}
	Jean-Yves Briend and Julien Duval.
	\newblock Deux caract\'erisations de la mesure d'\'equilibre d'un endomorphisme
	de {$\mathbb{P}^k(\mathbb{C})$}.
	\newblock {\em Publ. Math. Inst. Hautes {\'E}tudes Sci.}, 93:145--159, 2001.
	
	\bibitem[BD11]{BakerDeMarco2011}
	Matthew Baker and Laura DeMarco.
	\newblock Preperiodic points and unlikely intersections.
	\newblock {\em Duke Math. J.}, 159(1):1--29, 2011.
	
	\bibitem[BD13]{baker2013special}
	Matthew Baker and Laura DeMarco.
	\newblock Special curves and postcritically finite polynomials.
	\newblock {\em Forum Math. Pi}, 1:e3, 35 pp., 2013.
	
	\bibitem[BE09]{BuffEpstein2009}
	Xavier Buff and Adam~L. Epstein.
	\newblock Bifurcation measure and postcritically finite rational maps.
	\newblock In Dierk Schleicher, editor, {\em Complex Dynamics: Families and
		Friends}, pages 491--512. A K Peters, Wellesley, MA, 2009.
	
	\bibitem[BH26]{BianchiHeRegularization2026}
	Fabrizio Bianchi and Yan~Mary He.
	\newblock Dynamical regularization and the local geometry of bifurcation
	measures.
	\newblock Preprint, arXiv:2612.35111, 2026.
	
	\bibitem[BIJL14]{benedetto2014attracting}
	Robert Benedetto, Patrick Ingram, Rafe Jones, and Alon Levy.
	\newblock Attracting cycles in p-adic dynamics and height bounds for
	postcritically finite maps.
	\newblock {\em Duke Mathematical Journal}, 163(13):2325--2356, 2014.
	
	\bibitem[CS93]{CallSilverman1993}
	Gregory~S. Call and Joseph~H. Silverman.
	\newblock Canonical heights on varieties with morphisms.
	\newblock {\em Compositio Math.}, 89(2):163--205, 1993.
	
	\bibitem[DeM01]{DeMarco2001}
	Laura DeMarco.
	\newblock Dynamics of rational maps: a current on the bifurcation locus.
	\newblock {\em Math. Res. Lett.}, 8(1-2):57--66, 2001.
	
	\bibitem[DeM03]{DeMarco2003}
	Laura DeMarco.
	\newblock Dynamics of rational maps: {L}yapunov exponents, bifurcations, and
	capacity.
	\newblock {\em Math. Ann.}, 326(1):43--73, 2003.
	
	\bibitem[Dem12]{Demailly}
	Jean-Pierre Demailly.
	\newblock Complex analytic and differential geometry.
	\newblock Online monograph, 2012.
	
	\bibitem[DeM16]{demarco2016bifurcations}
	Laura DeMarco.
	\newblock Bifurcations, intersections, and heights.
	\newblock {\em Algebra \& Number Theory}, 10(5):1031--1056, 2016.
	
	\bibitem[DeM18a]{demarco2018critical}
	Laura DeMarco.
	\newblock Critical orbits and arithmetic equidistribution.
	\newblock In {\em Proceedings of the International Congress of Mathematicians
		(Rio de Janeiro, 2018), Vol. III}, pages 1847--1866. World Scientific, 2018.
	
	\bibitem[DeM18b]{DeMarco2018a}
	Laura DeMarco.
	\newblock Dynamical moduli spaces and elliptic curves.
	\newblock {\em Ann. Fac. Sci. Toulouse Math. (6)}, 27(2):389--420, 2018.
	
	\bibitem[DF08]{Dujardin2008}
	Romain Dujardin and Charles Favre.
	\newblock Distribution of rational maps with a preperiodic critical point.
	\newblock {\em Amer. J. Math.}, 130(4):979--1032, 2008.
	
	\bibitem[DH93]{Douady1993}
	Adrien Douady and John~H. Hubbard.
	\newblock A proof of {T}hurston's topological characterization of rational
	functions.
	\newblock {\em Acta Math.}, 171(2):263--297, 1993.
	
	\bibitem[DKY20]{DeMarcoKriegerYe2020}
	Laura DeMarco, Holly Krieger, and Hexi Ye.
	\newblock Uniform {M}anin--{M}umford for a family of genus {$2$} curves.
	\newblock {\em Ann. of Math. (2)}, 191(3):949--1001, 2020.
	
	\bibitem[DKY22]{DeMarcoKriegerYe2022}
	Laura DeMarco, Holly Krieger, and Hexi Ye.
	\newblock Common preperiodic points for quadratic polynomials.
	\newblock {\em J. Mod. Dyn.}, 18:363--413, 2022.
	
	\bibitem[DM24]{DeMarcoMavraki2024Pairwise}
	Laura DeMarco and Niki~Myrto Mavraki.
	\newblock Dynamics on {$\mathbb{P}^1$}: preperiodic points and pairwise
	stability.
	\newblock {\em Compos. Math.}, 160(2):356--387, 2024.
	
	\bibitem[DM25]{DeMarcoMavrakiPCF2025}
	Laura DeMarco and Niki~Myrto Mavraki.
	\newblock Geometry of {PCF} parameters in spaces of quadratic polynomials.
	\newblock {\em Algebra Number Theory}, 19(11):2163--2183, 2025.
	
	\bibitem[DM26a]{DeMarcoMavraki2026}
	Laura DeMarco and Niki~Myrto Mavraki.
	\newblock Dynamical relations on {$\mathbb{P}^1$}, higher bifurcations, and
	arithmetic bigness.
	\newblock Preprint, arXiv:2610.40147, 2026.
	
	\bibitem[DM26b]{DeMarcoMavrakiRelative}
	Laura DeMarco and Niki~Myrto Mavraki.
	\newblock The geometry of preperiodic points in families of maps on
	{$\mathbb{P}^N$}.
	\newblock {\em Enseign. Math.}, 72(3/4):305--335, 2026.
	
	\bibitem[DMY26]{DeMarcoMavrakiYe2026}
	Laura DeMarco, Niki~Myrto Mavraki, and Hexi Ye.
	\newblock Bounded geometry for {PCF}-special subvarieties.
	\newblock {\em Forum Math. Pi}, 14:e4, 22 pp., 2026.
	
	\bibitem[DNS10]{DNS2010}
	Tien-Cuong Dinh, Vi{\^e}t-Anh Nguy{\^e}n, and Nessim Sibony.
	\newblock Exponential estimates for plurisubharmonic functions and stochastic
	dynamics.
	\newblock {\em Journal of Differential Geometry}, 84(3):465--488, 2010.
	
	\bibitem[DS06]{DinhSibony2006}
	Tien-Cuong Dinh and Nessim Sibony.
	\newblock Distribution des valeurs de transformations m{\'e}romorphes et
	applications.
	\newblock {\em Comment. Math. Helv.}, 81(1):221--258, 2006.
	
	\bibitem[DS10]{Dinh2010}
	Tien-Cuong Dinh and Nessim Sibony.
	\newblock Dynamics in several complex variables: endomorphisms of projective
	spaces and polynomial-like mappings.
	\newblock In {\em Holomorphic dynamical systems}, volume 1998 of {\em Lecture
		Notes in Math.}, pages 165--294. Springer, Berlin, 2010.
	
	\bibitem[DS20]{DoyleSilverman2020}
	John~R. Doyle and Joseph~H. Silverman.
	\newblock Moduli spaces for dynamical systems with portraits.
	\newblock {\em Illinois J. Math.}, 64(3):375--465, 2020.
	
	\bibitem[DT25]{DeThelin25}
	Henry De~Th{\'e}lin.
	\newblock Bifurcation measures are exponentially mixing.
	\newblock {\em Fund. Math.}, 270(3):223--237, 2025.
	
	\bibitem[DTGV20]{DeThelinGauthierVigny2020}
	Henry De~Th{\'e}lin, Thomas Gauthier, and Gabriel Vigny.
	\newblock The bifurcation measure has maximal entropy.
	\newblock {\em Israel Journal of Mathematics}, 235(1):213--243, 2020.
	
	\bibitem[DTGV21]{de2021parametric}
	Henry De~Th{\'e}lin, Thomas Gauthier, and Gabriel Vigny.
	\newblock Parametric {L}yapunov exponents.
	\newblock {\em Bulletin of the London Mathematical Society}, 53(3):660--672,
	2021.
	
	\bibitem[Duj23]{dujardin23}
	Romain Dujardin.
	\newblock Geometric methods in holomorphic dynamics.
	\newblock In {\em I{CM}---{I}nternational {C}ongress of {M}athematicians.
		{V}ol. 5. {S}ections 9--11}, pages 3460--3482. EMS Press, Berlin, 2023.
	
	\bibitem[Dup10]{Dupont2010}
	Christophe Dupont.
	\newblock Bernoulli coding map and almost sure invariance principle for
	endomorphisms of {$\mathbb{P}^k$}.
	\newblock {\em Probability Theory and Related Fields}, 146(3--4):337--359,
	2010.
	
	\bibitem[DWY15]{de2015bifurcation}
	Laura DeMarco, Xiaoguang Wang, and Hexi Ye.
	\newblock Bifurcation measures and quadratic rational maps.
	\newblock {\em Proceedings of the London Mathematical Society},
	111(1):149--180, 2015.
	
	\bibitem[DWY16]{DeMarcoWangYe2016}
	Laura DeMarco, Xiaoguang Wang, and Hexi Ye.
	\newblock Torsion points and the {L}att{\`e}s family.
	\newblock {\em Amer. J. Math.}, 138(3):697--732, 2016.
	
	\bibitem[FG18]{favre2018classification}
	Charles Favre and Thomas Gauthier.
	\newblock Classification of special curves in the space of cubic polynomials.
	\newblock {\em International Mathematics Research Notices}, 2018(2):362--411,
	2018.
	
	\bibitem[FG22]{favre2022arithmetic}
	Charles Favre and Thomas Gauthier.
	\newblock {\em The Arithmetic of Polynomial Dynamical Pairs}, volume 214 of
	{\em Annals of Mathematics Studies}.
	\newblock Princeton University Press, Princeton, NJ, 2022.
	
	\bibitem[FLM83]{FreireLopesMane1983}
	Alexandre Freire, Artur Lopes, and Ricardo Ma{\~n}{\'e}.
	\newblock An invariant measure for rational maps.
	\newblock {\em Bol. Soc. Brasil. Mat.}, 14(1):45--62, 1983.
	
	\bibitem[FS94]{FornaessSibony1994}
	John~Erik Forn{\ae}ss and Nessim Sibony.
	\newblock Complex dynamics in higher dimensions.
	\newblock In Paul~M. Gauthier and Gert Sabidussi, editors, {\em Complex
		Potential Theory ({M}ontreal, {PQ}, 1993)}, volume 439 of {\em NATO Adv. Sci.
		Inst. Ser. C Math. Phys. Sci.}, pages 131--186. Kluwer Acad. Publ.,
	Dordrecht, 1994.
	
	\bibitem[Fu26]{Fu2026}
	Hang Fu.
	\newblock Uniform unlikely intersections for unicritical polynomials.
	\newblock {\em \'{E}pijournal G\'{e}om. Alg\'{e}brique}, 10:Art. 15, 26 pp.,
	2026.
	
	\bibitem[Gau23]{gauthier2018dynamical}
	Thomas Gauthier.
	\newblock Dynamical pairs with an absolutely continuous bifurcation measure.
	\newblock {\em Ann. Fac. Sci. Toulouse Math. (6)}, 32(2):203--230, 2023.
	
	\bibitem[GCHJX26]{GvirtzChenHuangJiXie2026}
	Dami{\'a}n Gvirtz-Chen, Zhizhong Huang, Zhuchao Ji, and Junyi Xie.
	\newblock Rational points on loxodromic {K3} surfaces and complex dynamics.
	\newblock Preprint, arXiv:2611.04210, 2026.
	
	\bibitem[GH78]{Griffiths1978}
	Phillip Griffiths and Joseph Harris.
	\newblock {\em Principles of algebraic geometry}.
	\newblock Pure and Applied Mathematics. Wiley-Interscience [John Wiley \&
	Sons], New York, 1978.
	
	\bibitem[GHN18]{GHN2018}
	Dragos Ghioca, Liang-Chung Hsia, and Khoa~Dang Nguyen.
	\newblock Simultaneously preperiodic points for families of polynomials in
	normal form.
	\newblock {\em Proc. Amer. Math. Soc.}, 146(2):733--741, 2018.
	
	\bibitem[GHT13]{ghioca2013preperiodic}
	Dragos Ghioca, Liang-Chung Hsia, and Thomas~J. Tucker.
	\newblock Preperiodic points for families of polynomials.
	\newblock {\em Algebra \& Number Theory}, 7(3):701--732, 2013.
	
	\bibitem[GHT15]{ghioca2015preperiodic}
	Dragos Ghioca, Liang-Chung Hsia, and Thomas~J. Tucker.
	\newblock Preperiodic points for families of rational maps.
	\newblock {\em Proceedings of the London Mathematical Society},
	110(2):395--427, 2015.
	
	\bibitem[GHT16]{GHT2016}
	Dragos Ghioca, Liang-Chung Hsia, and Thomas~J. Tucker.
	\newblock Unlikely intersection for two-parameter families of polynomials.
	\newblock {\em Int. Math. Res. Not. IMRN}, (24):7589--7618, 2016.
	
	\bibitem[GKN16]{ghioca2016case}
	Dragos Ghioca, Holly Krieger, and Khoa Nguyen.
	\newblock {A} case of the dynamical {A}ndr{\'e}--{O}ort conjecture.
	\newblock {\em International Mathematics Research Notices}, 2016(3):738--758,
	2016.
	
	\bibitem[GKNY17]{ghioca2017dynamical}
	Dragos Ghioca, Holly Krieger, Khoa~Dang Nguyen, and Hexi Ye.
	\newblock The dynamical {A}ndr{\'e}--{O}ort conjecture: unicritical
	polynomials.
	\newblock {\em Duke Mathematical Journal}, 166(1):1--25, 2017.
	
	\bibitem[GNY18]{Ghioca2018c}
	Dragos Ghioca, Khoa~D. Nguyen, and Hexi Ye.
	\newblock The dynamical {M}anin--{M}umford conjecture and the dynamical
	{B}ogomolov conjecture for endomorphisms of {$(\mathbb{P}^1)^n$}.
	\newblock {\em Compos. Math.}, 154(7):1441--1472, 2018.
	
	\bibitem[GNY19]{DragosGhioca}
	Dragos Ghioca, Khoa~D. Nguyen, and Hexi Ye.
	\newblock The dynamical {M}anin--{M}umford conjecture and the dynamical
	{B}ogomolov conjecture for split rational maps.
	\newblock {\em J. Eur. Math. Soc. (JEMS)}, 21(5):1571--1594, 2019.
	
	\bibitem[Gor69]{Gordin1969}
	M.~I. Gordin.
	\newblock The central limit theorem for stationary processes.
	\newblock {\em Soviet Math. Dokl.}, 10:1174--1176, 1969.
	
	\bibitem[G{\'S}00]{GraczykSwiatek2000}
	Jacek Graczyk and Grzegorz {\'S}wi{\k{a}}tek.
	\newblock Harmonic measure and expansion on the boundary of the connectedness
	locus.
	\newblock {\em Invent. Math.}, 142(3):605--629, 2000.
	
	\bibitem[G{\'S}11]{GraczykSwiatek2011}
	Jacek Graczyk and Grzegorz {\'S}wi{\k{a}}tek.
	\newblock Asymptotically conformal similarity between {Julia} and {Mandelbrot}
	sets.
	\newblock {\em C. R. Math. Acad. Sci. Paris}, 349(5-6):309--314, 2011.
	
	\bibitem[G{\'S}15]{GraczykSwiatek2015}
	Jacek Graczyk and Grzegorz {\'S}wi{\k{a}}tek.
	\newblock Lyapunov exponent and harmonic measure on the boundary of the
	connectedness locus.
	\newblock {\em Int. Math. Res. Not. IMRN}, 2015(16):7357--7364, 2015.
	
	\bibitem[GT26]{GauthierTaflin2026Uniform}
	Thomas Gauthier and Johan Taflin.
	\newblock Sparsity and uniformity in dynamical {M}anin--{M}umford problems.
	\newblock Preprint, arXiv:2610.15169, 2026.
	
	\bibitem[Guo25]{Guo2025}
	Ruoyi Guo.
	\newblock An integration formula of {C}hern forms on quasi-projective
	varieties.
	\newblock {\em Math. Ann.}, 391(2):3055--3075, 2025.
	
	\bibitem[GV25]{Gauthier2019}
	Thomas Gauthier and Gabriel Vigny.
	\newblock The geometric dynamical {N}orthcott and {B}ogomolov properties.
	\newblock {\em Ann. Sci. \'Ec. Norm. Sup\'er. (4)}, 58(1):231--273, 2025.
	
	\bibitem[GY18]{ghioca2018dynamical}
	Dragos Ghioca and Hexi Ye.
	\newblock A dynamical variant of the {A}ndr{\'e}-{O}ort conjecture.
	\newblock {\em International Mathematics Research Notices}, 2018(8):2447--2480,
	2018.
	
	\bibitem[GY26]{GongYap2026}
	Chen Gong and Jit~Wu Yap.
	\newblock Non-{A}rchimedean rigidity and uniformity for common preperiodic
	points.
	\newblock Preprint, arXiv:2607.19252, 2026.
	
	\bibitem[JX23a]{ji2023dao}
	Zhuchao Ji and Junyi Xie.
	\newblock {DAO} for curves.
	\newblock Preprint, \mbox{arXiv:2302.02583v2}, 2023.
	
	\bibitem[JX23b]{ji2023homoclinic}
	Zhuchao Ji and Junyi Xie.
	\newblock Homoclinic orbits, multiplier spectrum and rigidity theorems in
	complex dynamics.
	\newblock {\em Forum of Mathematics, Pi}, 11:e11, 37 pp., 2023.
	
	\bibitem[JX23c]{jixielocal2022}
	Zhuchao Ji and Junyi Xie.
	\newblock Local rigidity of {J}ulia sets.
	\newblock \mbox{arXiv:2302.02562}, 2023.
	\newblock To appear in \emph{American Journal of Mathematics}.
	
	\bibitem[JX26]{JiXie2026Genus}
	Zhuchao Ji and Junyi Xie.
	\newblock Genus and gonality of small curves, dynamical uniform boundedness,
	and bifurcation.
	\newblock Preprint, arXiv:2607.12561, 2026.
	
	\bibitem[JY26]{JiYap2026}
	Zhuchao Ji and Jit~Wu Yap.
	\newblock Non-{A}rchimedean rigidity and the uniform dynamical
	{M}anin--{M}umford for {$(\mathbb{P}^1)^n$}.
	\newblock Preprint, arXiv:2610.40152, 2026.
	
	\bibitem[Lev14]{Levin2014}
	Genadi Levin.
	\newblock Perturbations of weakly expanding critical orbits.
	\newblock In {\em Frontiers in Complex Dynamics: In Celebration of {John
			Milnor}'s 80th Birthday}, pages 163--196. Princeton University Press, 2014.
	
	\bibitem[LSvS19]{LevinShenvanStrien2019}
	Genadi Levin, Weixiao Shen, and Sebastian van Strien.
	\newblock Transversality for critical relations of families of rational maps:
	an elementary proof.
	\newblock In Maria~Jos{\'e} Pacifico and Pablo Guarino, editors, {\em New
		Trends in One-Dimensional Dynamics}, volume 285 of {\em Springer Proceedings
		in Mathematics \& Statistics}, pages 201--220. Springer, Cham, 2019.
	
	\bibitem[Lyu83]{Lyubich1983Entropy}
	Mikhail~Yu. Lyubich.
	\newblock Entropy properties of rational endomorphisms of the {R}iemann sphere.
	\newblock {\em Ergodic Theory Dynam. Systems}, 3(3):351--385, 1983.
	
	\bibitem[Mor00]{Moriwaki2000}
	Atsushi Moriwaki.
	\newblock Arithmetic height functions over finitely generated fields.
	\newblock {\em Invent. Math.}, 140(1):101--142, 2000.
	
	\bibitem[MS25]{MavrakiSchmidt2025}
	Niki~Myrto Mavraki and Harry Schmidt.
	\newblock On the dynamical {B}ogomolov conjecture for families of split
	rational maps.
	\newblock {\em Duke Math. J.}, 174(5):803--856, 2025.
	
	\bibitem[MSW23]{MavrakiSchmidtWilms2023}
	Niki~Myrto Mavraki, Harry Schmidt, and Robert Wilms.
	\newblock Height coincidences in products of the projective line.
	\newblock {\em Math. Z.}, 304(2):Paper No. 26, 9 pp., 2023.
	
	\bibitem[Poi25]{Poineau2025}
	J\'{e}r\^{o}me Poineau.
	\newblock Dynamique analytique sur {$\mathbf{Z}$}. {II}: {\'{E}}cart uniforme
	entre {L}att\`es et conjecture de {B}ogomolov--{F}u--{T}schinkel.
	\newblock {\em J. Reine Angew. Math.}, 824:89--135, 2025.
	
	\bibitem[RL01]{Letelier2001}
	Juan Rivera-Letelier.
	\newblock On the continuity of {H}ausdorff dimension of {J}ulia sets and
	similarity between the {M}andelbrot set and {J}ulia sets.
	\newblock {\em Fund. Math.}, 170(3):287--317, 2001.
	
	\bibitem[Sil07]{Silverman2007}
	Joseph~H. Silverman.
	\newblock {\em The arithmetic of dynamical systems}, volume 241 of {\em
		Graduate Texts in Mathematics}.
	\newblock Springer-Verlag, New York, 2007.
	
	\bibitem[Sil12]{Silverman2012}
	Joseph~H. Silverman.
	\newblock {\em Moduli spaces and arithmetic dynamics}, volume~30 of {\em CRM
		Monograph Series}.
	\newblock American Mathematical Society, Providence, RI, 2012.
	
	\bibitem[Smi00]{Smirnov2000Symbolic}
	Stanislav Smirnov.
	\newblock Symbolic dynamics and {Collet--Eckmann} conditions.
	\newblock {\em Int. Math. Res. Not.}, 2000(7):333--351, 2000.
	
	\bibitem[Tan90]{Tan1990}
	Lei Tan.
	\newblock Similarity between the {M}andelbrot set and {J}ulia sets.
	\newblock {\em Comm. Math. Phys.}, 134(3):587--617, 1990.
	
	\bibitem[vS00]{vanStrien2000}
	Sebastian van Strien.
	\newblock {Misiurewicz} maps unfold generically (even if they are critically
	non-finite).
	\newblock {\em Fund. Math.}, 163(1):39--54, 2000.
	
	\bibitem[Xie26]{XieICM2026}
	Junyi Xie.
	\newblock Rigidity in complex dynamics: multiplier spectrum and dynamical
	{A}ndr{\'e}--{O}ort conjecture.
	\newblock In Susan Friedlander and Yuri Tschinkel, editors, {\em Proceedings of
		the International Congress of Mathematicians 2026, Vol. 3: Invited Lectures
		(Sections 1--4)}, pages 674--689. SIAM, 2026.
	
	\bibitem[YZ26]{yuan2021}
	Xinyi Yuan and Shou-Wu Zhang.
	\newblock {\em Adelic line bundles on quasi-projective varieties}, volume 221
	of {\em Annals of Mathematics Studies}.
	\newblock Princeton University Press, Princeton, NJ, 2026.
	
\end{thebibliography}
\end{document}